\documentclass[11pt,reqno]{amsart}

\usepackage[utf8]{inputenc}
\usepackage[english]{babel}
\usepackage{amsmath,amsfonts,amsthm,amsopn,amssymb}
\usepackage{bm,extarrows,multirow,footnote,float,booktabs}
\usepackage{marginnote}
\usepackage{cite}
\usepackage{color,enumitem,graphicx}

\usepackage[left=2.9cm,right=2.9cm,top=2.8cm,bottom=2.8cm]{geometry}
\usepackage[colorlinks=true,urlcolor=blue,citecolor=red,linkcolor=blue,linktocpage,pdfpagelabels,bookmarksnumbered,bookmarksopen]{hyperref}
\usepackage[hyperpageref]{backref}

\numberwithin{equation}{section}

\newtheorem{theorem}{Theorem}[section]
\newtheorem{corollary}[theorem]{Corollary}
\newtheorem{lemma}[theorem]{Lemma}
\newtheorem{proposition}[theorem]{Proposition}

\theoremstyle{definition}
\newtheorem{definition}[theorem]{Definition}

\theoremstyle{remark}
\newtheorem{remark}[theorem]{Remark}

\newcommand{\R}{\mathbb{R}}

\newcommand{\eps}{\varepsilon}

\DeclareMathOperator{\supp}{supp}

\newcommand{\Nn}{\mathcal{N}^{\mathrm{nod}}}
\newcommand{\Jn}{\mathcal{J}^{\mathrm{nod}}}
\newcommand{\Mn}{M^{\mathrm{nod}}(\Omega)}
\newcommand{\Qn}{Q^{\mathrm{nod}}}
\newcommand{\NP}{\mathcal{NP}}
\newcommand{\cNP}{c^{\mathrm{NP}}}

\title[On the mass of nodal action ground states]{On the mass of nodal action ground states and applications}

\author[L. Jeanjean]{Louis Jeanjean}
\address[Louis Jeanjean]{Université Marie et Louis Pasteur, CNRS, LmB (UMR 6623), F-25000 Besançon, France}
\email{louis.jeanjean@umlp.fr}

\author[T. Oitaben Santos]{Teresa Oitaben Santos}
\address[Teresa Oitaben Santos]{Univ.\ Polytechnique Hauts-de-France, INSA Hauts-de-France, CERAMATHS, F-59313 Valenciennes, France \newline\indent and Université Marie et Louis Pasteur, CNRS, LmB (UMR 6623), F-25000 Besançon, France}
\email{teresa.oitaben{\_}santos@umlp.fr}

\subjclass[2020]{35A15, 35J61, 35Q55}
\keywords{Mass of nodal action ground states, nonlinear Schrödinger equations on $\mathbb{R}^N$.}
\date{\today}

\begin{document}

\begin{abstract}
We study sign-changing solutions of semilinear equations of the form $\mathcal{L}u+\lambda u=f(x,u)$, which are nodal action ground states, i.e.\ minimizers of the action functional on the nodal Nehari set. Extending an abstract approach previously developed for action ground states, we first derive, for $\lambda>-\lambda_1$, where $\lambda_1$ is the bottom of the spectrum of $\mathcal{L}$, information on the set of masses of nodal action ground states from the Dini derivatives of the nodal action ground state level. A new phenomenon appears near $-\lambda_1$: in presence of a spectral gap and under a Gagliardo--Nirenberg type condition, the masses of all sign-changing solutions with $\lambda>-\lambda_1$ are bounded away from $0$. Our main contribution is then to go below $-\lambda_1$. When $\lambda_1$ is attained by a positive function, and under a compactness condition which only concerns the nonlinear term, we show that nodal action ground states exist down to minus the second min-max level of $\mathcal{L}$, and that, below $-\lambda_1$, they coincide with the ground states of Nehari--Pankov type of the action functional. In the first spectral gap, this extends results of Galant and Weth to linear operators whose spectrum need not be discrete. We apply these results to Schr\"odinger equations on $\R^N$, including autonomous equations in the radial setting, and on bounded domains.
\end{abstract}

\maketitle

\tableofcontents

\section{Introduction and main results}
\label{sec:intro}

In this paper, we consider semilinear equations of the form
\begin{equation}
\label{eq:main}
\mathcal{L}u+\lambda u=f(x,u)\qquad\text{in }\Omega ,
\end{equation}
where $\Omega$ is a measure space, typically a measurable subset of $\R^N$, $N\geq1$, or a metric graph, $\lambda$ is a real parameter and $f:\Omega\times\R\to\R$ is a superlinear nonlinearity. The linear operator $\mathcal{L}$ is the one associated with the scalar product of a Hilbert space $X$ of functions on $\Omega$ satisfying (X1) below, and \eqref{eq:main} is understood in the weak sense. Model examples are the nonlinear Schr\"odinger equation $-\Delta u+V(x)u+\lambda u=g(x,u)$ in $\R^N$, or in a bounded domain of $\R^N$ with Dirichlet boundary conditions. We are interested in \emph{sign-changing} solutions of \eqref{eq:main} with a prescribed $L^2$-norm, $\|u\|^2_{L^2}=\mu$ for a given $\mu>0$ (the \emph{mass}), the parameter $\lambda$ being then an unknown of the problem, and more precisely in those solutions which are \emph{nodal action ground states}, namely minimizers of the action functional associated with \eqref{eq:main} on the nodal Nehari set, see Definition \ref{def NAGS}.

\medbreak
We shall work in an ambient space $X$ satisfying:
\begin{enumerate}
    \item[{\bf (X1)}]
    \begin{enumerate}
    \item $X\neq\{0\}$ is a real Hilbert space with norm $\|\cdot\|$, induced by the inner product $(\cdot, \cdot)$;
    \item there exists $p>2$ such that the space $X$ is embedded in $L^2(\Omega)$ and in $L^p(\Omega)$ continuously;
    \item if $u_n \rightharpoonup u$ in $X$, then there exists a subsequence $\{u_{n_k}\}_k$ such that, for a.e.\ $x\in \Omega$, $u_{n_k}(x)\to u(x)$.
    \end{enumerate}
\end{enumerate}
The embedding in (X1)-(b) is understood as an inclusion $X\subset L^2(\Omega)$; in particular, every $u\in X\setminus\{0\}$ is nonzero as an element of $L^2(\Omega)$, i.e.\ $|\{u\neq0\}|>0$. We define
\begin{equation}
\label{lambda1}
    \lambda_1:=\inf_{u\in X\setminus\{0\}} \frac{\|u\|^2}{\|u\|_{L^2}^2} >0
\end{equation}
and, for $\lambda\in\R$, $\|u\|_{\lambda}^2 := \| u\|^2 + \lambda \|u\|^2_{L^2}$ and $(\cdot,\cdot)_\lambda := (\cdot, \cdot)+\lambda (\cdot, \cdot)_2$, where $(\cdot,\cdot)_2$ denotes the inner product of $L^2(\Omega)$. For $\lambda>-\lambda_1$, $\|\cdot\|_\lambda$ is a norm equivalent to $\|\cdot\|$, induced by the scalar product $(\cdot,\cdot)_\lambda$; for $\lambda\leq-\lambda_1$, the quadratic form $\|\cdot\|^2_\lambda$ is no longer positive definite. For a function $f:\Omega\times\R\to\R$ we set $F(x,s)=\int_0^s f(x,t)\,dt$ and, as in \cite{DeGaJeOi_1}, we assume:
\begin{enumerate}
    \item[{\bf(f1)}] $f:\Omega \times \R \rightarrow \R$ is a Carath\'eodory function;
    \item[{\bf(f2)}] there exist $a_1 > 0$ and $b_1\in L^{\frac{p}{p-1}}(\Omega)$ (with $p$ given by (X1)) such that, for a.e.\ $x\in \Omega$ and all $s\in \R$, $|f(x,s)| \leq a_1 (|s| +|s|^{p-1})+ b_1(x)$;
    \item[{\bf(f3)}] $\displaystyle \limsup_{s \rightarrow 0}  \frac{f(x,s)}{s} \leq 0$ uniformly in $x\in\Omega$;
    \item[{\bf(f4)}] for a.e.\ $x\in\Omega$, $\displaystyle s \mapsto \frac{f(x,s)}{|s|}$ is strictly increasing on $(-\infty,0)$ and on $(0, +\infty)$;
    \item[{\bf(f5)}] for a.e.\ $x\in\Omega$, $\displaystyle \lim_{|s| \rightarrow \infty} \frac{f(x,s)}{s} = + \infty$;
    \item[{\bf(f6)}] there exists $A \in L^1(\Omega)$ such that, for a.e.\ $x \in \Omega$ and all $s \in \R$, $F(x,s) \geq A(x)$.
\end{enumerate}
Under (X1) and (f1)-(f2), for every $\lambda\in\R$, the \emph{action functional}
\begin{equation*}
    J_{\lambda}(u) = \frac{1}{2} \|u\|^2_{\lambda} - \int_{\Omega} F(x,u) \, dx
\end{equation*}
belongs to $\mathcal{C}^1(X,\R)$, and its critical points are the solutions of \eqref{eq:main}. The associated \emph{Nehari set} is
\begin{equation*}
    \mathcal{N}_{\lambda}(\Omega) = \big\{ u \in X \setminus \{0\} : J'_\lambda(u)[u]=0 \big\}= \Big\{ u \in X \setminus \{0\} : \|u\|^2_{\lambda} = \int_{\Omega} f(x,u) u \, dx \Big\}.
\end{equation*}
\medbreak
To deal with sign-changing functions we need a structural assumption on $X$. We write $u^+ = \max\{u,0\}$ and $u^- = \min\{u,0\}$, so that $u = u^+ + u^-$.
\begin{enumerate}
    \item[{\bf (X2)}]
    \begin{enumerate}
    \item for every $u\in X$, $u^+\in X$ and $(u^+,u^-)=0$;
    \item the map $X\to X : u\mapsto u^+$ is continuous;
    \item there exists $u\in X$ such that $u^+\neq 0$ and $u^-\neq 0$.
    \end{enumerate}
\end{enumerate}

\begin{remark}
\label{Rem X2}
(1) Condition (X2) holds in the spaces used in Section \ref{sec:applications}, namely $H^1(\R^N)$ and its subspace of radial functions, and $H^1_0(\Omega)$ with $\Omega\subset\R^N$ a bounded domain (throughout the paper, a domain is a connected open set), endowed with a scalar product of the form $\int \nabla u\cdot\nabla v + \int V(x) uv$ whose norm is equivalent to the usual one. Indeed, $\nabla u^+ = \chi_{\{u>0\}}\nabla u$ a.e., see \cite[Lemma 7.6]{GiTr}, which gives (X2)-(a), and the continuity of $u\mapsto u^+$ in $H^1$ follows from this formula and the dominated convergence theorem, see Lemmas \ref{S:Lem X2} and \ref{S:Lem bounded}. On the contrary, (X2) fails for the fourth order problem of \cite[Section 3.5]{DeGaJeOi_1} since $u^+\notin H^2$ in general, and for fractional Sobolev spaces, where $(u^+,u^-)>0$ for sign-changing functions (with our convention $u^-\leq0$). These situations require a different treatment and are not considered here.

(2) Since $u^+u^-=0$ a.e., we also have $(u^+,u^-)_2=0$ and hence $(u^+,u^-)_\lambda = 0$ for all $\lambda\in\R$.
\end{remark}

For $\lambda\in\R$, the \emph{nodal Nehari set} is
\begin{equation*}
\Nn_\lambda(\Omega) = \{u\in X \mid u^+\in\mathcal{N}_\lambda(\Omega) \text{ and } u^-\in\mathcal{N}_\lambda(\Omega)\}.
\end{equation*}
In particular, every $u\in\Nn_\lambda(\Omega)$ changes sign, and every sign-changing critical point of $J_\lambda$ belongs to $\Nn_\lambda(\Omega)$, see Lemma \ref{Lem splitting}.

\begin{definition}
\label{def NAGS}
Let $\lambda\in\R$.
\begin{enumerate}
\item[(1)] We call $u\in\Nn_\lambda(\Omega)$ a \emph{nodal action ground state (NAGS) for $\lambda$} if
\begin{equation*}
J_\lambda(u) = \inf_{v\in\Nn_\lambda(\Omega)}J_\lambda(v).
\end{equation*}
\item[(2)] The \emph{nodal action ground state level} $\Jn: \R\to[0,+\infty]$ is defined by
\begin{equation*}
\Jn(\lambda) := \inf_{u\in\Nn_\lambda(\Omega)}J_\lambda(u),
\end{equation*}
with $\inf\emptyset=+\infty$.
\end{enumerate}
\end{definition}

The level $\Jn$ takes non-negative values since $J_\lambda>0$ on $\mathcal{N}_\lambda(\Omega)$ for every $\lambda\in\R$, see Lemma \ref{Lem splitting}; the value $+\infty$ is only a convention for the case where $\Nn_\lambda(\Omega)$ is empty. This case does not occur for $\lambda>-\lambda_1$, where $\Jn(\lambda)\in(0,+\infty)$, see Lemma \ref{Lem Jn monotone}. For $\lambda\leq-\lambda_1$, the finiteness of $\Jn(\lambda)$ is obtained together with the existence of nodal action ground states, see Theorem \ref{Thm main intro}.

\begin{remark}
\label{Rem least action}
Let $\lambda\in\R$. Following \cite{BeLi1}, a \emph{least action solution} for $\lambda$ is a non-trivial critical point of $J_\lambda$ which minimizes $J_\lambda$ among all non-trivial critical points; for $\lambda>-\lambda_1$, every \emph{action ground state} for $\lambda$, i.e.\ every minimizer of $J_\lambda$ on $\mathcal{N}_\lambda(\Omega)$, is a least action solution, see \cite[Remark 1.2]{DeGaJeOi_1}. In the same way, we call \emph{least action nodal solution} for $\lambda$ a sign-changing critical point of $J_\lambda$ which minimizes $J_\lambda$ among all sign-changing critical points. Under (X1), (X2) and (f1)-(f6), we show in Theorem \ref{Thm critical} that a nodal action ground state for $\lambda$ is a critical point of $J_\lambda$. Since the nodal Nehari set contains all sign-changing critical points of $J_\lambda$, see Lemma \ref{Lem splitting}, every nodal action ground state for $\lambda$ is therefore a least action nodal solution and, when a nodal action ground state for $\lambda$ exists, the two notions coincide.
\end{remark}

The main aim of the paper is to provide information on the set of masses of the nodal action ground states. To define it, we introduce the number
\begin{equation}
\label{nu2}
\nu_2 := \inf\Big\{\max\Big(\frac{\|u^+\|^2}{\|u^+\|^2_{L^2}},\frac{\|u^-\|^2}{\|u^-\|^2_{L^2}}\Big) \;\Big|\; u\in X,\ u^+\neq0,\ u^-\neq0\Big\}\geq \lambda_1 .
\end{equation}
We shall see that $-\nu_2$ is the natural threshold for nodal action ground states. For instance, for the Dirichlet Laplacian on a bounded domain, $\nu_2$ is the second eigenvalue, and the model problem \eqref{eq:DeDoGaSe} below has a nodal action ground state if and only if $\lambda>-\nu_2$, see \cite[Propositions 2.4 and 2.8]{DeDoGaSe}. We thus set
\begin{equation}
\label{Mnod}
\Mn := \{\|u\|_{L^2}^2 \mid u \text{ is a NAGS for some }\lambda>-\nu_2\}.
\end{equation}
When $\nu_2=\lambda_1$, only the values $\lambda>-\lambda_1$ are involved, as for the action ground states in \cite{DeGaJeOi_1}. When $\nu_2>\lambda_1$, the set $\Mn$ also takes into account the nodal action ground states with $\lambda\in(-\nu_2,-\lambda_1]$, and we shall see that these may be the only ones with a small mass. Thus, our purpose is not only to obtain sign-changing solutions with a prescribed mass: it is to describe the set of all $\mu>0$ which are the mass of a nodal action ground state.

The study of the masses of action ground states as $\lambda$ varies, in a general setting where uniqueness is not assumed, was essentially initiated by De Coster, Dovetta, Galant, and Serra in \cite{DeDoGaSe} for the model problem
\begin{equation}
\label{eq:DeDoGaSe}
-\Delta u+\lambda u=|u|^{p-2}u,\qquad u\in H^1_0(\Omega),
\end{equation}
on a bounded open set $\Omega\subset\R^N$. There, the authors consider the set $M(\Omega)$ of the masses of all action ground states as $\lambda$ ranges over its admissible values. Since ground states need not be unique and nothing is known about the regularity of their dependence on $\lambda$, the mass cannot be tracked along a smooth curve of solutions. The originality of \cite{DeDoGaSe} lies in bypassing this obstruction. Building upon the observation that the derivative of the \emph{action ground state level} $\mathcal{J}$, defined by $\mathcal{J}(\lambda) := \inf_{u\in\mathcal{N}_{\lambda}(\Omega)} J_\lambda(u)$ for $\lambda>-\lambda_1$, is, up to a constant factor, the mass, see \cite[Theorem 1.5]{DoSeTi}, the authors of \cite{DeDoGaSe} combine the use of Dini derivatives with a property of Darboux type to show that $M(\Omega)$ is an interval, which they characterize. This approach requires no assumption related to the mass critical exponent. It has since been used and extended in several directions: for metric graphs in \cite{DoGu}, for indefinite problems in which $\lambda$ lies in a spectral gap in \cite{GaWe}, to which we come back below, and in \cite{GiJeSoWe}; a closely related idea is introduced in \cite{CiGaTa}, and early attempts in this direction can be found in \cite{So,HaSo22}.

It was shown in \cite{DeGaJeOi_1} that the ideas of \cite{DeDoGaSe} can be developed within the abstract framework described above, under (X1) and (f1)-(f6), which ensure that the Nehari set has a simple geometric structure. There, the information on the set $M(\Omega)$ of masses of the action ground states for $\lambda>-\lambda_1$ is derived from two properties only: the existence of action ground states and the continuity of $\mathcal{J}$, on the interval of values of $\lambda$ under consideration. Under these properties, $M(\Omega)$ contains an interval described by the Dini derivatives of $\mathcal{J}$ and, when $\mathcal{J}(\lambda)=o(\lambda+\lambda_1)$ along a sequence $\lambda\to-\lambda_1$ (condition ($A_0$)), or when $\mathcal{J}$ is superlinear at infinity along a sequence (condition ($A_\infty$)), $M(\Omega)$ is an interval starting at $0$, respectively a half-line. Both properties hold under a compactness condition on the nonlinear term, called (f7). These results are applied in \cite{DeGaJeOi_1} to Schr\"odinger equations on $\R^N$, on large domains and on metric graphs, and to a fourth order equation. We shall recall what we need from \cite{DeGaJeOi_1} when it is used, so that the statements of the present paper can be read independently.

Concerning nodal action ground states, the only results on the set of their masses that we are aware of are those of \cite{DeDoGaSe}. For \eqref{eq:DeDoGaSe}, sign-changing solutions are obtained, at fixed $\lambda$, by minimizing the action on the nodal Nehari set, an idea which goes back to Castro, Cossio and Neuberger \cite{CaCoNe}, see also \cite{BaWe,BaWeWi}. In \cite{DeDoGaSe}, the authors prove that the nodal action ground state level vanishes for $\lambda\leq-\lambda_2(\Omega)$, where $\lambda_2(\Omega)$ is the second Dirichlet eigenvalue, that nodal action ground states exist for every $\lambda>-\lambda_2(\Omega)$, and that the set of their masses is $(0,+\infty)$ when $p<2+\frac4N$ and a bounded interval $(0,\mu]$ when $p>2+\frac4N$, see \cite[Theorem 1.1 and Propositions 2.4, 2.8]{DeDoGaSe}. The proofs of \cite{DeDoGaSe} use the homogeneity of the nonlinearity, the boundedness of the domain and the fact that the spectrum of the Dirichlet Laplacian is discrete.

The knowledge of the set of masses of the nodal action ground states has direct consequences on the existence of sign-changing \emph{normalized solutions}, i.e.\ of sign-changing solutions of \eqref{eq:main} with a prescribed mass: every $\mu$ in this set is the mass of such a solution, which is in addition a nodal action ground state, and whose Lagrange multiplier $\lambda$ is localized. The search for normalized solutions has attracted a considerable interest for many years. The standard approach consists in looking for critical points of the energy functional
\begin{equation*}
E(u):=\frac12\|u\|^2-\int_\Omega F(x,u)\,dx=J_\lambda(u)-\frac\lambda2\|u\|^2_{L^2}
\end{equation*}
on the mass constraint, the parameter $\lambda$ appearing as a Lagrange multiplier; we refer to \cite{DeGaJeOi_1} and to the references therein. Most of the available results either concern positive solutions, or give no information on the sign of the solutions. For sign-changing solutions, much less is known. As explained in \cite{DeDoGaSe}, the difficulty already appears at the variational level: a proper variational framework involving the energy is not available, even in the mass subcritical case. Indeed, the infimum of the energy over the functions of mass $\mu$ with $u^+\neq0$ and $u^-\neq0$ coincides with its infimum over the whole mass constraint and is never attained, and prescribing separately the masses of $u^+$ and $u^-$ does not seem to help. Sign-changing normalized solutions have been obtained by imposing symmetries which force the solutions to change sign, see e.g.\ \cite{JeLu19}, and solutions with a prescribed Morse index, which are not necessarily positive, are obtained on bounded domains in \cite{PiVe17}. More recently, the existence of multiple sign-changing normalized solutions with small mass has been proved for the Br\'ezis--Nirenberg problem on bounded domains in \cite{SoZo25} and, in the mass supercritical case, on compact metric graphs in \cite{JeSo26sign}, by methods involving the energy functional only. In all these works, it is not known whether the solutions are nodal action ground states. The normalized solutions of Nehari--Pankov type obtained in \cite{GaWe} change sign when the first eigenfunction of the linear operator is positive; we show in this paper that those obtained in the first spectral gap are nodal action ground states, see Theorem \ref{Thm main intro}. Finally, the sign-changing normalized solutions obtained in \cite{DeDoGaSe} on arbitrary bounded open sets, a problem which, as observed there, was in general open, are nodal action ground states by construction, and it is shown there that, when $p<2+\frac4N$, the least energy normalized nodal solutions are nodal action ground states \cite[Theorem 1.4]{DeDoGaSe}.

Our objective in the present work is to study the set $\Mn$ in the abstract framework described above, with general nonlinearities $f(x,u)$ and without assuming that the linear operator has a discrete spectrum. We thus continue the program started in \cite{DeGaJeOi_1}, namely to give an abstract formulation of the results of \cite{DeDoGaSe}, by treating the nodal part of that paper.

In a first part, Sections \ref{sec:structure} to \ref{sec:existence}, we show that nodal action ground states are sign-changing solutions for every $\lambda\in\R$ (Theorem \ref{Thm critical}), and we consider the range $\lambda>-\lambda_1$, where the action functional has a mountain pass geometry. There, the results follow rather directly from those of \cite{DeGaJeOi_1}, applied to $u^+$ and $u^-$: the abstract results of \cite{DeGaJeOi_1} on the masses hold for the nodal action ground state level $\Jn$ (Theorems \ref{Thm masses}, \ref{Thm A0} and \ref{Thm Ainfty}), and the existence of nodal action ground states and the continuity of $\Jn$ hold under the same compactness condition (f7) as in the one-sign case (Theorem \ref{Thm existence}). However, a new phenomenon appears near $-\lambda_1$: when there is a spectral gap, i.e.\ when $\nu_2>\lambda_1$, the level $\Jn$ stays bounded away from $0$ (Theorem \ref{Thm gap}) and, under a Gagliardo--Nirenberg type condition, all sign-changing solutions with $\lambda>-\lambda_1$ have a mass bounded away from $0$ (Theorem \ref{Thm small masses}). Hence, in that case, nodal solutions with small mass must have a Lagrange multiplier $\lambda\leq-\lambda_1$, in agreement with the results of \cite{DeDoGaSe} for \eqref{eq:DeDoGaSe}.

The main contribution of this paper is to go below $-\lambda_1$, in the abstract framework (Section \ref{sec:beyond}). For $\lambda\leq-\lambda_1$, the quadratic part of the action functional is no longer positive definite and the arguments of \cite{DeGaJeOi_1} do not apply. Under the assumption, called (E), that $\lambda_1$ is attained by a positive function $\varphi_1$, we show that $\nu_2$ is the second min-max level $\lambda_2$ of the quadratic form, which need not be an eigenvalue, and that, under (f7) and when $\nu_2>\lambda_1$, nodal action ground states exist for \emph{every} $\lambda>-\nu_2$ and are, for $\lambda\in(-\nu_2,-\lambda_1]$, exactly the least action solutions (Theorem \ref{Thm main intro}). The set $\Mn$ is then described by the same abstract results, with $-\lambda_1$ replaced by $-\nu_2$ (Theorem \ref{B:Thm masses}); in particular, every positive mass is reached under natural conditions (Proposition \ref{B:Prop A0} and Corollary \ref{NP:Cor masses}). The proof relies on a comparison between the nodal Nehari set and the Nehari--Pankov set of \cite{GaWe}, see Subsection \ref{sec:NP}.

\medbreak
\noindent{\bf Statement of the main results}
\medbreak

As in \cite{DeGaJeOi_1}, two properties play a central role in the study of the set $\Mn$. For an interval $I\subset(-\nu_2,+\infty)$, we consider:
\begin{enumerate}
	\item[{\bf (H1$^{\mathrm{nod}}$)}] for every $\lambda \in I$, there exists a nodal action ground state for $\lambda$;
	\item[{\bf (H2$^{\mathrm{nod}}$)}] the nodal action ground state level $\Jn$ is continuous on $I$.
\end{enumerate}
When (H1$^{\mathrm{nod}}$), resp.\ (H2$^{\mathrm{nod}}$), is satisfied, we say that it holds on $I$. For $\lambda\in\R$ such that $\Jn$ is finite in a neighbourhood of $\lambda$, we consider the lower right and the upper left Dini derivatives
\begin{equation*}
D_+\Jn(\lambda) = \liminf_{\eps\to0^+}\frac{\Jn(\lambda+\eps)-\Jn(\lambda)}{\eps},
\qquad
 D^-\Jn(\lambda) = \limsup_{\eps\to0^-}\frac{\Jn(\lambda+\eps)-\Jn(\lambda)}{\eps}.
\end{equation*}
As $\Jn$ is finite and non-decreasing on $(-\lambda_1,+\infty)$ (see Lemma \ref{Lem Jn monotone}), $D_+\Jn(\lambda)$ and $D^-\Jn(\lambda)$ are defined and take values in $[0,+\infty]$ for every $\lambda>-\lambda_1$; this is also the case on every open interval $I\subset(-\nu_2,+\infty)$ on which (H1$^{\mathrm{nod}}$) and (H2$^{\mathrm{nod}}$) hold, since $\Jn$ is then increasing on $I$, see Section \ref{sec:masses}.

Our first result shows that NAGS are indeed sign-changing solutions.

\begin{theorem}
\label{Thm critical}
Assume (X1), (X2) and (f1)-(f6). Let $\lambda\in\R$ and $u$ be a nodal action ground state for $\lambda$. Then $J_\lambda'(u)=0$, i.e.\ $u$ is a sign-changing solution of
\begin{equation*}
(u,v)_\lambda = \int_\Omega f(x,u)v\,dx \qquad\text{for all } v\in X.
\end{equation*}
\end{theorem}

The next result is the nodal counterpart of \cite[Theorem 1.3]{DeGaJeOi_1}.

\begin{theorem}
\label{Thm masses}
Assume (X1), (X2) and (f1)-(f6). Let $-\nu_2 \leq a < c \leq +\infty$ be such that (H1$^{\mathrm{nod}}$) and (H2$^{\mathrm{nod}}$) hold on $(a,c)$ and there exist $a\leq\underline{\lambda}<\overline{\lambda}<c$ with
\begin{equation*}
\underline{\mu} := 2\,D_+\Jn(\underline{\lambda}) < 2\,D^-\Jn(\overline{\lambda}) =: \overline{\mu},
\end{equation*}
where, in case $\underline{\lambda}=a$, $D_+\Jn(a)$ is defined by the same formula as above with $\Jn(a)$ replaced by $\Jn(a^+):=\lim_{\lambda\to a^+}\Jn(\lambda)$, which exists and is finite since $\Jn$ is positive and increasing on $(a,c)$, see Section \ref{sec:masses}.

Then $(\underline{\mu}, \overline{\mu}) \subset \Mn$. More precisely, for every $\mu\in(\underline{\mu},\overline{\mu})$, there exists $\widetilde{\lambda}\in(\underline{\lambda},\overline{\lambda})$ such that $\Jn$ is differentiable at $\widetilde{\lambda}$, $(\Jn)'(\widetilde{\lambda})=\frac{\mu}{2}$, and every nodal action ground state for $\widetilde{\lambda}$ has mass $\mu$.
\end{theorem}

Only the behaviour of $\Jn$ and the existence of nodal action ground states on $(a,c)$ matter in Theorem \ref{Thm masses}. This local formulation is useful when (H1$^{\mathrm{nod}}$) is only known on a subinterval of $(-\nu_2,+\infty)$, see \cite[Section 3.4]{DeGaJeOi_1} for an example in the one-sign case. When (H1$^{\mathrm{nod}}$) and (H2$^{\mathrm{nod}}$) hold on $(a,c)$, only the condition $\underline{\mu}<\overline{\mu}$ remains to be checked; we use this with $a=-\lambda_1$ and $c=+\infty$ in the proofs of Theorems \ref{Thm A0} and \ref{Thm Ainfty}, and with $a=-\nu_2$ and $c=+\infty$ in the proof of Theorem \ref{B:Thm masses}. In the proofs of Theorem \ref{Thm A0} and of Theorem \ref{B:Thm masses}-(1), it is applied with $\underline{\lambda}=a$; note that only the limit $\Jn(a^+)$ is involved in that case, and not the value of $\Jn$ at $a$.

We shall use the conditions
\begin{enumerate}
    \item[{\bf ($A_0^{\mathrm{nod}}$)}] $\displaystyle\liminf_{\lambda\to-\lambda_1^+}\frac{ \Jn(\lambda)}{\lambda+\lambda_1}=0$;
    \item[{\bf ($A_\infty^{\mathrm{nod}}$)}] $\displaystyle\limsup_{\lambda\to+\infty}\frac{ \Jn(\lambda)}{\lambda}=+\infty$.
\end{enumerate}
As $\Jn$ is non-decreasing and positive, the limit $\Jn(-\lambda_1^+):=\lim_{\lambda\to-\lambda_1^+}\Jn(\lambda)\geq0$ exists. Observe that ($A_0^{\mathrm{nod}}$) implies $\Jn(-\lambda_1^+)=0$ and, by Theorem \ref{Thm gap}, $\nu_2=\lambda_1$, so that $\Mn$ is then the set of masses of the nodal action ground states with $\lambda>-\lambda_1$. The next two results are the nodal counterparts of \cite[Theorems 1.4 and 1.6 and Corollary 1.7]{DeGaJeOi_1}.

\begin{theorem}
\label{Thm A0}
Assume (X1), (X2), (f1)-(f6), that (H1$^{\mathrm{nod}}$) and (H2$^{\mathrm{nod}}$) hold on $(-\lambda_1,+\infty)$, and ($A_0^{\mathrm{nod}}$). Then there exists
\begin{equation*}
\mu^*_{\mathrm{nod}}\geq 2\sup_{\lambda>-\lambda_1} \frac{\Jn(\lambda)}{\lambda+\lambda_1}>0,
\end{equation*}
(with possibly $\mu^*_{\mathrm{nod}}=+\infty$) such that $(0,\mu^*_{\mathrm{nod}})\subset \Mn \subset (0,\mu^*_{\mathrm{nod}}]$; more precisely, $\mu^*_{\mathrm{nod}}=\sup\Mn=2\sup_{\lambda>-\lambda_1}D^-\Jn(\lambda)$. In particular, if ($A_\infty^{\mathrm{nod}}$) holds, then $\Mn=(0,+\infty)$.
\end{theorem}

\begin{theorem}
\label{Thm Ainfty}
Assume (X1), (X2), (f1)-(f6), that (H1$^{\mathrm{nod}}$) and (H2$^{\mathrm{nod}}$) hold on $(-\lambda_1,+\infty)$, and ($A_\infty^{\mathrm{nod}}$). Then there exists
\begin{equation*}
0\leq \mu_*^{\mathrm{nod}}\leq 2\inf_{\lambda>-\lambda_1} \frac{\Jn(\lambda)-\Jn(-\lambda_1^+)}{\lambda+\lambda_1}
\end{equation*}
such that $(\mu_*^{\mathrm{nod}},+\infty)\subset \Mn$ and every nodal action ground state for some $\lambda>-\lambda_1$ has a mass not smaller than $\mu_*^{\mathrm{nod}}$; more precisely, $\mu_*^{\mathrm{nod}}=2\inf_{\lambda>-\lambda_1}D_+\Jn(\lambda)$ is the infimum of the masses of the nodal action ground states with $\lambda>-\lambda_1$. In particular, if $\nu_2=\lambda_1$, then $(\mu_*^{\mathrm{nod}},+\infty)\subset \Mn \subset [\mu_*^{\mathrm{nod}},+\infty)$.
\end{theorem}

The bound on $\mu_*^{\mathrm{nod}}$ in Theorem \ref{Thm Ainfty} is slightly more precise than the one stated in \cite[Theorem 1.6]{DeGaJeOi_1}; it follows from the same proof, see Section \ref{sec:masses}.

As in the one-sign case, see \cite[Theorem 1.8]{DeGaJeOi_1}, conditions (H1$^{\mathrm{nod}}$)-(H2$^{\mathrm{nod}}$) hold on $(-\lambda_1,+\infty)$ under the following compactness condition:
\begin{enumerate}
    \item[{\bf(f7)}] if $\{u_n\}_{n}\subset X$ is such that $u_n \rightharpoonup u$ in $X$, then $\displaystyle\int_{\Omega} f(x,u_n)u_n \,dx \rightarrow \int_{\Omega} f(x,u)u\,dx$.
\end{enumerate}

\begin{theorem}
\label{Thm existence}
Assume (X1), (X2) and (f1)-(f7). Then (H1$^{\mathrm{nod}}$) and (H2$^{\mathrm{nod}}$) hold on $(-\lambda_1,+\infty)$.
\end{theorem}

\begin{remark}
\label{Rem f7}
As in \cite[Remark 1.10]{DeGaJeOi_1}, the compactness condition (f7) is not used in Theorems \ref{Thm critical}, \ref{Thm masses}, \ref{Thm A0} and \ref{Thm Ainfty}, which rely on (H1$^{\mathrm{nod}}$) and (H2$^{\mathrm{nod}}$) instead. It is our general tool to establish (H1$^{\mathrm{nod}}$) and (H2$^{\mathrm{nod}}$) on $(-\lambda_1,+\infty)$, see Theorem \ref{Thm existence}, and to go below $-\lambda_1$, see Theorem \ref{Thm main intro}, and it is used in Propositions \ref{Prop closed} and \ref{Prop complement nod} to show that the endpoint $\mu^*_{\mathrm{nod}}$ belongs to $\Mn$. Hence, when (H1$^{\mathrm{nod}}$) and (H2$^{\mathrm{nod}}$) are known to hold for other reasons, possibly only on an interval, our results on $\Mn$ apply without (f7).
\end{remark}

Concerning ($A_\infty^{\mathrm{nod}}$), we simply have $\Jn\geq 2\mathcal{J}$, so that condition ($A_\infty$) of \cite{DeGaJeOi_1} for $\mathcal{J}$ implies ($A_\infty^{\mathrm{nod}}$), see Proposition \ref{Prop Ainfty}. The situation is different near $-\lambda_1$, where the number $\nu_2\geq\lambda_1$ defined in \eqref{nu2} comes into play. We denote by
\begin{equation}
\label{lambda2}
\lambda_2:=\inf\Big\{\max_{v\in V\setminus\{0\}}\frac{\|v\|^2}{\|v\|_{L^2}^2} \;\Big|\; V\subset X \text{ subspace},\ \dim V=2\Big\}
\end{equation}
the second min-max level of the quadratic form.

\begin{theorem}
\label{Thm gap}
Assume (X1), (X2) and (f1)-(f6). If $\nu_2>\lambda_1$, then there exists $\delta_0>0$ such that $J_\lambda(u)\geq \delta_0$ for all $\lambda>-\lambda_1$ and all $u\in\Nn_\lambda(\Omega)$. In particular $\Jn(\lambda)\geq\delta_0$ for all $\lambda>-\lambda_1$, ($A_0^{\mathrm{nod}}$) does not hold and every sign-changing solution $u$ of $J'_\lambda(u)=0$ with $\lambda>-\lambda_1$ satisfies $J_\lambda(u)\geq\delta_0$.
\end{theorem}

Under a Gagliardo--Nirenberg type condition, the spectral gap also prevents sign-changing solutions with $\lambda>-\lambda_1$ from having a small mass. We consider
\begin{enumerate}
\item[{\bf (GN)}] there exist $q>2$, $\theta\in[0,2)$ and $K>0$ such that $X\subset L^q(\Omega)$ and, for all $v\in X$,
\begin{equation*}
\|v\|^q_{L^q}\leq K\|v\|_{L^2}^{q-\theta}\|v\|^{\theta}
\end{equation*}
and, for every $\eps>0$, there exists $C_\eps>0$ such that $f(x,s)s\leq\eps s^2+C_\eps|s|^q$ for a.e.\ $x\in\Omega$ and all $s\in\R$.
\end{enumerate}
In applications, (GN) follows from the Gagliardo--Nirenberg inequality with $\theta=\frac N2(q-2)$, so that $\theta<2$ means that $q<2+\frac4N$, i.e.\ that $f$ is mass subcritical. Note that only an upper bound on $f(x,s)s$ is required.

\begin{theorem}
\label{Thm small masses}
Assume (X1), (X2), (f1)-(f6) and (GN). If $\nu_2>\lambda_1$, then there exists $m_0>0$ such that $\|u\|^2_{L^2}\geq m_0$ for all $\lambda>-\lambda_1$ and all $u\in\Nn_\lambda(\Omega)$. In particular, every sign-changing solution $u$ of $J'_\lambda(u)=0$ with $\lambda>-\lambda_1$ satisfies $\|u\|^2_{L^2}\geq m_0$. If moreover (H1$^{\mathrm{nod}}$) and (H2$^{\mathrm{nod}}$) hold on $(-\lambda_1,+\infty)$ and ($A_\infty^{\mathrm{nod}}$) holds, then $\mu_*^{\mathrm{nod}}\geq m_0>0$ in Theorem \ref{Thm Ainfty}.
\end{theorem}

\begin{remark}
\label{Rem gap}
(1) We have $\nu_2\geq\lambda_2$, see Remark \ref{Rem nu2}. Hence Theorems \ref{Thm gap} and \ref{Thm small masses} apply whenever $\lambda_2>\lambda_1$. This is the case, for instance, when $X$ is compactly embedded in $L^2(\Omega)$ and $\lambda_1$ is simple, as for bounded domains or compact metric graphs, and also for Schr\"odinger operators on $\R^N$ whose first eigenvalue lies strictly below the essential spectrum, see Section \ref{sec:applications}.

(2) For the model problem \eqref{eq:DeDoGaSe} with $2<p<2+\frac4N$, every $\mu>0$ is the mass of a nodal action ground state, the nodal action ground state level vanishing for $\lambda\leq-\lambda_2(\Omega)$ and tending to $0$ as $\lambda\to-\lambda_2(\Omega)^+$, see \cite[Theorem 1.1-(i) and Propositions 2.4, 2.5]{DeDoGaSe}. Together with Theorem \ref{Thm small masses}, this shows that the nodal solutions with small mass obtained in \cite{DeDoGaSe} have a Lagrange multiplier $\lambda\in(-\lambda_2(\Omega),-\lambda_1(\Omega)]$, see Theorem \ref{S:Thm bounded}-(4).

(3) On the contrary, ($A_0^{\mathrm{nod}}$) may hold when $\nu_2=\lambda_1$, typically when $\lambda_1$ is the bottom of the essential spectrum, as for Schr\"odinger operators on $\R^N$ with decaying potentials. In that case, ($A_0^{\mathrm{nod}}$) has to be checked on each example using sign-changing test functions, see Proposition \ref{S:Prop A0}; an abstract criterion is given in Proposition \ref{B:Prop A0}.
\end{remark}

We now turn to the range $\lambda\leq-\lambda_1$, for which we use the following two assumptions:
\begin{enumerate}
\item[{\bf (f3$'$)}] for a.e.\ $x\in\Omega$, $\displaystyle\lim_{s\to0}\frac{f(x,s)}{s}=0$;
\item[{\bf (E)}] there exists $\varphi_1\in X$ such that $\|\varphi_1\|^2=\lambda_1\|\varphi_1\|^2_{L^2}$ and $\varphi_1>0$ a.e.\ in $\Omega$.
\end{enumerate}
Recall that $\lambda_2$ is the second min-max level defined in \eqref{lambda2}. Our main result is the following.

\begin{theorem}
\label{Thm main intro}
Assume (X1), (X2), (f1)-(f7), (f3$'$) and (E). Then $\nu_2=\lambda_2$. If moreover $\nu_2>\lambda_1$, then:
\begin{enumerate}
\item for every $\lambda>-\nu_2$, there exists a nodal action ground state for $\lambda$, and $\Jn$ is continuous and strictly increasing on $(-\nu_2,+\infty)$;
\item for every $\lambda\in(-\nu_2,-\lambda_1]$, every non-zero critical point of $J_\lambda$ changes sign, and the nodal action ground states for $\lambda$ are the least action solutions for $\lambda$, i.e.
\begin{equation*}
\Jn(\lambda)=\min\big\{J_\lambda(v)\;\big|\;v\in X\setminus\{0\},\ J'_\lambda(v)=0\big\};
\end{equation*}
\item for every $\lambda\in(-\nu_2,-\lambda_1)$, the nodal action ground states for $\lambda$ are exactly the minimizers of $J_\lambda$ on the Nehari--Pankov set of \cite{GaWe}, defined in Subsection \ref{sec:NP}.
\end{enumerate}
\end{theorem}

Theorem \ref{Thm main intro} is contained in Lemma \ref{NP:Lem nu2} and Theorem \ref{NP:Thm main}. The set $\Mn$ is then described in Theorem \ref{B:Thm masses}.

For $\lambda\in(-\nu_2,-\lambda_1)$, the least action solutions of Theorem \ref{Thm main intro} are ground states of Nehari--Pankov type. The use of the corresponding set as a natural constraint for indefinite problems goes back to Pankov \cite{Pa05} and was developed by Szulkin and Weth \cite{SzWe09,SzWe}. In the recent paper \cite{GaWe}, Galant and Weth consider abstract equations $Au=\lambda u+I'(u)$, where $A$ is a self-adjoint operator with compact resolvent, and extend the approach of \cite{DeDoGaSe} to this indefinite setting: for $\lambda$ in a gap between two consecutive eigenvalues of $A$, they show that the masses of the ground states of Nehari--Pankov type form an interval starting at $0$ \cite[Theorem 1.8]{GaWe}, although the set of these ground states may be disconnected. Applied in arbitrarily high spectral gaps, this yields remarkably general existence and multiplicity results for normalized solutions, for instance infinitely many normalized solutions of arbitrary mass on compact metric graphs, without any restriction related to the mass critical exponent. With respect to \cite{GaWe}, where the equation is written with the opposite sign of $\lambda$, Theorem \ref{NP:Thm main} shows that, in the first spectral gap, the ground states of Nehari--Pankov type are exactly the nodal action ground states, and it extends \cite[Theorem 1.7]{GaWe}, for the first gap, to linear operators whose spectrum need not be discrete. Indeed, we do not assume that $X$ is compactly embedded in $L^2(\Omega)$, and the upper end $\lambda_2$ of the gap may be the bottom of the essential spectrum: the only compactness assumption is (f7), which concerns the nonlinear term. The counterpart of \cite[Theorem 1.8]{GaWe} then holds as soon as $\Jn(\lambda)=o(\lambda+\nu_2)$ along a sequence $\lambda\to-\nu_2$, which is the case when $\lambda_2$ is attained (Proposition \ref{B:Prop A0}), but also in situations where it is not (Remark \ref{S:Rem NP}). Moreover, this family of ground states continues, as a family of nodal action ground states, through $\lambda=-\lambda_1$ and up to $+\infty$, so that the masses are described on the whole range $\lambda>-\nu_2$ at once. On the other hand, \cite{GaWe} deals with all the spectral gaps, while our identification is specific to the first one, see Remark \ref{NP:Rem}.

In the last part of the paper, Section \ref{sec:applications}, we apply our abstract results to the Schr\"odinger equation $-\Delta u+V(x)u+\beta u=g(x,u)$, in $\R^N$ with a bounded potential which tends to $0$ at infinity, and on bounded domains. When the bottom of the spectrum of $-\Delta+V$ on $\R^N$ is $0$, there is no spectral gap and the masses of the nodal action ground states fill an interval starting at $0$, which is $(0,+\infty)$ in the mass subcritical case (Theorem \ref{S:Thm zero}); this covers autonomous equations $-\Delta u+\beta u=g(u)$ in the radial setting (Theorem \ref{S:Thm model}). When it is a negative eigenvalue, there is a spectral gap and nodal action ground states exist for every $\beta$ larger than minus the second min-max level of $-\Delta+V$, which may be an eigenvalue or the bottom of the essential spectrum (Theorem \ref{S:Thm NP}). On bounded domains, Theorem \ref{S:Thm bounded} extends to potentials and to non-autonomous, not necessarily odd, nonlinearities the results of \cite{DeDoGaSe} on connected domains, except for the description of the endpoint of the interval of masses in the mass supercritical case, which we leave open.

The paper is organized as follows. In Section \ref{sec:structure} we study the structure of the nodal Nehari set for every $\lambda\in\R$ and prove Theorems \ref{Thm critical} and \ref{Thm gap}. In Section \ref{sec:masses} we prove the results on the set $\Mn$, namely Theorems \ref{Thm masses}, \ref{Thm A0}, \ref{Thm Ainfty} and their counterpart at the threshold $-\nu_2$, as well as Theorem \ref{Thm small masses}. Section \ref{sec:existence} is devoted to the existence of nodal action ground states for $\lambda>-\lambda_1$, i.e.\ to Theorem \ref{Thm existence}. Section \ref{sec:beyond} deals with the range $\lambda\leq-\lambda_1$ and contains the proof of Theorem \ref{Thm main intro}, and Section \ref{sec:applications} is devoted to the applications.

\section{Structure of the nodal Nehari set}
\label{sec:structure}

Throughout this section we assume (X1), (X2) and (f1)-(f6). We recall from \cite{DeGaJeOi_1} that, for $\lambda>-\lambda_1$ and $v\in X\setminus\{0\}$, there exists a unique $t(\lambda,v)>0$ such that $t(\lambda,v)v\in \mathcal{N}_\lambda(\Omega)$, see \cite[Lemma 2.3]{DeGaJeOi_1}, and that the action ground state level satisfies $\mathcal{J}(\lambda)>0$, see \cite[Proposition 2.6]{DeGaJeOi_1}.

For $v\in X\setminus\{0\}$, we set
\begin{equation}
\label{psi}
\psi_v(t):=\frac1{t^2}\int_\Omega f(x,tv)tv\,dx=\int_{\{v\neq0\}}\frac{f(x,tv)}{tv}v^2\,dx,\qquad t>0.
\end{equation}
This function is continuous, as $w\mapsto\int_\Omega F(x,w)\,dx$ belongs to $\mathcal{C}^1(X,\R)$, and strictly increasing by \cite[Lemma 2.2-(1)]{DeGaJeOi_1}, as $\{v\neq0\}$ has positive measure. Moreover, for every $\lambda\in\R$ and $t>0$,
\begin{equation}
\label{psi id}
J'_\lambda(tv)[tv]=t^2\big(\|v\|^2_\lambda-\psi_v(t)\big)\qquad\text{and}\qquad\frac{d}{dt}J_\lambda(tv)=\frac1t\,J'_\lambda(tv)[tv],
\end{equation}
so that $tv\in\mathcal{N}_\lambda(\Omega)$ if and only if $\psi_v(t)=\|v\|^2_\lambda$.

\begin{lemma}
\label{Lem splitting}
For all $\lambda\in\R$ and $u\in X$, we have
\begin{equation*}
\|u\|_\lambda^2 = \|u^+\|_\lambda^2+\|u^-\|_\lambda^2,
\qquad
J_\lambda(u) = J_\lambda(u^+)+J_\lambda(u^-),
\qquad
J_\lambda'(u)[u^\pm] = J_\lambda'(u^\pm)[u^\pm].
\end{equation*}
Moreover $\Nn_\lambda(\Omega)\subset\mathcal{N}_\lambda(\Omega)$, $J_\lambda>0$ on $\mathcal{N}_\lambda(\Omega)$, so that $J_\lambda(u^\pm)>0$ for all $u\in\Nn_\lambda(\Omega)$, and every $u\in X$ with $u^\pm\neq0$ and $J'_\lambda(u)=0$ belongs to $\Nn_\lambda(\Omega)$.
\end{lemma}

\begin{proof}
The first identity follows from Remark \ref{Rem X2}-(2). As $F(x,0)=0$ and, for a.e.\ $x\in\Omega$, either $u(x)=u^+(x)$ and $u^-(x)=0$ or $u(x)=u^-(x)$ and $u^+(x)=0$, we have $F(x,u)=F(x,u^+)+F(x,u^-)$ and $f(x,u)u^\pm=f(x,u^\pm)u^\pm$ a.e.\ in $\Omega$. This gives the second identity and, together with $(u,u^\pm)_\lambda=\|u^\pm\|_\lambda^2$, the third one. If $u\in\Nn_\lambda(\Omega)$, we deduce $J'_\lambda(u)[u]=J'_\lambda(u^+)[u^+]+J'_\lambda(u^-)[u^-]=0$ and $u\neq0$, i.e.\ $u\in\mathcal{N}_\lambda(\Omega)$. If $v\in\mathcal{N}_\lambda(\Omega)$, then $v\neq0$ and $J_\lambda(v)=\int_\Omega\big(\frac12f(x,v)v-F(x,v)\big)dx>0$ by \cite[Lemma 2.2-(2)]{DeGaJeOi_1}. Finally, if $u^\pm\neq0$ and $J'_\lambda(u)=0$, then $J'_\lambda(u^\pm)[u^\pm]=J'_\lambda(u)[u^\pm]=0$, i.e.\ $u^\pm\in\mathcal{N}_\lambda(\Omega)$. None of these arguments uses the sign of $\lambda+\lambda_1$.
\end{proof}

\begin{lemma}
\label{Lem projection}
The following properties hold.
\begin{enumerate}
\item Let $\lambda>-\lambda_1$ and $u\in X$ with $u^\pm\neq0$. The function $u_\lambda := t(\lambda,u^+)u^+ + t(\lambda,u^-)u^-$ belongs to $\Nn_\lambda(\Omega)$ and $(t,s)=(t(\lambda,u^+),t(\lambda,u^-))$ is the unique $(t,s)\in(0,+\infty)^2$ such that $tu^++su^-\in\Nn_\lambda(\Omega)$.
\item For $u\in X$ with $u^\pm\neq0$, the functions $t(\cdot,u^\pm):(-\lambda_1,+\infty)\to(0,+\infty)$ are continuous.
\item Let $\lambda\in\R$ and $v\in\mathcal{N}_\lambda(\Omega)$. Then the function $t\mapsto J'_\lambda(tv)[tv]$ is positive on $(0,1)$ and negative on $(1,+\infty)$, and $J_\lambda(tv)<J_\lambda(v)$ for all $t\in[0,+\infty)\setminus\{1\}$. Consequently, if $u\in\Nn_\lambda(\Omega)$, then, for all $t,s\geq0$ with $(t,s)\neq(1,1)$,
\begin{equation*}
J_\lambda(tu^++su^-)<J_\lambda(u).
\end{equation*}
\item Let $\lambda\in\R$ and $u\in\Nn_\lambda(\Omega)$. There exist $\eps_0>0$ and continuous functions $t_+,t_-:(-\eps_0,\eps_0)\to(0,+\infty)$ with $t_\pm(0)=1$ such that $t_+(\eps)u^++t_-(\eps)u^-\in\Nn_{\lambda+\eps}(\Omega)$ for all $|\eps|<\eps_0$. If $\lambda>-\lambda_1$, then $t_\pm(\eps)=t(\lambda+\eps,u^\pm)$.
\end{enumerate}
\end{lemma}

\begin{proof}
For $t,s>0$, we have $(tu^++su^-)^+=tu^+$ and $(tu^++su^-)^-=su^-$. Hence $tu^++su^-\in\Nn_\lambda(\Omega)$ if and only if $tu^+\in\mathcal{N}_\lambda(\Omega)$ and $su^-\in\mathcal{N}_\lambda(\Omega)$, and (1) follows from \cite[Lemma 2.3-(1)]{DeGaJeOi_1}, while (2) is \cite[Lemma 2.3-(2)]{DeGaJeOi_1}.

(3) As $v\in\mathcal{N}_\lambda(\Omega)$, we have $\psi_v(1)=\|v\|^2_\lambda$. As $\psi_v$ is strictly increasing, \eqref{psi id} shows that $t\mapsto J'_\lambda(tv)[tv]$ is positive on $(0,1)$ and negative on $(1,+\infty)$, and that $J_\lambda(tv)<J_\lambda(v)$ for all $t\in(0,+\infty)\setminus\{1\}$. This is also true for $t=0$ as $J_\lambda(0)=0<J_\lambda(v)$ by Lemma \ref{Lem splitting}. If $u\in\Nn_\lambda(\Omega)$, then $J_\lambda(tu^++su^-) = J_\lambda(tu^+)+J_\lambda(su^-)$ for $t,s\geq0$ by Lemma \ref{Lem splitting}, and the last assertion follows.

(4) Let $v\in\{u^+,u^-\}$. As $\psi_v$ is continuous and strictly increasing, it is a homeomorphism from $(0,+\infty)$ onto an open interval, which contains $\psi_v(1)=\|v\|^2_\lambda$. Hence there exists $\eps_0>0$ such that $t_v(\eps):=\psi_v^{-1}\big(\|v\|^2_\lambda+\eps\|v\|^2_{L^2}\big)$ is well defined for $|\eps|<\eps_0$; it depends continuously on $\eps$, $t_v(0)=1$ and, by \eqref{psi id}, $t_v(\eps)v\in\mathcal{N}_{\lambda+\eps}(\Omega)$. We set $t_\pm:=t_{u^\pm}$. The last assertion follows from the uniqueness of $t(\lambda+\eps,u^\pm)$.
\end{proof}

As a direct consequence of Lemma \ref{Lem projection}, we have the following minimax characterization, which is the nodal counterpart of the identity $c(\lambda)=\mathcal{J}(\lambda)$ of \cite[Proposition 2.7]{DeGaJeOi_1} and is convenient to estimate $\Jn$ with test functions.

\begin{proposition}
\label{Prop minimax}
For all $\lambda>-\lambda_1$,
\begin{align*}
\Jn(\lambda) &= \inf\Big\{\max_{t,s\geq0}J_\lambda(tu^++su^-) \;\Big|\; u\in X,\ u^\pm\neq0\Big\}\\
&= \inf\Big\{\max_{t\geq0}J_\lambda(tu^+)+\max_{s\geq0}J_\lambda(su^-) \;\Big|\; u\in X,\ u^\pm\neq0\Big\}.
\end{align*}
\end{proposition}

\begin{proof}
Let $u\in X$ with $u^\pm\neq0$. By \cite[Lemma 2.3-(3)]{DeGaJeOi_1} applied to $t(\lambda,u^\pm)u^\pm\in\mathcal{N}_\lambda(\Omega)$, we have $\max_{t\geq0}J_\lambda(tu^\pm)=J_\lambda(t(\lambda,u^\pm)u^\pm)$, see also \cite[Proposition 2.7]{DeGaJeOi_1}. Hence, by Lemma \ref{Lem splitting},
$\max_{t,s\geq0}J_\lambda(tu^++su^-) = \max_{t\geq0}J_\lambda(tu^+)+\max_{s\geq0}J_\lambda(su^-) = J_\lambda(t(\lambda,u^+)u^+)+J_\lambda(t(\lambda,u^-)u^-) = J_\lambda(u_\lambda)\geq\Jn(\lambda)$, with $u_\lambda$ given by Lemma \ref{Lem projection}-(1). Conversely, if $u\in\Nn_\lambda(\Omega)$, then $u^\pm\ne 0$ and, by Lemma \ref{Lem projection}-(3), $\max_{t,s\geq0}J_\lambda(tu^++su^-)=J_\lambda(u)$.
\end{proof}

\begin{lemma}
\label{Lem Jn monotone}
The function $\Jn$ is finite and non-decreasing on $(-\lambda_1,+\infty)$, where it satisfies $\Jn(\lambda)\geq2\mathcal{J}(\lambda)>0$. If $-\lambda_1<\lambda<\lambda'$ and a nodal action ground state exists for $\lambda'$, then $\Jn(\lambda)<\Jn(\lambda')$. In particular, if (H1$^{\mathrm{nod}}$) holds on an interval $I\subset(-\lambda_1,+\infty)$, then $\Jn$ is strictly increasing on $I$.
\end{lemma}

\begin{proof}
Let $\lambda>-\lambda_1$. By (X2)-(c) and Lemma \ref{Lem projection}-(1), $\Nn_\lambda(\Omega)\neq\emptyset$, so that $\Jn(\lambda)<+\infty$. If $u\in\Nn_\lambda(\Omega)$, then $u^\pm\in\mathcal{N}_\lambda(\Omega)$ and, by Lemma \ref{Lem splitting}, $J_\lambda(u)=J_\lambda(u^+)+J_\lambda(u^-)\geq2\mathcal{J}(\lambda)$. Taking the infimum gives $\Jn(\lambda)\geq 2\mathcal{J}(\lambda)$, and $\mathcal{J}(\lambda)>0$ by \cite[Proposition 2.6]{DeGaJeOi_1}.

Let $-\lambda_1<\lambda<\lambda'$ and $u\in\Nn_{\lambda'}(\Omega)$. Let $t=t(\lambda,u^+)$ and $s=t(\lambda,u^-)$. As $\|v\|_\lambda<\|v\|_{\lambda'}$ for $v\neq0$, we obtain, using Lemma \ref{Lem projection}-(3) in $\Nn_{\lambda'}(\Omega)$,
\begin{equation}
\label{monotone}
\Jn(\lambda)\leq J_\lambda(tu^++su^-) < J_{\lambda'}(tu^++su^-)\leq J_{\lambda'}(u).
\end{equation}
Taking the infimum over $u\in\Nn_{\lambda'}(\Omega)$ yields $\Jn(\lambda)\leq\Jn(\lambda')$. If a NAGS exists for $\lambda'$, choosing $u$ to be such a NAGS in \eqref{monotone} gives $\Jn(\lambda)<\Jn(\lambda')$.
\end{proof}

The next lemma is one of the places where assumption (X1)-(c) is used in an essential way.

\begin{lemma}
\label{Lem weak signs}
Let $\{u_n\}_n\subset X$ be such that $u_n\rightharpoonup u$ in $X$. Then $u_n^+\rightharpoonup u^+$ and $u_n^-\rightharpoonup u^-$ in $X$.
\end{lemma}

\begin{proof}
By (X2)-(a), $\|u_n^+\|\leq\|u_n\|$, so that $\{u_n^+\}_n$ is bounded. It is enough to prove that every subsequence of $\{u_n^+\}_n$ has a further subsequence converging weakly to $u^+$. Let $\{u_{n_k}\}_k$ be a subsequence. Up to a further subsequence, $u_{n_k}^+\rightharpoonup a$ in $X$ for some $a\in X$ and, applying twice (X1)-(c), up to a further subsequence, $u_{n_k}(x)\to u(x)$ and $u^+_{n_k}(x)\to a(x)$ for a.e.\ $x\in\Omega$. As $u_{n_k}^+(x)=\max\{u_{n_k}(x),0\}\to u^+(x)$, we get $a=u^+$ a.e.\ in $\Omega$, i.e.\ $a=u^+$ in $X$, since $X\subset L^2(\Omega)$ (see the comment following (X1)). The proof for $u_n^-=u_n-u_n^+$ follows.
\end{proof}

We now prove that NAGS are critical points of $J_\lambda$. The argument is classical, see \cite{CaCoNe,BaWe,BaWeWi}; we give it for completeness. We shall use the quantitative deformation lemma \cite[Lemma 2.3]{Wi} in the Hilbert space $(X,\|\cdot\|)$; accordingly, $\|J'_\lambda(v)\|$ denotes the norm of $J'_\lambda(v)$ in the dual of $(X,\|\cdot\|)$. This lemma only requires $J_\lambda\in\mathcal{C}^1(X,\R)$, which holds for every $\lambda\in\R$; in particular, the proof below does not require $\|\cdot\|_\lambda$ to be a norm.

\begin{proof}[Proof of Theorem \ref{Thm critical}]
Let $\lambda\in\R$, let $u$ be a NAGS for $\lambda$ and $c:=J_\lambda(u)=\Jn(\lambda)$. Assume by contradiction that $J'_\lambda(u)\neq0$. By continuity of $J'_\lambda$, there exist $\delta_1>0$ and $\omega>0$ such that $\|J_\lambda'(v)\|\geq\omega$ for all $v\in X$ with $\|v-u\|\leq3\delta_1$.

Let $D:=[\frac12,\frac32]^2$ and $\Phi(t,s):=tu^++su^-$ for $(t,s)\in D$. By Lemma \ref{Lem projection}-(3), $J_\lambda(\Phi(t,s))<c$ for $(t,s)\in D\setminus\{(1,1)\}$ and hence, by compactness of $\partial D$, $m:=\max_{\partial D}J_\lambda\circ\Phi<c$.

\noindent{\it Claim: there exists $\delta\in(0,\delta_1]$ such that, if $(t,s)\in D$ and $\|v-\Phi(t,s)\|\leq\delta$, then $v^+\neq0$ and $v^-\neq0$.} Otherwise, there exist $(t_n,s_n)\in D$ and $v_n\in X$ with $\|v_n-\Phi(t_n,s_n)\|\to0$ and, up to a subsequence, say, $v_n^+=0$ for all $n$. Up to a further subsequence, $(t_n,s_n)\to(t,s)\in D$, so that $v_n\to\Phi(t,s)$ and, by (X2)-(b), $0=v_n^+\to\Phi(t,s)^+=tu^+\neq0$, a contradiction.

Let $\delta$ be given by the Claim, $\eps:=\min\{\frac{c-m}{4},\frac{\omega\delta}{8}\}$ and $S:=\{v\in X\mid\|v-u\|\leq\delta\}$. The closed $2\delta$-neighbourhood of $S$ is $S_{2\delta}=\{v\in X\mid\|v-u\|\leq3\delta\}$ and, as $3\delta\leq3\delta_1$, we have $\|J_\lambda'(v)\|\geq\omega\geq 8\eps/\delta$ for all $v\in S_{2\delta}$, in particular for all $v\in J_\lambda^{-1}([c-2\eps,c+2\eps])\cap S_{2\delta}$, which is the assumption of \cite[Lemma 2.3]{Wi}. This lemma provides $\eta\in\mathcal{C}([0,1]\times X,X)$ such that
\begin{enumerate}
\item[(i)] $\eta(1,v)=v$ if $J_\lambda(v)\notin[c-2\eps,c+2\eps]$;
\item[(ii)] $J_\lambda(\eta(1,v))\leq c-\eps$ if $v\in S$ and $J_\lambda(v)\leq c+\eps$;
\item[(iii)] $\|\eta(1,v)-v\|\leq\delta$ for all $v\in X$;
\item[(iv)] $J_\lambda(\eta(1,v))\leq J_\lambda(v)$ for all $v\in X$.
\end{enumerate}
Define $\gamma(t,s):=\eta(1,\Phi(t,s))$ for $(t,s)\in D$.

\noindent{\it Step 1: $\max_D J_\lambda\circ\gamma<c$.} If $\Phi(t,s)\in S$, then, since $J_\lambda(\Phi(t,s))\leq\max_D J_\lambda\circ\Phi=c$, (ii) gives $J_\lambda(\gamma(t,s))\leq c-\eps$. If $\Phi(t,s)\notin S$, then $(t,s)\neq(1,1)$ and, by (iv), $J_\lambda(\gamma(t,s))\leq J_\lambda(\Phi(t,s))<c$. Step 1 follows by compactness of $D$ and continuity of $J_\lambda\circ\gamma$.

\noindent{\it Step 2: $\gamma(D)\cap\Nn_\lambda(\Omega)\neq\emptyset$.} Define $\Psi_0,\Psi_1:D\to\R^2$ by
\begin{gather*}
\Psi_0(t,s):=\big(J'_\lambda(\Phi(t,s))[\Phi(t,s)^+],\,J'_\lambda(\Phi(t,s))[\Phi(t,s)^-]\big),
\\
\Psi_1(t,s):=\big(J'_\lambda(\gamma(t,s))[\gamma(t,s)^+],\,J'_\lambda(\gamma(t,s))[\gamma(t,s)^-]\big).
\end{gather*}
These maps are continuous by (X2)-(b) and the continuity of $\eta$, $\Phi$ and $J'_\lambda$. By Lemma \ref{Lem splitting}, $\Psi_0(t,s)=(\alpha_+(t),\alpha_-(s))$ with $\alpha_+(t)=J_\lambda'(tu^+)[tu^+]$ and $\alpha_-(s)=J_\lambda'(su^-)[su^-]$. By Lemma \ref{Lem projection}-(3), $\alpha_+(t)>0$ for $t<1$ and $\alpha_+(t)<0$ for $t>1$, and similarly for $\alpha_-$. Hence $0\notin\Psi_0(\partial D)$ and, by the product formula, $\deg(\Psi_0,\mathrm{int}\,D,0)=\deg(\alpha_+,(\frac12,\frac32),0)\cdot\deg(\alpha_-,(\frac12,\frac32),0)=(-1)\cdot(-1)=1$. For $(t,s)\in\partial D$, $J_\lambda(\Phi(t,s))\leq m<c-2\eps$, so that, by (i), $\gamma(t,s)=\Phi(t,s)$ and $\Psi_1=\Psi_0$ on $\partial D$. Therefore $\deg(\Psi_1,\mathrm{int}\,D,0)=1$ and there exists $(t,s)\in\mathrm{int}\,D$ such that $\Psi_1(t,s)=0$. Let $v:=\gamma(t,s)$. By (iii) and the Claim, $v^\pm\neq0$ and, by Lemma \ref{Lem splitting}, $J'_\lambda(v^\pm)[v^\pm]=J'_\lambda(v)[v^\pm]=0$, i.e.\ $v\in\Nn_\lambda(\Omega)$.

Steps 1 and 2 give $v\in\Nn_\lambda(\Omega)$ with $J_\lambda(v)<c=\Jn(\lambda)$, a contradiction.
\end{proof}

We end this section with lower bounds on the nodal Nehari sets, which hold for $\lambda>-\nu_2$. We first prove a uniform smallness property of the nonlinear term near $0$, which refines \cite[(2.6)]{DeGaJeOi_1}.

\begin{lemma}
\label{Lem small}
We have
\begin{equation*}
\limsup_{\|v\|\to0,\ v\neq0}\ \frac{1}{\|v\|^2}\int_\Omega f(x,v)v\,dx\leq0
\qquad\text{and}\qquad
\limsup_{\|v\|\to0,\ v\neq0}\ \frac{1}{\|v\|^2}\int_\Omega F(x,v)\,dx\leq0 .
\end{equation*}
\end{lemma}

\begin{proof}
Let $C_2>0$ be such that $\|v\|_{L^2}\leq C_2\|v\|$ for all $v\in X$, let $\{v_n\}_n\subset X\setminus\{0\}$ with $v_n\to0$ in $X$ and let $\eps>0$. By (f3), there exists $\delta>0$ such that $f(x,s)s\leq\eps s^2$ for a.e.\ $x\in\Omega$ and all $|s|\leq\delta$. The argument of the proof of \cite[(2.6)]{DeGaJeOi_1}, i.e.\ H\"older's inequality on $\{|v_n|\geq\delta\}$, the bound \cite[(2.2)]{DeGaJeOi_1} and the dominated convergence theorem, then gives $\int_\Omega f(x,v_n)v_n\,dx\leq(\eps C_2^2+o(1))\|v_n\|^2$ along a subsequence of any given subsequence, hence for the whole sequence. As $\eps>0$ is arbitrary, the first assertion follows. The second one follows from the first and \cite[Lemma 2.2-(2)]{DeGaJeOi_1}.
\end{proof}

For $\lambda>-\nu_2$, we set
\begin{equation*}
\varrho_\lambda:=\min\Big\{1,1+\frac{\lambda}{\nu_2}\Big\}\in(0,1].
\end{equation*}

\begin{lemma}
\label{B:Lem lower}
Let $\lambda_0>-\nu_2$. There exist $r>0$ and $\delta>0$ such that, for all $\lambda\geq\lambda_0$:
\begin{enumerate}
\item if $w\in X\setminus\{0\}$ satisfies $\|w\|^2\geq\nu_2\|w\|^2_{L^2}$, then $\|w\|_\lambda^2\geq \varrho_{\lambda_0}\|w\|^2$; if moreover $w\in\mathcal{N}_\lambda(\Omega)$, then $\|w\|\geq r$ and $J_\lambda(w)\geq\delta$;
\item for every $u\in\Nn_\lambda(\Omega)$, there exists $w\in\{u^+,u^-\}$ with $\|w\|^2\geq\nu_2\|w\|^2_{L^2}$, so that $\|w\|^2_\lambda\geq \varrho_{\lambda_0}r^2$ and $J_\lambda(u)>J_\lambda(w)\geq\delta$. In particular $\Jn(\lambda)\geq\delta$.
\end{enumerate}
\end{lemma}

\begin{proof}
(1) If $\lambda\geq0$, $\|w\|^2_\lambda\geq\|w\|^2$. If $\lambda_0\leq\lambda<0$, as $\|w\|^2_{L^2}\leq\nu_2^{-1}\|w\|^2$, $\|w\|^2_\lambda\geq(1+\lambda_0/\nu_2)\|w\|^2$. Let $c:=\varrho_{\lambda_0}$. By Lemma \ref{Lem small}, there exists $r>0$ such that $\int_\Omega f(x,v)v\,dx\leq\frac c2\|v\|^2$ and $\int_\Omega F(x,v)\,dx\leq\frac c4\|v\|^2$ for all $v\in X$ with $0<\|v\|\leq r$. If $w\in\mathcal{N}_\lambda(\Omega)$ and $\|w\|\leq r$, then $c\|w\|^2\leq\|w\|^2_\lambda=\int_\Omega f(x,w)w\,dx\leq\frac c2\|w\|^2$, a contradiction. Hence $\|w\|>r$ and, by Lemma \ref{Lem projection}-(3), $J_\lambda(w)\geq J_\lambda(\frac r{\|w\|}w)\geq\frac c2r^2-\frac c4r^2=:\delta$.

(2) By definition of $\nu_2$, $\|w\|^2\geq\nu_2\|w\|^2_{L^2}$ for $w=u^+$ or for $w=u^-$. The conclusion follows from (1) and Lemma \ref{Lem splitting}.
\end{proof}

\begin{proof}[Proof of Theorem \ref{Thm gap}]
As $\nu_2>\lambda_1$, we can apply Lemma \ref{B:Lem lower} with $\lambda_0=-\lambda_1$, which gives $J_\lambda(u)\geq\delta_0:=\delta$ for all $\lambda>-\lambda_1$ and all $u\in\Nn_\lambda(\Omega)$, and thus $\Jn(\lambda)\geq\delta_0$. Finally, by Lemma \ref{Lem splitting}, every sign-changing solution of $J'_\lambda(u)=0$ belongs to $\Nn_\lambda(\Omega)$.
\end{proof}

We end this section with a remark on the number $\nu_2$ defined in \eqref{nu2}.

\begin{remark}
\label{Rem nu2}
Let $u\in X$ with $u^\pm\neq0$ and $V=\mathrm{span}\{u^+,u^-\}$, which has dimension $2$. For $(\xi,\eta)\neq(0,0)$, by (X2)-(a) and Remark \ref{Rem X2}-(2),
\begin{equation*}
\frac{\|\xi u^++\eta u^-\|^2}{\|\xi u^++\eta u^-\|^2_{L^2}}=\frac{\xi^2\|u^+\|^2+\eta^2\|u^-\|^2}{\xi^2\|u^+\|^2_{L^2}+\eta^2\|u^-\|^2_{L^2}}\leq\max\Big(\frac{\|u^+\|^2}{\|u^+\|^2_{L^2}},\frac{\|u^-\|^2}{\|u^-\|^2_{L^2}}\Big).
\end{equation*}
This shows that $\lambda_2\leq\nu_2$, with $\lambda_2$ defined in \eqref{lambda2}. If there exists a sign-changing $\varphi_2\in X$ such that $(\varphi_2,v)=\lambda_2(\varphi_2,v)_2$ for all $v\in X$ (as for the Dirichlet Laplacian on a bounded domain), then testing with $v=\varphi_2^\pm$ and using $(\varphi_2,\varphi_2^\pm)=\|\varphi_2^\pm\|^2$ gives $\|\varphi_2^\pm\|^2=\lambda_2\|\varphi_2^\pm\|^2_{L^2}$, so that $\nu_2=\lambda_2$.
\end{remark}

\section{Information on the set $\Mn$}
\label{sec:masses}

Throughout this section, we assume (X1), (X2) and (f1)-(f6). For $\lambda\in\R$, let
\begin{equation*}
\Qn(\lambda):=\{\|u\|_{L^2}^2\mid u\text{ is a NAGS for }\lambda\},
\qquad\text{so that}\qquad \Mn=\bigcup_{\lambda>-\nu_2}\Qn(\lambda).
\end{equation*}

\begin{proposition}
\label{Prop Dini}
Let $\lambda\in\R$ be such that $\Qn(\lambda)\neq\emptyset$, i.e.\ such that a nodal action ground state for $\lambda$ exists. Then $\Jn$ is finite in a neighbourhood of $\lambda$ and
\begin{multline*}
\limsup_{\eps\to0^+}\frac{\Jn(\lambda+\eps)-\Jn(\lambda)}{\eps}\leq\frac12\inf\Qn(\lambda)\\\leq\frac12\sup\Qn(\lambda)\leq\liminf_{\eps\to0^-}\frac{\Jn(\lambda+\eps)-\Jn(\lambda)}{\eps}.
\end{multline*}
\end{proposition}

\begin{proof}
Let $u$ be a NAGS for $\lambda$, let $\eps_0$ and $t_\pm$ be given by Lemma \ref{Lem projection}-(4) and, for $|\eps|<\eps_0$, let $t_\eps:=t_+(\eps)$, $s_\eps:=t_-(\eps)$ and $w_\eps:=t_\eps u^++s_\eps u^-\in\Nn_{\lambda+\eps}(\Omega)$; in particular, $\Jn(\lambda+\eps)<+\infty$. By Lemma \ref{Lem projection}-(3),
\begin{multline*}
\Jn(\lambda+\eps)-\Jn(\lambda)\leq J_{\lambda+\eps}(w_\eps)-J_\lambda(u)=J_\lambda(w_\eps)-J_\lambda(u)+\frac{\eps}{2}\|w_\eps\|^2_{L^2}\\\leq\frac{\eps}{2}\big(t_\eps^2\|u^+\|^2_{L^2}+s_\eps^2\|u^-\|^2_{L^2}\big).
\end{multline*}
By the continuity of $t_\pm$, $t_\eps\to1$ and $s_\eps\to1$ as $\eps\to0$. Dividing by $\eps>0$ and by $\eps<0$, we obtain
\begin{equation*}
\limsup_{\eps\to0^+}\frac{\Jn(\lambda+\eps)-\Jn(\lambda)}{\eps}\leq\frac12\|u\|^2_{L^2}\leq\liminf_{\eps\to0^-}\frac{\Jn(\lambda+\eps)-\Jn(\lambda)}{\eps}.
\end{equation*}
As this holds for every NAGS $u$ for $\lambda$, the proof is complete.
\end{proof}

We recall the following classical facts on Dini derivatives of continuous functions, see for example \cite[Appendix I]{RoHaLa}: if $\varphi:[\sigma,\tau]\to\R$ is continuous and $m,K\in\R$, then
\begin{equation}
\label{Dini}
\begin{array}{l}
\displaystyle \liminf_{\eps\to0^+}\frac{\varphi(\lambda+\eps)-\varphi(\lambda)}{\eps}\geq m \ \text{ for all } \lambda\in[\sigma,\tau) \ \Longrightarrow\ \varphi(\tau)-\varphi(\sigma)\geq m(\tau-\sigma),
\\[4mm]
\displaystyle \liminf_{\eps\to0^-}\frac{\varphi(\lambda+\eps)-\varphi(\lambda)}{\eps}\leq K \ \text{ for all } \lambda\in(\sigma,\tau] \ \Longrightarrow\ \varphi(\tau)-\varphi(\sigma)\leq K(\tau-\sigma).
\end{array}
\end{equation}

We now state the abstract result on the set $\Mn$ at the threshold $-\nu_2$, of which Theorems \ref{Thm A0} and \ref{Thm Ainfty} are the counterparts at the threshold $-\lambda_1$. We consider the condition
\begin{enumerate}
\item[{\bf ($A_{0,*}$)}] $\displaystyle\liminf_{\lambda\to-\nu_2^+}\frac{\Jn(\lambda)}{\lambda+\nu_2}=0$.
\end{enumerate}
When $\nu_2=\lambda_1$, this is ($A_0^{\mathrm{nod}}$). By Lemma \ref{B:Lem lower}, $\Jn$ is bounded away from $0$ on $[\lambda_0,+\infty)$ for every $\lambda_0>-\nu_2$, so that $-\nu_2$ is the only point at which a condition of this type may hold. We shall see in Section \ref{sec:beyond} that, when $\nu_2>\lambda_1$, (H1$^{\mathrm{nod}}$) and (H2$^{\mathrm{nod}}$) hold on $(-\nu_2,+\infty)$ under (E), (f3$'$) and (f7), see Theorem \ref{NP:Thm main}.

\begin{theorem}
\label{B:Thm masses}
Assume (X1), (X2), (f1)-(f6) and that (H1$^{\mathrm{nod}}$) and (H2$^{\mathrm{nod}}$) hold on $(-\nu_2,+\infty)$. Then $\Jn$ is strictly increasing on $(-\nu_2,+\infty)$ and:
\begin{enumerate}
\item if ($A_{0,*}$) holds, there exists $\mu^*_{\mathrm{nod}}\in(0,+\infty]$, with $\mu^*_{\mathrm{nod}}\geq2\sup_{\lambda>-\nu_2}\frac{\Jn(\lambda)}{\lambda+\nu_2}$, such that $(0,\mu^*_{\mathrm{nod}})\subset \Mn\subset(0,\mu^*_{\mathrm{nod}}]$;
\item if ($A_\infty^{\mathrm{nod}}$) holds, there exists $\mu_*^{\mathrm{nod}}\geq0$, with $\mu_*^{\mathrm{nod}}\leq2\inf_{\lambda>-\nu_2}\frac{\Jn(\lambda)-\Jn(-\nu_2^+)}{\lambda+\nu_2}$, where $\Jn(-\nu_2^+):=\lim_{\lambda\to-\nu_2^+}\Jn(\lambda)$, such that $(\mu_*^{\mathrm{nod}},+\infty)\subset \Mn\subset[\mu_*^{\mathrm{nod}},+\infty)$;
\item if ($A_{0,*}$) and ($A_\infty^{\mathrm{nod}}$) hold, then $\Mn=(0,+\infty)$.
\end{enumerate}
When $\nu_2=\lambda_1$, (1) and (2) are Theorems \ref{Thm A0} and \ref{Thm Ainfty}.
\end{theorem}

\begin{proof}[Proof of Theorems \ref{Thm masses}, \ref{Thm A0}, \ref{Thm Ainfty} and \ref{B:Thm masses}]
Let $I\subset(-\nu_2,+\infty)$ be an open interval on which (H1$^{\mathrm{nod}}$) and (H2$^{\mathrm{nod}}$) hold. We first show that $\Jn$ is positive and strictly increasing on $I$. The positivity follows from (H1$^{\mathrm{nod}}$) and Lemma \ref{Lem splitting}. By Proposition \ref{Prop Dini} and (H1$^{\mathrm{nod}}$), the lower left Dini derivative $D_-\Jn(\lambda):=\liminf_{\eps\to0^-}\frac{\Jn(\lambda+\eps)-\Jn(\lambda)}{\eps}$ satisfies $D_-\Jn(\lambda)\geq\frac12\sup\Qn(\lambda)>0$ for every $\lambda\in I$. Let $\lambda'<\lambda''$ in $I$ and $\varphi(s):=-\Jn(-s)$ for $s\in[-\lambda'',-\lambda']$. Then $\varphi$ is continuous and
\begin{equation*}
\liminf_{h\to0^+}\frac{\varphi(s+h)-\varphi(s)}h=D_-\Jn(-s)>0\qquad\text{for all }s\in[-\lambda'',-\lambda'),
\end{equation*}
so that, by \eqref{Dini} with $m=0$, $\varphi(-\lambda')\geq\varphi(-\lambda'')$, i.e.\ $\Jn(\lambda')\leq\Jn(\lambda'')$. Thus $\Jn$ is non-decreasing on $I$. If $\Jn$ were constant on a subinterval, $D_-\Jn$ would vanish at its interior points, a contradiction. Hence $\Jn$ is strictly increasing on $I$. In particular, $D_+\Jn\geq0$ and $D^-\Jn\geq D_-\Jn>0$ on $I$ and, if $a$ denotes the left endpoint of $I$, the limit $\Jn(a^+):=\lim_{\lambda\to a^+}\Jn(\lambda)\geq0$ exists.

Therefore the proofs of \cite[Theorems 1.3, 1.4 and 1.6 and of Corollary 1.7]{DeGaJeOi_1} apply on $I$, with $\mathcal{J}$, (H1), (H2), $D_+\mathcal{J}$, $D^-\mathcal{J}$ and $M(\Omega)$ replaced by $\Jn$, (H1$^{\mathrm{nod}}$), (H2$^{\mathrm{nod}}$), $D_+\Jn$, $D^-\Jn$ and the set $\bigcup_{\lambda\in I}\Qn(\lambda)\subset\Mn$, the value of the level at the left endpoint $a$ of $I$, when it is used, being $\Jn(a^+)$. Indeed, these proofs only use the existence of action ground states and the continuity of the action ground state level on the interval under consideration, the inequalities of \cite[Proposition 2.9]{DeGaJeOi_1}, which are replaced here by Proposition \ref{Prop Dini}, the facts \eqref{Dini}, and the monotonicity and the positivity of the level, which we have just established.

With $I=(a,c)$, we obtain Theorem \ref{Thm masses}. With $I=(-\lambda_1,+\infty)$, and ($A_0$), ($A_\infty$) replaced by ($A_0^{\mathrm{nod}}$), ($A_\infty^{\mathrm{nod}}$), we obtain Theorems \ref{Thm A0} and \ref{Thm Ainfty} for the set $\bigcup_{\lambda>-\lambda_1}\Qn(\lambda)$ of masses of the nodal action ground states with $\lambda>-\lambda_1$. In these proofs, the numbers $\mu^*_{\mathrm{nod}}$ and $\mu_*^{\mathrm{nod}}$ are defined as $2\sup_{\lambda>-\lambda_1}D^-\Jn(\lambda)$ and $2\inf_{\lambda>-\lambda_1}D_+\Jn(\lambda)$, and the inclusions of Theorems \ref{Thm A0} and \ref{Thm Ainfty} show that they are the supremum and the infimum of this set. This set is contained in $\Mn$ and, under ($A_0^{\mathrm{nod}}$), it is equal to $\Mn$, since then $\nu_2=\lambda_1$ by Theorem \ref{Thm gap}. The last assertion of Theorem \ref{Thm A0} follows as in the proof of \cite[Corollary 1.7]{DeGaJeOi_1}: ($A_\infty^{\mathrm{nod}}$) implies that $\sup_{\lambda>-\lambda_1}\Jn(\lambda)/(\lambda+\lambda_1)=+\infty$, so that $\mu^*_{\mathrm{nod}}=+\infty$. Finally, the last step of the proof of \cite[Theorem 1.6]{DeGaJeOi_1} gives $2\big(\Jn(\lambda)-\Jn(-\lambda_1^+)\big)\geq\mu_*^{\mathrm{nod}}(\lambda+\lambda_1)$ for all $\lambda>-\lambda_1$, which is the bound of Theorem \ref{Thm Ainfty}.

With $I=(-\nu_2,+\infty)$, and $-\lambda_1$, ($A_0$), ($A_\infty$) replaced by $-\nu_2$, ($A_{0,*}$), ($A_\infty^{\mathrm{nod}}$), we obtain (1) and (2) of Theorem \ref{B:Thm masses}; the limit $\Jn(-\nu_2^+)$ exists by monotonicity. Finally, (3) follows from (1), since ($A_\infty^{\mathrm{nod}}$) implies that the supremum in (1) is infinite.
\end{proof}

We end this section with a sufficient condition for ($A_\infty^{\mathrm{nod}}$) and with the proof of Theorem \ref{Thm small masses}. Recall from \cite[Section 2.6]{DeGaJeOi_1} that
\begin{equation*}
E(u)=\frac12\|u\|^2-\int_\Omega F(x,u)\,dx,
\qquad
\mathcal{E}(\mu)=\inf\{E(v)\mid v\in X,\ \|v\|^2_{L^2}=\mu\}.
\end{equation*}

\begin{proposition}
\label{Prop Ainfty}
For all $\lambda>-\lambda_1$ and $\mu>0$, $\Jn(\lambda)\geq2\mathcal{J}(\lambda)\geq 2\mathcal{E}(\mu)+\lambda\mu$. Consequently, if condition ($A_\infty$) of \cite{DeGaJeOi_1} holds for $\mathcal{J}$, or if $\mathcal{E}(\mu)>-\infty$ for all $\mu>0$, then ($A_\infty^{\mathrm{nod}}$) holds and in fact $\displaystyle\lim_{\lambda\to+\infty}\frac{\Jn(\lambda)}{\lambda}=+\infty$ in the second case.
\end{proposition}

\begin{proof}
The first inequality is Lemma \ref{Lem Jn monotone} and the second one follows from \cite[Lemma 2.24]{DeGaJeOi_1}. The consequences are then immediate, see \cite[Proposition 2.25]{DeGaJeOi_1}.
\end{proof}

\begin{proof}[Proof of Theorem \ref{Thm small masses}]
Let $c:=1-\frac{\lambda_1}{\nu_2}\in(0,1)$ and let $q$, $\theta$, $K$ be given by (GN). Applying (GN) with $\eps:=\frac{c\lambda_1}{2}$, we have, for all $w\in X$,
\begin{equation}
\label{GN f}
\int_\Omega f(x,w)w\,dx\leq\frac{c\lambda_1}{2}\|w\|^2_{L^2}+C_\eps\|w\|^q_{L^q}\leq\frac c2\|w\|^2+C_\eps K\|w\|_{L^2}^{q-\theta}\|w\|^\theta .
\end{equation}
Let $\lambda>-\lambda_1$ and $u\in\Nn_\lambda(\Omega)$. By Lemma \ref{B:Lem lower}, applied with $\lambda_0=-\lambda_1$, there exists $w\in\{u^+,u^-\}$ such that $\|w\|_\lambda^2\geq \varrho_{-\lambda_1}\|w\|^2=c\|w\|^2$. As $w\in\mathcal{N}_\lambda(\Omega)$, we deduce from \eqref{GN f} that
\begin{equation}
\label{GN w}
\frac c2\|w\|^{2-\theta}\leq C_\eps K\|w\|_{L^2}^{q-\theta}.
\end{equation}
Using $\|w\|_{L^2}\leq\lambda_1^{-1/2}\|w\|$, we first obtain $\frac c2\|w\|^{2-\theta}\leq C_\eps K\lambda_1^{-\frac{q-\theta}2}\|w\|^{q-\theta}$, i.e.\ $\|w\|\geq r_0:=\big(\frac{c\,\lambda_1^{(q-\theta)/2}}{2C_\eps K}\big)^{\frac1{q-2}}$. Then, as $2-\theta>0$ and $q-\theta>0$, \eqref{GN w} gives
\begin{equation*}
\|u\|^2_{L^2}\geq\|w\|^2_{L^2}\geq m_0:=\Big(\frac{c\,r_0^{2-\theta}}{2C_\eps K}\Big)^{\frac{2}{q-\theta}}>0 .
\end{equation*}
By Lemma \ref{Lem splitting}, every sign-changing solution $u$ of $J'_\lambda(u)=0$ belongs to $\Nn_\lambda(\Omega)$ and thus satisfies $\|u\|^2_{L^2}\geq m_0$. The last assertion follows as, by Theorem \ref{Thm Ainfty}, $\mu_*^{\mathrm{nod}}$ is the infimum of the masses of the nodal action ground states with $\lambda>-\lambda_1$.
\end{proof}

\section{Existence of nodal action ground states and continuity of $\Jn$}
\label{sec:existence}

Throughout this section, we assume (X1), (X2) and (f1)-(f6). Theorem \ref{Thm existence} is obtained by combining Theorem \ref{Thm existence NAGS} (existence) and Proposition \ref{Prop cont f7} (continuity) below. We start with a refinement of \cite[Lemma 2.17]{DeGaJeOi_1}: the inequality is strict when $\tau<1$.

\begin{lemma}
\label{Lem strict}
Let $\{\lambda_n\}_n\subset(-\lambda_1,+\infty)$ and $\{v_n\}_n$ with $v_n\in\mathcal{N}_{\lambda_n}(\Omega)$ be such that $v_n\rightharpoonup v$ in $X$ with $v\neq0$. Let $\overline\lambda>-\lambda_1$ be such that $\tau:=t(\overline\lambda,v)\leq1$. Then
\begin{equation*}
J_{\overline\lambda}(\tau v)\leq\liminf_{n\to\infty}J_{\lambda_n}(v_n),
\end{equation*}
and the inequality is strict if $\tau<1$.
\end{lemma}

\begin{proof}
We may assume that $\ell:=\liminf_{n}J_{\lambda_n}(v_n)<+\infty$. Choosing a subsequence along which $J_{\lambda_n}(v_n)\to\ell$ and then, by (X1)-(c), a further subsequence, we may assume that $J_{\lambda_n}(v_n)\to\ell$ and $v_n(x)\to v(x)$ for a.e.\ $x\in\Omega$; the assumptions of the lemma are preserved along subsequences. By \cite[Lemma 2.2]{DeGaJeOi_1}, for a.e.\ $x\in\Omega$ and all $n$,
\begin{equation*}
A_n(x):=\tfrac12 f(x,\tau v_n)\tau v_n-F(x,\tau v_n)\geq0,
\qquad
B_n(x):=\tfrac12\big(\tau^2 f(x,v_n)v_n-f(x,\tau v_n)\tau v_n\big)\geq0 ,
\end{equation*}
where, for $B_n$, we used that $\frac{f(x,\tau s)}{\tau s}\leq\frac{f(x,s)}{s}$ for $s\neq0$, as $\tau\leq1$. By (f1)-(f2), $A_n,B_n\in L^1(\Omega)$. Moreover, as $v_n\in\mathcal{N}_{\lambda_n}(\Omega)$ and by \cite[Lemma 2.3-(3)]{DeGaJeOi_1},
\begin{equation*}
\int_\Omega (A_n+B_n)\,dx = \frac{\tau^2}{2}\|v_n\|^2_{\lambda_n}-\int_\Omega F(x,\tau v_n)\,dx = J_{\lambda_n}(\tau v_n)\leq J_{\lambda_n}(v_n).
\end{equation*}
By (f1) and Fatou's Lemma applied to $A_n$ and $B_n$ separately, we deduce
\begin{equation*}
\ell\geq \int_\Omega\Big(\tfrac12 f(x,\tau v)\tau v-F(x,\tau v)\Big)dx + \frac12\int_\Omega\big(\tau^2 f(x,v)v-f(x,\tau v)\tau v\big)\,dx.
\end{equation*}
As $\tau v\in\mathcal{N}_{\overline\lambda}(\Omega)$, the first integral is $J_{\overline\lambda}(\tau v)$. The second one is non-negative and, if $\tau<1$, it is positive, as its integrand is positive on $\{v\neq0\}$ by \cite[Lemma 2.2-(1)]{DeGaJeOi_1}, and $\{v\neq 0\}$ has positive measure.
\end{proof}

\begin{lemma}
\label{Lem bounded}
Assume (f7). Let $K\subset(-\lambda_1,+\infty)$ be compact and $C>0$. If $\{\lambda_n\}_n\subset K$ and $u_n\in\Nn_{\lambda_n}(\Omega)$ satisfy $J_{\lambda_n}(u_n)\leq C$, then $\{u_n\}_n$ is bounded in $X$.
\end{lemma}

\begin{proof}
By Lemma \ref{Lem splitting}, $J_{\lambda_n}(u_n^\pm)< J_{\lambda_n}(u_n)\leq C$ with $u_n^\pm\in\mathcal{N}_{\lambda_n}(\Omega)$. By \cite[Lemma 2.15]{DeGaJeOi_1}, $\{u_n^+\}_n$ and $\{u_n^-\}_n$ are bounded, and so is $\{u_n\}_n$ as $\|u_n\|^2=\|u_n^+\|^2+\|u_n^-\|^2$.
\end{proof}

\begin{lemma}
\label{Lem weak limit}
Assume (f7). Let $\{\lambda_n\}_n\subset(-\lambda_1,+\infty)$ with $\lambda_n\to\overline\lambda\in(-\lambda_1,+\infty)$ and $u_n\in\Nn_{\lambda_n}(\Omega)$ with $u_n\rightharpoonup u$ in $X$. Then $u^+\neq0$, $u^-\neq0$, $t(\overline\lambda,u^\pm)\leq1$ and
\begin{equation}
\label{liminf nod}
\Jn(\overline\lambda)\leq J_{\overline\lambda}\big(t(\overline\lambda,u^+)u^++t(\overline\lambda,u^-)u^-\big)\leq\liminf_{n\to\infty}J_{\lambda_n}(u_n).
\end{equation}
Moreover the second inequality in \eqref{liminf nod} is strict if $t(\overline\lambda,u^+)<1$ or $t(\overline\lambda,u^-)<1$.
\end{lemma}

\begin{proof}
By Lemma \ref{Lem weak signs}, $u_n^\pm\rightharpoonup u^\pm$ in $X$, with $u_n^\pm\in\mathcal{N}_{\lambda_n}(\Omega)$. By \cite[Lemma 2.16]{DeGaJeOi_1} applied to $\{u_n^+\}_n$ and to $\{u_n^-\}_n$, we have $u^\pm\neq0$ and $t(\overline\lambda,u^\pm)\leq1$. Set $w:=t(\overline\lambda,u^+)u^++t(\overline\lambda,u^-)u^-\in\Nn_{\overline\lambda}(\Omega)$. By Lemmas \ref{Lem splitting} and \ref{Lem strict},
\begin{equation*}
J_{\overline\lambda}(w)=J_{\overline\lambda}(t(\overline\lambda,u^+)u^+)+J_{\overline\lambda}(t(\overline\lambda,u^-)u^-)
\leq \liminf_{n}J_{\lambda_n}(u_n^+)+\liminf_{n}J_{\lambda_n}(u_n^-)
\leq \liminf_{n}J_{\lambda_n}(u_n),
\end{equation*}
the first inequality being strict if $t(\overline\lambda,u^+)<1$ or $t(\overline\lambda,u^-)<1$.
\end{proof}

\begin{theorem}
\label{Thm existence NAGS}
Assume (f7). Then, for every $\lambda>-\lambda_1$, there exists a nodal action ground state for $\lambda$, i.e.\ (H1$^{\mathrm{nod}}$) holds on $(-\lambda_1,+\infty)$.
\end{theorem}

\begin{proof}
Let $\lambda>-\lambda_1$ and $\{u_n\}_n\subset\Nn_\lambda(\Omega)$ be such that $J_\lambda(u_n)\to\Jn(\lambda)$. By Lemma \ref{Lem bounded} (with $K=\{\lambda\}$), $\{u_n\}_n$ is bounded and, up to a subsequence, $u_n\rightharpoonup u$ in $X$. By Lemma \ref{Lem weak limit} (with $\lambda_n=\lambda$), $w:=t(\lambda,u^+)u^++t(\lambda,u^-)u^-\in\Nn_\lambda(\Omega)$ satisfies
$\Jn(\lambda)\leq J_\lambda(w)\leq\liminf_n J_\lambda(u_n)=\Jn(\lambda)$. Thus $w$ is a NAGS for $\lambda$. Note that, by the strict inequality in Lemma \ref{Lem weak limit}, we have in fact $t(\lambda,u^\pm)=1$, i.e.\ $w=u$.
\end{proof}

\begin{proposition}
\label{Prop usc}
For every $\overline\lambda\in\R$, $\displaystyle\limsup_{\lambda\to\overline\lambda}\Jn(\lambda)\leq\Jn(\overline\lambda)$.
\end{proposition}

\begin{proof}
If $\Nn_{\overline\lambda}(\Omega)=\emptyset$, there is nothing to prove. Let $u\in\Nn_{\overline\lambda}(\Omega)$ and let $\eps_0$ and $t_\pm$ be given by Lemma \ref{Lem projection}-(4). For $|\eps|<\eps_0$, $w_\eps:=t_+(\eps)u^++t_-(\eps)u^-$ belongs to $\Nn_{\overline\lambda+\eps}(\Omega)$, and $w_\eps\to u$ in $X$ as $\eps\to0$. As $(\lambda,v)\mapsto J_\lambda(v)$ is continuous on $\R\times X$ by (f1)-(f2), we obtain
\begin{equation*}
\limsup_{\lambda\to\overline\lambda}\Jn(\lambda)\leq\lim_{\eps\to0}J_{\overline\lambda+\eps}(w_\eps)=J_{\overline\lambda}(u).
\end{equation*}
The result follows as $u\in\Nn_{\overline\lambda}(\Omega)$ is arbitrary.
\end{proof}

\begin{proposition}
\label{Prop cont f7}
Under the assumptions of Theorem \ref{Thm existence NAGS}, $\Jn$ is continuous on $(-\lambda_1,+\infty)$, i.e.\ (H2$^{\mathrm{nod}}$) holds on $(-\lambda_1,+\infty)$.
\end{proposition}

\begin{proof}
Let $\overline\lambda>-\lambda_1$. By Proposition \ref{Prop usc}, it remains to prove that $\Jn(\overline\lambda)\leq\liminf_{\lambda\to\overline\lambda}\Jn(\lambda)$. Let $\lambda_n\to\overline\lambda$ be such that $\Jn(\lambda_n)\to\liminf_{\lambda\to\overline\lambda}\Jn(\lambda)$ and, by Theorem \ref{Thm existence NAGS}, let $u_n$ be a NAGS for $\lambda_n$. As $\Jn$ is non-decreasing and $\{\lambda_n\}_n$ is contained in a compact subset $K$ of $(-\lambda_1,+\infty)$, $J_{\lambda_n}(u_n)=\Jn(\lambda_n)\leq\Jn(\max K)$. By Lemma \ref{Lem bounded}, up to a subsequence, $u_n\rightharpoonup u$ in $X$ and, by Lemma \ref{Lem weak limit},
$\Jn(\overline\lambda)\leq\liminf_n J_{\lambda_n}(u_n)=\liminf_{\lambda\to\overline\lambda}\Jn(\lambda)$.
\end{proof}

\begin{proof}[Proof of Theorem \ref{Thm existence}]
It follows from Theorem \ref{Thm existence NAGS} and Proposition \ref{Prop cont f7}.
\end{proof}

We end this section with a closedness property of the masses, which is useful to identify the endpoint of $\Mn$, and with the nodal counterpart of \cite[Proposition 2.22]{DeGaJeOi_1}, which shows that, in some cases, the conclusion of Theorem \ref{Thm A0} can be made more precise.

\begin{proposition}
\label{Prop closed}
Under the assumptions of Theorem \ref{Thm existence NAGS}, let $\lambda_n\to\lambda\in(-\lambda_1,+\infty)$ and let $u_n$ be a NAGS for $\lambda_n$. Then, up to a subsequence, $u_n\to u$ in $X$, where $u$ is a NAGS for $\lambda$. In particular, if $\mu_n\in\Qn(\lambda_n)$ and $\mu_n\to\overline\mu$, then $\overline\mu\in\Qn(\lambda)$.
\end{proposition}

\begin{proof}
As in the proof of Proposition \ref{Prop cont f7}, up to a subsequence, $u_n\rightharpoonup u$ in $X$ and, by Lemma \ref{Lem weak limit} and the continuity of $\Jn$,
\begin{equation*}
\Jn(\lambda)\leq J_\lambda\big(t(\lambda,u^+)u^++t(\lambda,u^-)u^-\big)\leq\liminf_n J_{\lambda_n}(u_n)=\lim_n\Jn(\lambda_n)=\Jn(\lambda).
\end{equation*}
By the strict inequality in Lemma \ref{Lem weak limit}, $t(\lambda,u^\pm)=1$, so that $u\in\Nn_\lambda(\Omega)$ is a NAGS for $\lambda$. Moreover, by Lemma \ref{Lem weak signs} and (f7),
\begin{equation*}
\|u_n^\pm\|^2_{\lambda}=\|u_n^\pm\|^2_{\lambda_n}+(\lambda-\lambda_n)\|u_n^\pm\|^2_{L^2}=\int_\Omega f(x,u_n^\pm)u_n^\pm\,dx+o(1)\to\int_\Omega f(x,u^\pm)u^\pm\,dx=\|u^\pm\|^2_\lambda .
\end{equation*}
As $u_n^\pm\rightharpoonup u^\pm$ in the Hilbert space $(X,(\cdot,\cdot)_\lambda)$, we deduce $u_n^\pm\to u^\pm$ and hence $u_n\to u$ in $X$. The last assertion follows from (X1)-(b).
\end{proof}

\begin{proposition}
\label{Prop complement nod}
Suppose that the assumptions of Theorem \ref{Thm existence NAGS} hold, together with ($A_0^{\mathrm{nod}}$). Assume moreover that there exists $\overline C>0$ such that
\begin{equation}
\label{AR nod}
(\lambda+\lambda_1)\|v\|^2_{L^2}\leq\overline C J_\lambda(v)\qquad\text{for all }\lambda>-\lambda_1\text{ and all }v\in\mathcal{N}_\lambda(\Omega),
\end{equation}
and that $\mu^*_{\mathrm{nod}}$ given by Theorem \ref{Thm A0} satisfies
\begin{equation}
\label{bornem nod}
\mu^*_{\mathrm{nod}}>\overline C\limsup_{\lambda\to+\infty}\frac{\Jn(\lambda)}{\lambda+\lambda_1}
\quad\text{and}\quad
\mu^*_{\mathrm{nod}}>\overline C\limsup_{\lambda\to-\lambda_1^+}\frac{\Jn(\lambda)}{\lambda+\lambda_1}.
\end{equation}
Then $\mu^*_{\mathrm{nod}}<+\infty$ and $\Mn=(0,\mu^*_{\mathrm{nod}}]$.
\end{proposition}

\begin{proof}
By Theorems \ref{Thm A0} and \ref{Thm existence}, $(0,\mu^*_{\mathrm{nod}})\subset\Mn\subset(0,\mu^*_{\mathrm{nod}}]$. If $u\in\Nn_\lambda(\Omega)$, then $u^\pm\in\mathcal{N}_\lambda(\Omega)$ and, by \eqref{AR nod} and Lemma \ref{Lem splitting},
\begin{equation*}
(\lambda+\lambda_1)\|u\|^2_{L^2}=(\lambda+\lambda_1)\big(\|u^+\|^2_{L^2}+\|u^-\|^2_{L^2}\big)\leq\overline C\big(J_\lambda(u^+)+J_\lambda(u^-)\big)=\overline CJ_\lambda(u).
\end{equation*}
In particular, if $u$ is a NAGS for $\lambda$, $\|u\|^2_{L^2}\leq\overline C\,\Jn(\lambda)/(\lambda+\lambda_1)$. As ($A_0^{\mathrm{nod}}$) implies $\nu_2=\lambda_1$ by Theorem \ref{Thm gap}, every $\mu\in(0,\mu^*_{\mathrm{nod}})$ is the mass of a NAGS for some $\lambda>-\lambda_1$, and this implies
\begin{equation}
\label{mu star sup}
\mu^*_{\mathrm{nod}}\leq\overline C\sup_{\lambda>-\lambda_1}\frac{\Jn(\lambda)}{\lambda+\lambda_1},
\end{equation}
see \cite[Proposition 2.14]{DeGaJeOi_1} for the one-sign case. By \eqref{bornem nod}, the two upper limits in \eqref{bornem nod} are finite and, as $\Jn$ is continuous on $(-\lambda_1,+\infty)$ by Theorem \ref{Thm existence}, the function $\lambda\mapsto\Jn(\lambda)/(\lambda+\lambda_1)$ is bounded on $(-\lambda_1,+\infty)$. Hence $\mu^*_{\mathrm{nod}}<+\infty$.

Let now $u_n$ be a NAGS for $\lambda_n>-\lambda_1$ with $\mu_n:=\|u_n\|^2_{L^2}\to\mu^*_{\mathrm{nod}}$. As $\mu_n\leq\overline C\,\Jn(\lambda_n)/(\lambda_n+\lambda_1)$, \eqref{bornem nod} implies that $\{\lambda_n\}_n$ is bounded and that, up to a subsequence, $\lambda_n\to\lambda\in(-\lambda_1,+\infty)$. By Proposition \ref{Prop closed}, $\mu^*_{\mathrm{nod}}\in\Qn(\lambda)\subset\Mn$.
\end{proof}

\section{Beyond $-\lambda_1$: nodal action ground states for $\lambda>-\nu_2$}
\label{sec:beyond}

When $\nu_2>\lambda_1$, Theorems \ref{Thm gap} and \ref{Thm small masses} show that the restriction $\lambda>-\lambda_1$ is not natural for nodal problems, see Remark \ref{Rem gap}-(2). In this section we extend the abstract theory to $\lambda>-\nu_2$. For such $\lambda$, a function $u\in\Nn_\lambda(\Omega)$ always has a component $w\in\{u^+,u^-\}$ with $\|w\|^2\geq\nu_2\|w\|^2_{L^2}$, on which the quadratic form $\|\cdot\|_\lambda^2$ is coercive, while the other component may lie in a region where this quadratic form is no longer positive definite. This is the main new difficulty.

Throughout this section, we assume (X1), (X2), (f1)-(f6) and (f3$'$). Thus both the uniform condition (f3) and the pointwise condition (f3$'$) are assumed: (f3) is used through Lemma \ref{B:Lem lower}, and (f3$'$) through Lemma \ref{B:Lem fiber}; (f3$'$) does not imply (f3), which is uniform in $x$. Note that, under (f3$'$) and (f4), $F\geq0$ (see Lemma \ref{B:Lem fiber}-(1)), so that (f6) holds with $A=0$. Condition (f3$'$) holds for instance under (g2) of Section \ref{sec:applications}. Recall that $\|\cdot\|^2_\lambda$, $J_\lambda$, $\mathcal{N}_\lambda(\Omega)$, $\Nn_\lambda(\Omega)$, the level $\Jn(\lambda)\in[0,+\infty]$ and the notion of nodal action ground state are defined for every $\lambda\in\R$, see Section \ref{sec:intro}, and that Lemma \ref{Lem splitting}, Lemma \ref{Lem projection}-(3) and Theorem \ref{Thm critical} hold for every $\lambda\in\R$. For $v\in X\setminus\{0\}$ and $\lambda\in\R$, we set
\begin{equation*}
R(v):=\frac{\|v\|^2}{\|v\|^2_{L^2}},\qquad\text{so that}\qquad\|v\|^2_\lambda=\big(R(v)+\lambda\big)\|v\|^2_{L^2},
\end{equation*}
and
\begin{equation*}
P_\lambda:=\{v\in X\setminus\{0\}\mid\|v\|^2_\lambda>0\}=\{v\in X\setminus\{0\}\mid R(v)>-\lambda\}.
\end{equation*}

\subsection{Fibering maps and first properties}

\begin{lemma}
\label{B:Lem fiber}
The following properties hold.
\begin{enumerate}
\item For a.e.\ $x\in\Omega$ and all $s\neq0$, $f(x,s)s>0$ and $F(x,s)>0$.
\item For $v\in X\setminus\{0\}$, the function $\psi_v$ defined in \eqref{psi} satisfies $\lim_{t\to0^+}\psi_v(t)=0$ and $\lim_{t\to+\infty}\psi_v(t)=+\infty$; hence it is an increasing homeomorphism of $(0,+\infty)$.
\item Let $\lambda\in\R$. Then $\mathcal{N}_\lambda(\Omega)\subset P_\lambda$. For every $v\in P_\lambda$, there exists a unique $t(\lambda,v)>0$ such that $t(\lambda,v)v\in\mathcal{N}_\lambda(\Omega)$; the function $t(\cdot,v)$ is continuous on $(-R(v),+\infty)$; $t(\lambda,v)\leq1$ if and only if $\|v\|^2_\lambda\leq\int_\Omega f(x,v)v\,dx$. Moreover, for $v\in P_\lambda$,
\begin{equation*}
m_\lambda(v):=\max_{t\geq0}J_\lambda(tv)=J_\lambda\big(t(\lambda,v)v\big).
\end{equation*}
The quantities $t(\lambda,v)$ and $m_\lambda(v)$ are only defined for $v\in P_\lambda$.
\end{enumerate}
\end{lemma}

\begin{proof}
(1) Let $x\in\Omega$ be such that (f3$'$) and (f4) hold at $x$. The function $s\mapsto f(x,s)/s$ is strictly increasing on $(0,+\infty)$ by (f4) and tends to $0$ as $s\to0^+$, hence it is positive on $(0,+\infty)$. Similarly, $s\mapsto f(x,s)/|s|=-f(x,s)/s$ is strictly increasing on $(-\infty,0)$ and tends to $0$ as $s\to0^-$, so that $f(x,s)/s>0$ for $s<0$. Thus $f(x,s)s>0$ for $s\neq0$, i.e.\ $f(x,s)$ has the sign of $s$, and $F(x,s)=\int_0^sf(x,\tau)\,d\tau>0$ for $s\neq0$.

(2) By \cite[Lemma 2.2-(2)]{DeGaJeOi_1}, $\psi_v(t)\geq2t^{-2}\int_\Omega F(x,tv)\,dx$, which tends to $+\infty$ as $t\to+\infty$ by \cite[Lemma 2.2-(3)]{DeGaJeOi_1}, applied with $v_n=v$. For a.e.\ $x$ with $v(x)\neq0$, by \cite[Lemma 2.2-(1)]{DeGaJeOi_1}, (f3$'$) and (1), the function $t\mapsto\frac{f(x,tv(x))}{tv(x)}v(x)^2$ is positive, increasing on $(0,1]$, bounded by $f(x,v(x))v(x)\in L^1(\Omega)$ and tends to $0$ as $t\to0^+$. Hence $\psi_v(t)\to0$ by dominated convergence.

(3) If $v\in\mathcal{N}_\lambda(\Omega)$, then $\|v\|^2_\lambda=\int_\Omega f(x,v)v\,dx>0$ by (1). By (2), for $v\in P_\lambda$, $t(\lambda,v)=\psi_v^{-1}(\|v\|^2_\lambda)$ is well defined, unique and continuous with respect to $\lambda\in(-R(v),+\infty)$. As $\psi_v$ is increasing, $t(\lambda,v)\leq1$ if and only if $\|v\|^2_\lambda=\psi_v(t(\lambda,v))\leq\psi_v(1)=\int_\Omega f(x,v)v\,dx$. The last assertion follows from Lemma \ref{Lem projection}-(3), applied to $t(\lambda,v)v\in\mathcal{N}_\lambda(\Omega)$.
\end{proof}

The next proposition extends to every $\lambda\in\R$ Lemma \ref{Lem projection}-(1) and Proposition \ref{Prop minimax}.

\begin{proposition}
\label{B:Prop ext}
Let $\lambda\in\R$.
\begin{enumerate}
\item Let $u\in X$ with $u^\pm\in P_\lambda$. Then $t(\lambda,u^+)u^++t(\lambda,u^-)u^-\in\Nn_\lambda(\Omega)$, and $(t(\lambda,u^+),t(\lambda,u^-))$ is the unique $(t,s)\in(0,+\infty)^2$ such that $tu^++su^-\in\Nn_\lambda(\Omega)$.
\item $\Jn(\lambda)=\inf\big\{m_\lambda(u^+)+m_\lambda(u^-)\;\big|\;u\in X,\ u^\pm\in P_\lambda\big\}$.
\end{enumerate}
\end{proposition}

\begin{proof}
(1) For $t,s>0$, $(tu^++su^-)^+=tu^+$ and $(tu^++su^-)^-=su^-$, so that $tu^++su^-\in\Nn_\lambda(\Omega)$ if and only if $tu^+\in\mathcal{N}_\lambda(\Omega)$ and $su^-\in\mathcal{N}_\lambda(\Omega)$; the assertion follows from Lemma \ref{B:Lem fiber}-(3).

(2) Let $u\in X$ with $u^\pm\in P_\lambda$ and $w:=t(\lambda,u^+)u^++t(\lambda,u^-)u^-$. By Lemma \ref{Lem splitting}, (1) and Lemma \ref{B:Lem fiber}-(3), $m_\lambda(u^+)+m_\lambda(u^-)=J_\lambda(w)\geq\Jn(\lambda)$. Conversely, if $u\in\Nn_\lambda(\Omega)$, then $u^\pm\in\mathcal{N}_\lambda(\Omega)\subset P_\lambda$ and $m_\lambda(u^+)+m_\lambda(u^-)=J_\lambda(u^+)+J_\lambda(u^-)=J_\lambda(u)$.
\end{proof}

\begin{lemma}
\label{B:Lem usc}
If $\Nn_{\lambda_0}(\Omega)\neq\emptyset$ for some $\lambda_0\in\R$, then $\Jn<+\infty$ on $[\lambda_0,+\infty)$.
\end{lemma}

\begin{proof}
If $u\in\Nn_{\lambda_0}(\Omega)$ and $\lambda\geq\lambda_0$, then $u^\pm\in P_{\lambda_0}\subset P_\lambda$, so that $\Nn_\lambda(\Omega)\neq\emptyset$ by Proposition \ref{B:Prop ext}-(1).
\end{proof}

Condition ($A_{0,*}$) of Section \ref{sec:masses} holds as soon as $\nu_2$ is attained in a balanced way. The next proposition does not require $\nu_2>\lambda_1$: when $\nu_2=\lambda_1$, its conclusion is ($A_0^{\mathrm{nod}}$), with a limit instead of a lower limit, and it is the nodal counterpart of \cite[Proposition 2.23]{DeGaJeOi_1}.

\begin{proposition}
\label{B:Prop A0}
Assume that there exists $u_0\in X$ with $u_0^\pm\neq0$ and $R(u_0^+)=R(u_0^-)=\nu_2$. Then
\begin{equation*}
\lim_{\lambda\to-\nu_2^+}\frac{\Jn(\lambda)}{\lambda+\nu_2}=0.
\end{equation*}
\end{proposition}

\begin{proof}
Let $\lambda>-\nu_2$ and $v\in\{u_0^+,u_0^-\}$. Then $\|v\|^2_\lambda=(\lambda+\nu_2)\|v\|^2_{L^2}>0$ and, by Lemma \ref{B:Lem fiber}-(2)-(3) (see the proof of item (3)), $t_\lambda:=t(\lambda,v)=\psi_v^{-1}\big((\lambda+\nu_2)\|v\|^2_{L^2}\big)\to0$ as $\lambda\to-\nu_2^+$. As $F\geq0$ by Lemma \ref{B:Lem fiber}-(1),
\begin{equation*}
m_\lambda(v)=\frac{t_\lambda^2}2\|v\|^2_\lambda-\int_\Omega F(x,t_\lambda v)\,dx\leq\frac{t_\lambda^2}2(\lambda+\nu_2)\|v\|^2_{L^2}=o(\lambda+\nu_2).
\end{equation*}
By Proposition \ref{B:Prop ext}-(2), $0\leq\Jn(\lambda)\leq m_\lambda(u_0^+)+m_\lambda(u_0^-)=o(\lambda+\nu_2)$.
\end{proof}

When $\nu_2=\lambda_1$, the assumption of Proposition \ref{B:Prop A0} means that $\lambda_1$ is attained by two non-zero functions of opposite signs with disjoint supports, as for $H^1_0(\Omega)$ when $\Omega$ is the union of two disjoint congruent domains; this never happens when $\lambda_1$ is simple.

\subsubsection*{Assumption (E) and the identity $\nu_2=\lambda_2$}
In the rest of this subsection, we use assumption (E) of Section \ref{sec:intro}.

\begin{remark}
\label{B:Rem hyp}
(E) holds for instance for $H^1_0(\Omega)$ with the scalar product $\int_\Omega\nabla u\nabla v+\int_\Omega V(x)uv$, $V\in L^\infty(\Omega)$, on a bounded domain (open and connected), and for Schr\"odinger operators on $\R^N$ such that the bottom of the spectrum lies strictly below the essential spectrum: it is then an eigenvalue, and the corresponding eigenfunction can be chosen positive, see \cite[Theorem XIII.48]{ReSi}. If (E) holds, then $(\varphi_1,v)=\lambda_1(\varphi_1,v)_2$ for all $v\in X$, as $\varphi_1$ minimizes the Rayleigh quotient.
\end{remark}

Recall that $(\varphi_1,v)=\lambda_1(\varphi_1,v)_2$ for all $v\in X$, see Remark \ref{B:Rem hyp}, and that $\lambda_2$ is defined in \eqref{lambda2}. We set
\begin{equation*}
E_1:=\R\varphi_1,\qquad E_1^\perp:=\{w\in X\mid(w,\varphi_1)_2=0\}=\{w\in X\mid(w,\varphi_1)=0\},
\end{equation*}
so that $X=E_1\oplus E_1^\perp$, the sum being orthogonal for $(\cdot,\cdot)_\lambda$ for every $\lambda\in\R$, and
\begin{equation}
\label{NP:orth}
\|t\varphi_1+w\|^2_\lambda=t^2(\lambda_1+\lambda)\|\varphi_1\|^2_{L^2}+\|w\|^2_\lambda\qquad\text{for all }t\in\R,\ w\in E_1^\perp,\ \lambda\in\R .
\end{equation}

We show that, under (E), the number $\nu_2$ defined in \eqref{nu2} is always equal to the second min-max level $\lambda_2$, and that the part of the quadratic form $\|\cdot\|^2-\nu_2\|\cdot\|^2_{L^2}$ which may be negative is compact, see \eqref{NP:X3}. In particular, no spectral assumption on $\lambda_2$ is needed below: $\lambda_2$ may be an eigenvalue or not.

\begin{lemma}
\label{NP:Lem nu2}
Assume (X1), (X2) and (E). Then
\begin{equation*}
\nu_2=\lambda_2=\inf\big\{R(w)\;\big|\;w\in E_1^\perp\setminus\{0\}\big\}.
\end{equation*}
Moreover, for every sequence $\{d_n\}_n\subset X$ such that $d_n\rightharpoonup0$ in $X$,
\begin{equation}
\label{NP:X3}
\liminf_{n\to\infty}\big(\|d_n\|^2-\nu_2\|d_n\|^2_{L^2}\big)\geq0 .
\end{equation}
In particular, for every $\lambda\in(-\nu_2,0)$ and $w\in E_1^\perp$,
\begin{equation}
\label{NP:coercive}
\|w\|^2_\lambda\geq\Big(1+\frac{\lambda}{\nu_2}\Big)\|w\|^2=\varrho_\lambda\|w\|^2 ,
\end{equation}
i.e.\ the range $\lambda>-\nu_2$ is exactly the range where the quadratic form $\|\cdot\|^2_\lambda$ is coercive on the hyperplane $E_1^\perp$.
\end{lemma}

\begin{proof}
Let $\lambda_2^\perp:=\inf\{R(w)\mid w\in E_1^\perp\setminus\{0\}\}$; note that $E_1^\perp\neq\{0\}$ by (X2)-(c).

\smallbreak
\noindent{\it Step 1: $\lambda_2=\lambda_2^\perp$.} Every subspace $V\subset X$ of dimension $2$ contains some $w\in E_1^\perp\setminus\{0\}$, so that $\max_{V\setminus\{0\}}R\geq R(w)\geq\lambda_2^\perp$ and thus $\lambda_2\geq\lambda_2^\perp$. Conversely, if $w\in E_1^\perp\setminus\{0\}$ and $V:=\mathrm{span}\{\varphi_1,w\}$, then, by \eqref{NP:orth} with $\lambda=0$ and as $R(w)\geq\lambda_1$,
\begin{equation*}
R(\xi\varphi_1+\eta w)=\frac{\xi^2\lambda_1\|\varphi_1\|^2_{L^2}+\eta^2\|w\|^2}{\xi^2\|\varphi_1\|^2_{L^2}+\eta^2\|w\|^2_{L^2}}\leq R(w)\qquad\text{for all }(\xi,\eta)\in\R^2\text{ with }\eta\neq0,
\end{equation*}
while $R(\xi\varphi_1)=\lambda_1\leq R(w)$ for $\xi\neq0$, so that $\lambda_2\leq R(w)$. Hence $\lambda_2\leq\lambda_2^\perp$.

\smallbreak
\noindent{\it Step 2: $\nu_2\leq\lambda_2^\perp$.} As $\lambda_1\leq\lambda_2^\perp$, we may assume $\nu_2>\lambda_1$. Fix $\nu\in(\lambda_1,\nu_2)$ and let $Q(v):=\|v\|^2-\nu\|v\|^2_{L^2}$ for $v\in X$. We claim that $Q(w)\geq0$ for every $w\in E_1^\perp$. This gives $\lambda_2^\perp\geq\nu$, and Step 2 follows by letting $\nu\to\nu_2$.

Assume by contradiction that $Q(w)<0$ for some $w\in E_1^\perp$, and let $u_t:=w+t\varphi_1$ for $t\in\R$. By \eqref{NP:orth},
\begin{equation}
\label{NP:Qut}
Q(u_t)=Q(w)+t^2(\lambda_1-\nu)\|\varphi_1\|^2_{L^2}\leq Q(w)<0\qquad\text{for all }t\in\R.
\end{equation}
By (X2), $Q(u_t)=Q(u_t^+)+Q(u_t^-)$ and the maps $t\mapsto u_t^\pm$ are continuous from $\R$ into $X$. As $\varphi_1>0$ a.e., $u_t\leq u_{t'}$ a.e.\ for $t<t'$, so that $u_{t'}^-\neq0$ implies $u_t^-\neq0$ and $u_t^+\neq0$ implies $u_{t'}^+\neq0$. Moreover $w\neq0$ and $\int_\Omega w\varphi_1\,dx=0$, so that $w^+\neq0$ and $w^-\neq0$. Hence the sets $\{t\in\R\mid u_t^-\neq0\}$ and $\{t\in\R\mid u_t^+\neq0\}$ contain $0$, are open by the continuity of $t\mapsto u_t^\pm$, and are respectively a lower set and an upper set of $\R$, i.e.
\begin{equation*}
\{t\in\R\mid u_t^-\neq0\}=(-\infty,t_+)\qquad\text{and}\qquad\{t\in\R\mid u_t^+\neq0\}=(t_-,+\infty)
\end{equation*}
for some $-\infty\leq t_-<0<t_+\leq+\infty$. Let $t\in(t_-,t_+)$. As $u_t^\pm\neq0$, the definition of $\nu_2$ gives $\max\{R(u_t^+),R(u_t^-)\}\geq\nu_2>\nu$, i.e.\ $Q(u_t^+)>0$ or $Q(u_t^-)>0$, while, by \eqref{NP:Qut}, $Q(u_t^+)<0$ or $Q(u_t^-)<0$. Therefore the sets
\begin{equation*}
T_\pm:=\{t\in(t_-,t_+)\mid Q(u_t^\pm)<0\}
\end{equation*}
are open, disjoint, and cover the interval $(t_-,t_+)$, so that one of them is empty. Replacing $w$ by $-w$ if necessary (as $-w+t\varphi_1=-u_{-t}$, this exchanges the roles of $u_t^+$ and $u_t^-$ and replaces $(t_-,t_+)$ by $(-t_+,-t_-)$), we may assume that $T_+=\emptyset$, i.e.
\begin{equation}
\label{NP:Qplus}
Q(u_t^+)>0\qquad\text{for all }t\in(t_-,t_+).
\end{equation}
If $t_+=+\infty$, then $u_t/t\to\varphi_1$ in $X$ as $t\to+\infty$ and, by (X2)-(b), $u_t^+/t=(u_t/t)^+\to\varphi_1^+=\varphi_1$, so that $Q(u_t^+)/t^2\to Q(\varphi_1)=(\lambda_1-\nu)\|\varphi_1\|^2_{L^2}<0$, which contradicts \eqref{NP:Qplus}. If $t_+<+\infty$, then $u_{t_+}^-=0$, i.e.\ $u_{t_+}=u_{t_+}^+$, and, letting $t\to t_+^-$ in \eqref{NP:Qplus}, we obtain $Q(u_{t_+})=Q(u_{t_+}^+)\geq0$, which contradicts \eqref{NP:Qut}. This proves the claim.

\smallbreak
\noindent{\it Step 3: conclusion.} By Remark \ref{Rem nu2}, $\nu_2\geq\lambda_2$, and Steps 1 and 2 give $\nu_2\leq\lambda_2^\perp=\lambda_2$. Finally, let $d_n\rightharpoonup0$ in $X$ and write $d_n=c_n\varphi_1+w_n$ with $w_n\in E_1^\perp$ and $c_n=(d_n,\varphi_1)_2/\|\varphi_1\|^2_{L^2}\to0$. By \eqref{NP:orth} and as $\|w_n\|^2\geq\lambda_2^\perp\|w_n\|^2_{L^2}=\nu_2\|w_n\|^2_{L^2}$,
\begin{equation*}
\|d_n\|^2-\nu_2\|d_n\|^2_{L^2}=c_n^2(\lambda_1-\nu_2)\|\varphi_1\|^2_{L^2}+\|w_n\|^2-\nu_2\|w_n\|^2_{L^2}\geq c_n^2(\lambda_1-\nu_2)\|\varphi_1\|^2_{L^2}\to0,
\end{equation*}
which gives \eqref{NP:X3}. Finally, \eqref{NP:coercive} follows from $\|w\|^2_{L^2}\leq\nu_2^{-1}\|w\|^2$ for $w\in E_1^\perp$.
\end{proof}

\subsection{Compactness}
\label{sec:B compact}
Throughout this subsection, we assume (E).

\begin{lemma}
\label{B:Lem X3}
Let $\lambda>-\nu_2$.
\begin{enumerate}
\item If $v_n\rightharpoonup v$ in $X$, then $\displaystyle\liminf_{n\to\infty}\|v_n\|^2_\lambda\geq\|v\|^2_\lambda+\varrho_\lambda\liminf_{n\to\infty}\|v_n-v\|^2$. If moreover $\|v_n\|^2_\lambda\to\|v\|^2_\lambda$, then $v_n\to v$ in $X$.
\item Assume (f7). Let $K\subset(-\nu_2,+\infty)$ be compact and $C>0$. If $\{\lambda_n\}_n\subset K$ and $v_n\in\mathcal{N}_{\lambda_n}(\Omega)$ satisfy $J_{\lambda_n}(v_n)\leq C$, then $\{v_n\}_n$ is bounded in $X$. The same holds for $u_n\in\Nn_{\lambda_n}(\Omega)$.
\end{enumerate}
\end{lemma}

\begin{proof}
(1) Let $d_n:=v_n-v\rightharpoonup0$ in $X$, hence also in $L^2(\Omega)$ by the continuity of the embedding. Then $(v,d_n)\to0$ and $(v,d_n)_2\to0$, so that $\|v_n\|^2_\lambda=\|v\|^2_\lambda+\|d_n\|^2_\lambda+o(1)$. If $\lambda\geq0$, $\|d_n\|^2_\lambda\geq\|d_n\|^2$. If $\lambda<0$,
\begin{equation*}
\|d_n\|^2_\lambda=\Big(1+\frac\lambda{\nu_2}\Big)\|d_n\|^2+\frac{|\lambda|}{\nu_2}\big(\|d_n\|^2-\nu_2\|d_n\|^2_{L^2}\big),
\end{equation*}
and the first assertion follows from \eqref{NP:X3}. If $\|v_n\|^2_\lambda\to\|v\|^2_\lambda$, the first assertion applied to an arbitrary subsequence shows that $\|d_n\|\to0$ along a further subsequence, hence for the whole sequence.

(2) Let $k_-:=\min K$ and assume by contradiction that $\|v_n\|\to+\infty$ along a subsequence. Up to a further subsequence, $\hat v_n:=v_n/\|v_n\|\rightharpoonup\hat v$ in $X$. If $\hat v\neq0$, as $\|\hat v_n\|^2_{\lambda_n}\leq1+\max\{0,\max K\}/\lambda_1$, \cite[Lemma 2.2-(3)]{DeGaJeOi_1} gives $J_{\lambda_n}(v_n)/\|v_n\|^2\to-\infty$, which contradicts $J_{\lambda_n}(v_n)>0$. If $\hat v=0$, \eqref{NP:X3} gives $\limsup_n\|\hat v_n\|^2_{L^2}\leq\nu_2^{-1}$ and hence $\liminf_n\|\hat v_n\|^2_{\lambda_n}\geq \varrho_{k_-}>0$. By Lemma \ref{Lem projection}-(3), \cite[Lemma 2.2-(2)]{DeGaJeOi_1} and (f7), for every $s>0$,
\begin{equation*}
C\geq J_{\lambda_n}(v_n)\geq J_{\lambda_n}(s\hat v_n)\geq\frac{s^2}2\|\hat v_n\|^2_{\lambda_n}-\frac12\int_\Omega f(x,s\hat v_n)s\hat v_n\,dx=\frac{s^2}2\|\hat v_n\|^2_{\lambda_n}+o(1),
\end{equation*}
which is impossible for $s$ large. The last assertion follows from Lemma \ref{Lem splitting}: $u_n^\pm\in\mathcal{N}_{\lambda_n}(\Omega)$, $J_{\lambda_n}(u_n^\pm)<J_{\lambda_n}(u_n)\leq C$ and $\|u_n\|^2=\|u_n^+\|^2+\|u_n^-\|^2$.
\end{proof}

We now prove a compactness property of nodal action ground states with respect to $\lambda$. We need two lemmas.

\begin{lemma}
\label{B:Lem weak}
Let $\{u_n\}_n\subset X$ with $u_n\rightharpoonup u$ in $X$. Then $\int_\Omega f(x,u_n)v\,dx\to\int_\Omega f(x,u)v\,dx$ for every $v\in X$. Consequently, if $\lambda_n\to\lambda\in\R$ and $J'_{\lambda_n}(u_n)\to0$ in $X^*$, then $J'_\lambda(u)=0$.
\end{lemma}

\begin{proof}
By (X1)-(b), $\{u_n\}_n$ is bounded in $L^2(\Omega)$ and in $L^p(\Omega)$ by a constant $M$. Fix $v\in X$ and a subsequence. By (X1)-(c), up to a further subsequence, $u_n\to u$ a.e., so that $g_n:=f(x,u_n)v\to f(x,u)v$ a.e.\ by (f1). By (f2) and H\"older's inequality, for every measurable $E\subset\Omega$,
\begin{equation*}
\int_E|g_n|\,dx\leq a_1M\|v\|_{L^2(E)}+a_1M^{p-1}\|v\|_{L^p(E)}+\|b_1\|_{L^{\frac p{p-1}}}\|v\|_{L^p(E)} .
\end{equation*}
As $v\in L^2(\Omega)\cap L^p(\Omega)$, the right-hand side is small, uniformly in $n$, when $|E|$ is small, and, for every $\eps>0$, there exists a set $A$ of finite measure such that the right-hand side with $E=\Omega\setminus A$ is smaller than $\eps$ (take $A=\{|v|>\eta\}$ with $\eta$ small). By Fatou's lemma, the same bounds hold for $g:=f(x,u)v$. On the set $A$, which has finite measure, the sequence $\{g_n\}_n$ is uniformly integrable and converges a.e.\ to $g$, so that $\int_A|g_n-g|\,dx\to0$ by Vitali's convergence theorem, see e.g.\ \cite[Section 4.5]{Bog}. Hence $\limsup_n\big|\int_\Omega(g_n-g)\,dx\big|\leq2\eps$ and, as $\eps>0$ is arbitrary, $\int_\Omega g_n\,dx\to\int_\Omega f(x,u)v\,dx$. As the limit does not depend on the subsequence, the whole sequence converges. The last assertion follows as $J'_{\lambda_n}(u_n)[v]=(u_n,v)+\lambda_n(u_n,v)_2-\int_\Omega f(x,u_n)v\,dx$ and $(u_n,v)\to(u,v)$, $(u_n,v)_2\to(u,v)_2$.
\end{proof}

\begin{lemma}
\label{B:Lem sign}
Let $\lambda\in\R$. If $u\in X\setminus\{0\}$ satisfies $u\geq0$ or $u\leq0$ and $J'_\lambda(u)=0$, then $\lambda>-\lambda_1$.
\end{lemma}

\begin{proof}
Assume $u\geq0$. By Remark \ref{B:Rem hyp}, $0=J'_\lambda(u)[\varphi_1]=(\lambda_1+\lambda)\int_\Omega u\varphi_1\,dx-\int_\Omega f(x,u)\varphi_1\,dx$. By Lemma \ref{B:Lem fiber}-(1), $f(x,u)>0$ on $\{u>0\}$, which has positive measure, and $\varphi_1>0$ a.e., so that $\int_\Omega f(x,u)\varphi_1\,dx>0$ and $\int_\Omega u\varphi_1\,dx>0$. Hence $\lambda+\lambda_1>0$. The case $u\leq0$ is similar.
\end{proof}

The following argument is inspired by the proof of the convergence of nodal action ground states in \cite[Proposition 2.7]{DeDoGaSe}.

\begin{theorem}
\label{B:Thm closed}
Assume (f7). Let $\{\lambda_n\}_n\subset(-\nu_2,+\infty)$ with $\lambda_n\to\overline\lambda\in(-\nu_2,+\infty)$, where $\Jn(\overline\lambda)<+\infty$, and let $u_n$ be a NAGS for $\lambda_n$. Then, up to a subsequence, $u_n\to u$ in $X$, where $u$ is a NAGS for $\overline\lambda$. Moreover $\Jn(\lambda_n)\to\Jn(\overline\lambda)$.
\end{theorem}

\begin{proof}
By Proposition \ref{Prop usc}, $\limsup_n\Jn(\lambda_n)\leq\Jn(\overline\lambda)<+\infty$. As $u_n$ is a NAGS, $\Jn(\lambda_n)<+\infty$ for every $n$; hence $\sup_nJ_{\lambda_n}(u_n)<+\infty$, and $K:=\{\lambda_n\}_n\cup\{\overline\lambda\}$ is a compact subset of $(-\nu_2,+\infty)$. By Lemma \ref{B:Lem X3}-(2), $\{u_n\}_n$ is bounded and, up to a subsequence, $u_n\rightharpoonup u$, $u_n^+\rightharpoonup a=u^+$ and $u_n^-\rightharpoonup b=u^-$, see Lemma \ref{Lem weak signs}. By Lemma \ref{B:Lem lower}-(2), applied with $\lambda_0:=\min K>-\nu_2$, we have $\|u_n^+\|^2_{\lambda_n}+\|u_n^-\|^2_{\lambda_n}\geq\varrho_{\lambda_0}r^2$ for all $n$. As $u_n^\pm\in\mathcal{N}_{\lambda_n}(\Omega)$, the left-hand side is equal to $\int_\Omega f(x,u_n^+)u_n^+\,dx+\int_\Omega f(x,u_n^-)u_n^-\,dx$, which tends to $\int_\Omega f(x,a)a\,dx+\int_\Omega f(x,b)b\,dx$ by (f7). Hence $\int_\Omega f(x,a)a\,dx+\int_\Omega f(x,b)b\,dx\geq \varrho_{\lambda_0}r^2>0$, so that $u\neq0$. As $u_n$ is a critical point of $J_{\lambda_n}$, Lemma \ref{B:Lem weak} gives $J'_{\overline\lambda}(u)=0$.

Assume by contradiction that $b=0$. Then $u=a\geq0$ is a non-zero critical point of $J_{\overline\lambda}$ and, by Lemma \ref{B:Lem sign}, $\overline\lambda>-\lambda_1$. Hence, for $n$ large, $\lambda_n$ belongs to a compact subset $K'$ of $(-\lambda_1,+\infty)$ and, by \cite[Proposition 2.6]{DeGaJeOi_1}, there exists $C_{K'}>0$ with $\int_\Omega f(x,u_n^-)u_n^-\,dx=\|u_n^-\|^2_{\lambda_n}\geq C_{K'}^2$. By (f7), $\int_\Omega f(x,b)b\,dx\geq C_{K'}^2>0$, which contradicts $b=0$. Similarly $a\neq0$. Therefore $u$ is a sign-changing critical point of $J_{\overline\lambda}$, so that $u\in\Nn_{\overline\lambda}(\Omega)$.

As $u_n^\pm\in\mathcal{N}_{\lambda_n}(\Omega)$ and $u^\pm\in\mathcal{N}_{\overline\lambda}(\Omega)$, we have, by (f7),
\begin{equation*}
\|u_n^\pm\|^2_{\overline\lambda}=\int_\Omega f(x,u_n^\pm)u_n^\pm\,dx+(\overline\lambda-\lambda_n)\|u_n^\pm\|^2_{L^2}\to\int_\Omega f(x,u^\pm)u^\pm\,dx=\|u^\pm\|^2_{\overline\lambda}
\end{equation*}
and, by Lemma \ref{B:Lem X3}-(1), $u_n^\pm\to u^\pm$, hence $u_n\to u$ in $X$. By continuity of $(\lambda,v)\mapsto J_\lambda(v)$ on $\R\times X$,
\begin{equation*}
\Jn(\overline\lambda)\leq J_{\overline\lambda}(u)=\lim_nJ_{\lambda_n}(u_n)=\lim_n\Jn(\lambda_n)\leq\Jn(\overline\lambda),
\end{equation*}
so that $u$ is a NAGS for $\overline\lambda$. As every subsequence of $\{\Jn(\lambda_n)\}_n$ has a further subsequence converging to $\Jn(\overline\lambda)$, the whole sequence converges.
\end{proof}

\subsection{Existence on the whole interval $(-\nu_2,-\lambda_1]$: the Nehari--Pankov set}
\label{sec:NP}

In this subsection we show that, when $\lambda_1$ is attained by a positive function, i.e.\ under (E), and under the compactness condition (f7), nodal action ground states exist for \emph{every} $\lambda>-\nu_2$. The proof is based on the observation that, for $\lambda\in(-\nu_2,-\lambda_1)$, the nodal action ground state level coincides with the ground state level of Nehari--Pankov type considered by Galant and Weth in \cite{GaWe}, see also \cite{SzWe}, for $\lambda$ in the first spectral gap. With respect to \cite{GaWe}, where the equation is written as $Au=\lambda u+I'(u)$, the sign of $\lambda$ is reversed, and we do not assume that $X$ is compactly embedded in $L^2(\Omega)$.

Let us explain the strategy. For $\lambda\in(-\nu_2,-\lambda_1)$, the Nehari--Pankov set consists of the functions $w$, not proportional to $\varphi_1$, such that the derivative of $J_\lambda$ at $w$ vanishes in the two directions $w$ and $\varphi_1$. By Lemma \ref{NP:Lem nu2}, the quadratic form $\|\cdot\|^2_\lambda$ is negative on $\R\varphi_1$ and coercive on its orthogonal complement, and the arguments of \cite{GaWe} show that $J_\lambda$ has a minimizer on this set, which is a critical point; the weak continuity of the nonlinear term required there follows from (f7) (Proposition \ref{NP:Prop GW}). The key observation is that the nodal Nehari set and the Nehari--Pankov set can be compared. On the one hand, if $u$ belongs to the nodal Nehari set, the two-parameter family $tu^++su^-$, $t,s>0$, contains an element of the Nehari--Pankov set: as $\varphi_1>0$ and $f(x,s)$ has the sign of $s$, the equation in the direction $\varphi_1$ defines an increasing curve $s=\sigma(t)$, along which the equation in the radial direction changes sign (Proposition \ref{NP:Prop cone}). Since the action of $tu^++su^-$ is maximal at $(t,s)=(1,1)$, the Nehari--Pankov level is not larger than $\Jn(\lambda)$. On the other hand, for $\lambda\leq-\lambda_1$, a non-trivial solution cannot have a constant sign (Lemma \ref{B:Lem sign}), so that the minimizers on the Nehari--Pankov set belong to the nodal Nehari set. Hence the two levels coincide and are attained by the same functions. The existence at the endpoint $\lambda=-\lambda_1$ and the continuity of $\Jn$ on $(-\nu_2,+\infty)$ then follow from Theorem \ref{B:Thm closed}. The use of a two-parameter family to reach a constraint defined by $\varphi_1$ is reminiscent of an argument of \cite{BoBoGrVS08}, used in \cite{DeDoGaSe}.

Throughout this subsection, in addition to the standing assumptions of this section, we assume (E). We use the decomposition $X=E_1\oplus E_1^\perp$ and the identity \eqref{NP:orth} introduced before Lemma \ref{NP:Lem nu2}, and we recall that $\nu_2=\lambda_2$ and that \eqref{NP:coercive} holds for $\lambda\in(-\nu_2,0)$, see Lemma \ref{NP:Lem nu2}.

\subsubsection*{The Nehari--Pankov set}
For $\lambda<-\lambda_1$, the \emph{Nehari--Pankov set} associated with the decomposition $X=E_1\oplus E_1^\perp$ is
\begin{equation*}
\NP_\lambda:=\big\{w\in X\setminus E_1\;\big|\;J'_\lambda(w)[w]=0\ \text{ and }\ J'_\lambda(w)[\varphi_1]=0\big\},
\qquad
\cNP(\lambda):=\inf_{w\in\NP_\lambda}J_\lambda(w),
\end{equation*}
with $\inf\emptyset=+\infty$. For $u\in X\setminus E_1$, we write $F_1(u)^+:=\{su+r\varphi_1\mid s>0,\ r\in\R\}$ (we keep the notation of \cite{GaWe}; it should not be confused with the primitive $F$ of $f$), so that $w\in\NP_\lambda$ if and only if $w\notin E_1$ and the derivative of the restriction of $J_\lambda$ to $F_1(w)^+$ vanishes at $w$. We denote by
\begin{equation*}
\mathcal{I}(u):=\int_\Omega F(x,u)\,dx,\qquad u\in X,
\end{equation*}
the nonlinear part of $J_\lambda$, which belongs to $\mathcal{C}^1(X,\R)$.

\begin{lemma}
\label{NP:Lem I}
The following properties hold.
\begin{enumerate}
\item For all $u\in X\setminus\{0\}$, $v\in X$ and $s\geq-1$,
\begin{equation*}
\mathcal{I}(u)-\mathcal{I}\big((1+s)u+v\big)+\mathcal{I}'(u)\Big[s\Big(\frac s2+1\Big)u+(1+s)v\Big]\leq0,
\end{equation*}
with strict inequality if $v=0$ and $s\neq0$.
\item Assume (f7). If $u_n\rightharpoonup u$ in $X$, then $\mathcal{I}(u_n)\to\mathcal{I}(u)$.
\end{enumerate}
\end{lemma}

\begin{proof}
(1) It is enough to prove that, for a.e.\ $x\in\Omega$, all $a,b\in\R$ and all $s\geq-1$,
\begin{equation}
\label{NP:pointwise}
F(x,a)-F\big(x,(1+s)a+b\big)+f(x,a)\Big[s\Big(\frac s2+1\Big)a+(1+s)b\Big]\leq0,
\end{equation}
with strict inequality if $a\neq0$ and $(s,b)\neq(0,0)$: the conclusion then follows by taking $a=u(x)$, $b=v(x)$ and integrating over $\Omega$, since $\{u\neq0\}$ has positive measure. Inequality \eqref{NP:pointwise} is \cite[Lemma 38]{SzWe}, see also \cite[Remark 1.6]{GaWe}; as it is stated there under slightly different assumptions on $f$, we give the short proof. Fix $x\in\Omega$ such that $f(x,\cdot)$ is continuous and (f3$'$), (f4) hold at $x$. By Lemma \ref{B:Lem fiber}-(1) and (f4), the function $r\mapsto f(x,r)/r$ is positive on $\R\setminus\{0\}$, strictly decreasing on $(-\infty,0)$ and strictly increasing on $(0,+\infty)$; moreover $F(x,r)\geq0$ and, by \cite[Lemma 2.2-(2)]{DeGaJeOi_1}, $F(x,r)<\frac12f(x,r)r$ for $r\neq0$. Let $\sigma:=1+s\geq0$ and $z:=\sigma a+b$. As $s(\frac s2+1)=\frac12(\sigma^2-1)$ and $(1+s)b=\sigma(z-\sigma a)$, the left-hand side of \eqref{NP:pointwise} is
\begin{equation*}
h:=F(x,a)-F(x,z)-\frac12f(x,a)a\,(\sigma^2+1)+\sigma f(x,a)z .
\end{equation*}
If $a=0$, then $h=-F(x,z)\leq0$. If $a\neq0$ and $az\leq0$, then $f(x,a)a>0$ and $f(x,a)z\leq0$, so that $h\leq F(x,a)-\frac12f(x,a)a<0$. Finally, let $az>0$. As $-\frac12f(x,a)a\,\sigma^2+\sigma f(x,a)z\leq\frac{f(x,a)}{2a}z^2$ for all $\sigma\in\R$, with equality only for $\sigma=z/a$, we have
\begin{equation*}
h\leq k(z)-k(a),\qquad\text{where }k(r):=\frac{f(x,a)}{2a}r^2-F(x,r) .
\end{equation*}
On the open half-line of the numbers $r$ with $ar>0$, the function $k$ is of class $\mathcal{C}^1$ and $k'(r)=r\big(\frac{f(x,a)}a-\frac{f(x,r)}r\big)$ is positive for $r<a$ and negative for $r>a$. Hence $k(z)\leq k(a)$, with equality only for $z=a$. Therefore $h\leq0$, with equality only if $z=a$ and $\sigma=1$, i.e.\ $(s,b)=(0,0)$.

(2) It is enough to prove the convergence along a subsequence of any subsequence. By (X1)-(c), up to a subsequence, $u_n\to u$ a.e.\ in $\Omega$. Let $g_n:=f(x,u_n)u_n$ and $g:=f(x,u)u$. By Lemma \ref{B:Lem fiber}-(1), $g_n\geq0$; by (f1), $g_n\to g$ a.e.; and, by (f7), $\int_\Omega g_n\,dx\to\int_\Omega g\,dx$. Hence $g_n\to g$ in $L^1(\Omega)$. As $0\leq F(x,u_n)\leq\frac12g_n$ by Lemma \ref{B:Lem fiber}-(1) and \cite[Lemma 2.2-(2)]{DeGaJeOi_1}, and as $F(x,u_n)\to F(x,u)$ a.e., the generalized dominated convergence theorem gives $\mathcal{I}(u_n)\to\mathcal{I}(u)$.
\end{proof}

The next proposition is \cite[Theorem 1.7]{GaWe} for the first spectral gap, in our setting.

\begin{proposition}
\label{NP:Prop GW}
Assume (E) and (f7), and let $\lambda\in(-\nu_2,-\lambda_1)$ (so that $\nu_2>\lambda_1$). Then $\NP_\lambda$ is non-empty and contains all non-zero critical points of $J_\lambda$. Moreover,
\begin{equation}
\label{NP:minimax}
\cNP(\lambda)=\inf_{u\in X\setminus E_1}\ \sup_{F_1(u)^+}J_\lambda\in(0,+\infty),
\end{equation}
the infimum $\cNP(\lambda)$ is attained, and every minimizer of $J_\lambda$ on $\NP_\lambda$ is a critical point of $J_\lambda$.
\end{proposition}

\begin{proof}
We refer to the version arXiv:2601.10941v3 of \cite{GaWe}. The proof of \cite[Theorem 1.7]{GaWe}, given in \cite[Section 2]{GaWe}, applies with $n=1$, with $E=X$, $H=L^2(\Omega)$, $E_n=E_1$, with the functional $I=\mathcal{I}$, and with the bilinear form $q_\lambda$ of \cite{GaWe} replaced by $(\cdot,\cdot)_\lambda$ (so that the parameter $\lambda$ of \cite{GaWe} is $-\lambda$, and the gap $(\lambda_1,\lambda_2)$ of \cite{GaWe} corresponds to $\lambda\in(-\nu_2,-\lambda_1)$ by Lemma \ref{NP:Lem nu2}). Indeed, the compactness of the resolvent assumed in \cite{GaWe} is not used in \cite[Section 2]{GaWe}; the arguments given there only rely on the following properties.
\begin{enumerate}
\item[(a)] \emph{Structure of the quadratic form.} The space $E_1$ is finite dimensional, $X\neq E_1$ by (X2)-(c), $E_1^\perp$ is the orthogonal complement of $E_1$ both in $X$ and in $L^2(\Omega)$, the norm of $E$ in \cite{GaWe} corresponds to $(\|\cdot\|^2+\|\cdot\|^2_{L^2})^{1/2}$, which is equivalent to $\|\cdot\|$, and $X=E_1\oplus E_1^\perp$ with $(v,w)_\lambda=0$ for $v\in E_1$ and $w\in E_1^\perp$, $\|v\|^2_\lambda=(\lambda_1+\lambda)\|v\|^2_{L^2}$ for $v\in E_1$, with $\lambda_1+\lambda<0$, and $\|w\|^2_\lambda\geq\varrho_\lambda\|w\|^2$ for $w\in E_1^\perp$. This is \eqref{NP:orth} and \eqref{NP:coercive}. In particular, $w\mapsto\|w\|^2_\lambda$ is weakly lower semicontinuous on the weakly closed subspace $E_1^\perp$, as a continuous convex function.
\item[(b)] \emph{Assumption (I1) of \cite{GaWe}}, i.e.\ the weak sequential continuity of $\mathcal{I}$, which is Lemma \ref{NP:Lem I}-(2). It is only used in \cite[Lemma 2.4]{GaWe}.
\item[(c)] \emph{Regularity and assumption (I2) of \cite{GaWe}}: $\mathcal{I}\in\mathcal{C}^1(X,\R)$, $\mathcal{I}'(0)=0$ as $f(x,0)=0$, $\mathcal{I}(0)=0$ and $\mathcal{I}>0$ on $X\setminus\{0\}$, which follows from Lemma \ref{B:Lem fiber}-(1).
\item[(d)] \emph{Assumption (I3) of \cite{GaWe}}: for $u\in X\setminus\{0\}$, $t\mapsto\mathcal{I}(tu)/t^2$ is non-decreasing on $(0,+\infty)$, as its derivative is $t^{-3}\int_\Omega\big(f(x,tu)tu-2F(x,tu)\big)\,dx\geq0$ by \cite[Lemma 2.2-(2)]{DeGaJeOi_1}; it tends to $0$ as $t\to0^+$, since $0\leq\mathcal{I}(tu)/t^2\leq\frac12\psi_u(t)$ and by Lemma \ref{B:Lem fiber}-(2); and it tends to $+\infty$ as $t\to+\infty$ by \cite[Lemma 2.2-(3)]{DeGaJeOi_1}.
\item[(e)] \emph{Assumption (I4) of \cite{GaWe}}, which is Lemma \ref{NP:Lem I}-(1). Together with $\|v\|^2_\lambda<0$ for $v\in E_1\setminus\{0\}$, it gives \cite[Proposition 2.2]{GaWe}: every $w\in\NP_\lambda$ is the unique global maximizer of $J_\lambda$ on $F_1(w)^+$.
\end{enumerate}
The only step of \cite[Section 2]{GaWe} where one passes to the limit in the quadratic form along a weakly convergent sequence is the proof of \cite[Lemma 2.4]{GaWe}, for a sequence $\{w_k\}_k\subset E_1^\perp$ with $w_k\rightharpoonup w$ and parameters $\lambda^k\to\lambda$. There, the inequality $\|w\|^2_\lambda\leq\liminf_k\|w_k\|^2_\lambda$ follows from the weak lower semicontinuity stated in (a), the term $(\lambda^k-\lambda)\|w_k\|^2_{L^2}$ tends to $0$ since $\|w_k\|_{L^2}\leq\lambda_1^{-1/2}\|w_k\|$ is bounded, and $w\neq0$ follows from (b) and from the coercivity stated in (a); no compactness of the embedding of $X$ into $L^2(\Omega)$ is needed. The condition $\lambda>-\nu_2$ is only used through this coercivity, and the condition $\lambda<-\lambda_1$ through the negativity of $\|\cdot\|^2_\lambda$ on $E_1\setminus\{0\}$. With these properties, \cite[Lemma 2.1, Proposition 2.2, Corollary 2.3 and Lemmas 2.4 to 2.7]{GaWe} hold with the same proofs, and they give the conclusion.
\end{proof}

\subsubsection*{Comparison of the two levels}
The following observation is the key point. It only uses the definition of $\NP_\lambda$; in particular, it requires neither (f7) nor $\lambda>-\nu_2$.

\begin{proposition}
\label{NP:Prop cone}
Assume (E). Let $\lambda<-\lambda_1$ and $u\in\Nn_\lambda(\Omega)$. Then there exist $t_*,s_*>0$ such that $w_*:=t_*u^++s_*u^-\in\NP_\lambda$. Consequently,
\begin{equation}
\label{NP:cone ineq}
\cNP(\lambda)\leq J_\lambda(w_*)\leq J_\lambda(u),
\end{equation}
the second inequality being strict unless $(t_*,s_*)=(1,1)$, and $\cNP(\lambda)\leq\Jn(\lambda)$.
\end{proposition}

\begin{proof}
For $t,s\geq0$, let $w(t,s):=tu^++su^-$. Recall that $\lambda_1+\lambda<0$. Let
\begin{equation*}
a_+:=\int_\Omega u^+\varphi_1\,dx>0,\qquad a_-:=\int_\Omega|u^-|\varphi_1\,dx>0,
\end{equation*}
and, for $t,s\geq0$,
\begin{equation*}
\Theta_+(t):=|\lambda_1+\lambda|\,a_+t+\int_\Omega f(x,tu^+)\varphi_1\,dx,\qquad\Theta_-(s):=|\lambda_1+\lambda|\,a_-s+\int_\Omega|f(x,su^-)|\varphi_1\,dx .
\end{equation*}
As $(w,\varphi_1)_\lambda=(\lambda_1+\lambda)(w,\varphi_1)_2$ for every $w\in X$, as $u^+u^-=0$ a.e.\ and $f(x,0)=0$, and as $f(x,s)$ has the sign of $s$ by Lemma \ref{B:Lem fiber}-(1), we have
\begin{equation}
\label{NP:phi1}
J'_\lambda(w(t,s))[\varphi_1]=(\lambda_1+\lambda)(a_+t-a_-s)-\int_\Omega f(x,tu^+)\varphi_1\,dx-\int_\Omega f(x,su^-)\varphi_1\,dx=\Theta_-(s)-\Theta_+(t).
\end{equation}
The functions $\Theta_\pm$ are continuous on $[0,+\infty)$, as $\mathcal{I}\in\mathcal{C}^1(X,\R)$ and $\int_\Omega f(x,tu^+)\varphi_1\,dx=\mathcal{I}'(tu^+)[\varphi_1]$, and $\Theta_\pm(0)=0$. Moreover, for a.e.\ $x\in\Omega$, $|f(x,r)|=|r|\cdot\frac{|f(x,r)|}{|r|}$ is an increasing function of $|r|$ on $(-\infty,0)$ and on $(0,+\infty)$, as a product of two positive increasing functions of $|r|$, see (f4) and Lemma \ref{B:Lem fiber}-(1). Since $|\lambda_1+\lambda|\,a_\pm>0$, the functions $\Theta_\pm$ are thus strictly increasing and tend to $+\infty$ at $+\infty$: they are increasing homeomorphisms of $[0,+\infty)$, and so is $\sigma:=\Theta_-^{-1}\circ\Theta_+$. By \eqref{NP:phi1},
\begin{equation}
\label{NP:curve}
J'_\lambda(w(t,s))[\varphi_1]=0\quad\Longleftrightarrow\quad s=\sigma(t).
\end{equation}
On the other hand, by Lemma \ref{Lem splitting}, $J'_\lambda(w(t,s))[w(t,s)]=\alpha_+(t)+\alpha_-(s)$ with $\alpha_+(t):=J'_\lambda(tu^+)[tu^+]$ and $\alpha_-(s):=J'_\lambda(su^-)[su^-]$. By Lemma \ref{Lem projection}-(3), $\alpha_+$ and $\alpha_-$ are continuous, positive on $(0,1)$ and negative on $(1,+\infty)$. Therefore the continuous function $h(t):=\alpha_+(t)+\alpha_-(\sigma(t))$ is positive for $0<t<\min\{1,\sigma^{-1}(1)\}$ and negative for $t>\max\{1,\sigma^{-1}(1)\}$, and there exists $t_*>0$ with $h(t_*)=0$. Let $s_*:=\sigma(t_*)>0$ and $w_*:=w(t_*,s_*)$. Then $J'_\lambda(w_*)[w_*]=0$ and, by \eqref{NP:curve}, $J'_\lambda(w_*)[\varphi_1]=0$. As $t_*,s_*>0$, $w_*$ changes sign, so that $w_*\notin E_1$. Hence $w_*\in\NP_\lambda$.

The first inequality in \eqref{NP:cone ineq} is the definition of $\cNP(\lambda)$, and the second one, with its equality case, is Lemma \ref{Lem projection}-(3). Taking the infimum over $u\in\Nn_\lambda(\Omega)$ gives $\cNP(\lambda)\leq\Jn(\lambda)$.
\end{proof}

We can now state the main result of this subsection. The assumption $\nu_2>\lambda_1$ only serves to make (1) and (3) non-empty: when $\nu_2=\lambda_1$, (2) is Theorem \ref{Thm existence}.

\begin{theorem}
\label{NP:Thm main}
Assume (X1), (X2), (f1)-(f6), (f3$'$), (E) and (f7), and that $\nu_2>\lambda_1$. Then:
\begin{enumerate}
\item for every $\lambda\in(-\nu_2,-\lambda_1)$,
\begin{equation*}
\Jn(\lambda)=\cNP(\lambda)\in(0,+\infty),
\end{equation*}
there exists a nodal action ground state for $\lambda$, and the nodal action ground states for $\lambda$ are exactly the minimizers of $J_\lambda$ on $\NP_\lambda$;
\item there exists a nodal action ground state for every $\lambda>-\nu_2$. Moreover $\Jn$ is finite, continuous and strictly increasing on $(-\nu_2,+\infty)$, so that (H1$^{\mathrm{nod}}$) and (H2$^{\mathrm{nod}}$) hold on $(-\nu_2,+\infty)$;
\item for every $\lambda\in(-\nu_2,-\lambda_1]$, every non-zero critical point of $J_\lambda$ changes sign, and the nodal action ground states for $\lambda$ are the least action solutions for $\lambda$: they are critical points of $J_\lambda$ and
\begin{equation*}
\Jn(\lambda)=\min\big\{J_\lambda(v)\;\big|\;v\in X\setminus\{0\},\ J'_\lambda(v)=0\big\}.
\end{equation*}
\end{enumerate}
\end{theorem}

\begin{proof}
(1) Let $\lambda\in(-\nu_2,-\lambda_1)$. By Proposition \ref{NP:Prop GW}, there exists $u_0\in\NP_\lambda$ with $J_\lambda(u_0)=\cNP(\lambda)\in(0,+\infty)$ and $J'_\lambda(u_0)=0$. By Lemma \ref{B:Lem sign}, as $\lambda\leq-\lambda_1$, $u_0$ is neither non-negative nor non-positive, i.e.\ $u_0^\pm\neq0$. By Lemma \ref{Lem splitting}, $u_0\in\Nn_\lambda(\Omega)$, so that $\Jn(\lambda)\leq J_\lambda(u_0)=\cNP(\lambda)$. Together with Proposition \ref{NP:Prop cone}, this gives $\Jn(\lambda)=\cNP(\lambda)$, and $u_0$ is a nodal action ground state for $\lambda$. The same argument shows that every minimizer of $J_\lambda$ on $\NP_\lambda$ is a nodal action ground state. Conversely, if $u$ is a nodal action ground state for $\lambda$, then $J'_\lambda(u)=0$ by Theorem \ref{Thm critical}, so that $u\in\NP_\lambda$ by Proposition \ref{NP:Prop GW}, and $J_\lambda(u)=\Jn(\lambda)=\cNP(\lambda)$.

(2) By (1), $\Nn_\lambda(\Omega)\neq\emptyset$ for $\lambda\in(-\nu_2,-\lambda_1)$, so that $\Jn<+\infty$ on $(-\nu_2,+\infty)$ by Lemma \ref{B:Lem usc}. Let $\{\lambda_n\}_n\subset(-\nu_2,-\lambda_1)$ with $\lambda_n\to-\lambda_1$ and let $u_n$ be a nodal action ground state for $\lambda_n$, given by (1). As $\Jn(-\lambda_1)<+\infty$, Theorem \ref{B:Thm closed} shows that, up to a subsequence, $\{u_n\}_n$ converges in $X$ to a nodal action ground state for $\lambda=-\lambda_1$. For $\lambda>-\lambda_1$, the existence is Theorem \ref{Thm existence NAGS}, and for $\lambda\in(-\nu_2,-\lambda_1)$ it is (1). Let now $\lambda_n\to\overline\lambda\in(-\nu_2,+\infty)$ and let $u_n$ be a nodal action ground state for $\lambda_n$. By Theorem \ref{B:Thm closed}, $\Jn(\lambda_n)\to\Jn(\overline\lambda)$. Hence $\Jn$ is continuous on $(-\nu_2,+\infty)$, i.e.\ (H1$^{\mathrm{nod}}$) and (H2$^{\mathrm{nod}}$) hold on $(-\nu_2,+\infty)$, and $\Jn$ is strictly increasing by Theorem \ref{B:Thm masses}.

(3) Let $\lambda\in(-\nu_2,-\lambda_1]$ and let $v\neq0$ be a critical point of $J_\lambda$. By Lemma \ref{B:Lem sign}, $v^\pm\neq0$, so that $v\in\Nn_\lambda(\Omega)$ by Lemma \ref{Lem splitting}, and $J_\lambda(v)\geq\Jn(\lambda)$. On the other hand, nodal action ground states for $\lambda$ exist by (2) and are critical points of $J_\lambda$ by Theorem \ref{Thm critical}.
\end{proof}

\begin{corollary}
\label{NP:Cor masses}
Under the assumptions of Theorem \ref{NP:Thm main}, assume moreover that $\lambda_2$ is attained, i.e.\ that there exists $e_2\in E_1^\perp\setminus\{0\}$ with $R(e_2)=\lambda_2$ (equivalently, that $\nu_2$ is attained as in Proposition \ref{B:Prop A0}), and that ($A_\infty^{\mathrm{nod}}$) holds. Then, for every $\mu>0$, there exists a nodal action ground state $u$ for some $\lambda>-\nu_2$ with $\|u\|^2_{L^2}=\mu$. If moreover (GN) holds, the masses $\mu<m_0$, with $m_0$ given by Theorem \ref{Thm small masses}, are reached only with $\lambda\in(-\nu_2,-\lambda_1]$, i.e.\ by least action solutions.
\end{corollary}

\begin{proof}
By Lemma \ref{NP:Lem nu2}, $e_2$ minimizes $R$ on $E_1^\perp\setminus\{0\}$, so that $(e_2,v)=\lambda_2(e_2,v)_2$ for all $v\in E_1^\perp$, and also for $v=\varphi_1$, both sides being zero. Hence $(e_2,v)=\lambda_2(e_2,v)_2$ for all $v\in X$. As $\int_\Omega e_2\varphi_1\,dx=0$ and $\varphi_1>0$ a.e., $e_2$ changes sign and, as in Remark \ref{Rem nu2}, $R(e_2^+)=R(e_2^-)=\lambda_2=\nu_2$. Conversely, if $u_0$ is as in Proposition \ref{B:Prop A0}, then $\mathrm{span}\{u_0^+,u_0^-\}$ contains some $w\in E_1^\perp\setminus\{0\}$, and $R(w)\leq\nu_2=\lambda_2$ by the computation of Remark \ref{Rem nu2}, so that $\lambda_2$ is attained. By Theorem \ref{NP:Thm main}-(2), (H1$^{\mathrm{nod}}$) and (H2$^{\mathrm{nod}}$) hold on $(-\nu_2,+\infty)$, and ($A_{0,*}$) holds by Proposition \ref{B:Prop A0}. The conclusion follows from Theorem \ref{B:Thm masses}-(3), Theorem \ref{Thm small masses} and Theorem \ref{NP:Thm main}-(3).
\end{proof}

\begin{remark}
\label{NP:Rem}
(1) The embedding of $X$ into $L^2(\Omega)$ is not assumed to be compact, and $\lambda_2=\nu_2$ need not be an eigenvalue: all the compactness is contained in (f7). When $\lambda_2$ is not attained, ($A_{0,*}$) is not known in general, and the information on the masses is the one given by Theorem \ref{B:Thm masses}.

(2) For $\lambda\in(-\nu_2,-\lambda_1)$, Theorem \ref{NP:Thm main}-(1) identifies the nodal action ground states with the Nehari--Pankov ground states of \cite{GaWe} (with $n=1$). When the assumptions of \cite{GaWe} hold in addition to ours, Theorem \ref{Thm masses}, applied with $(a,c)=(-\nu_2,-\lambda_1)$, and Proposition \ref{B:Prop A0} thus correspond to \cite[Theorem 1.8 and Lemma 3.4]{GaWe} with $n=1$ (the set $M_n$ of \cite{GaWe} consists of the half-masses $\frac12\|u\|^2_H$). This identification is specific to the first spectral gap: in the proof of Proposition \ref{NP:Prop cone}, the two parameters $(t,s)$ of the cone $\{tu^++su^-\}$ are used to solve the two equations defining $\NP_\lambda$, while, in a higher gap, the Nehari--Pankov set of \cite{GaWe} is defined by more equations.
\end{remark}

\section{Applications}
\label{sec:applications}

In this section we apply the abstract results to Schr\"odinger equations. On $\R^N$, we describe the set of masses of nodal action ground states when the bottom of the spectrum of $-\Delta+V$ is $0$ (Theorem \ref{S:Thm zero}), with a model application to autonomous equations in the radial setting (Theorem \ref{S:Thm model}), and when it is a negative eigenvalue, in which case the results of Section \ref{sec:beyond} apply (Theorem \ref{S:Thm NP}). We also treat bounded domains (Theorem \ref{S:Thm bounded}).


We consider the equation
\begin{equation}
\label{S:eq}
        - \Delta u + V(x) u + \beta u = g(x,u),  \quad u \in H^1(\R^N), \quad N\geq1.
\end{equation}
Our goal is to analyze the range of $\mu>0$ such that Equation \eqref{S:eq} possesses a nodal action ground state $u\in H^1(\R^N)$ with $\|u\|^2_{L^2}=\mu$ for some associated $\beta\in\R$. Such a function is, in particular, a sign-changing solution of \eqref{S:eq} with prescribed mass.

\medbreak
We work under the assumptions of \cite[Section 3.1]{DeGaJeOi_1}. The assumptions on the potential are:
\begin{enumerate}
    \item[(V1)] $V \in L^{\infty}(\R^N)$;
    \item[(V2)] there exist $R_V > 0$ and $C > 0$ such that, for a.e.\ $x$ with $|x| \geq R_V$, $V(x) \leq C|x|^{-2}$;
    \item[(V3)] $\displaystyle \lim_{|x| \to +\infty} V(x) = 0$.
\end{enumerate}
The nonlinearity satisfies the following conditions, where $2^* = \frac{2N}{N-2}$ if $N \geq 3$, and $2^* = +\infty$ otherwise:
\begin{enumerate}
    \item[(g1)] the function $g : \R^N \times \R \to \R$ satisfies (f1), (f2), (f4) and (f5), with $\Omega=\R^N$, $f=g$ and $p \in (2, 2^*)$ in (f2);
    \item[(g2)] $\displaystyle \lim_{s \to 0} \frac{g(x,s)}{s} = 0$ uniformly in $x \in \R^N$;
    \item[(g3)] there exist $R_0 > 0$ and $r \in L^{\infty}(\R^N \setminus B(0,R_0))$ with $\lim_{|x| \to \infty} r(x) = 0$ such that, for a.e.\ $x$ with $|x| \geq R_0$ and all $s \in \R$, $|g(x,s)| \leq r(x)\, a_1 (|s| + |s|^{p-1})$, where $a_1$ and $p$ are given by (f2).
\end{enumerate}
We write $G(x,s):=\int_0^sg(x,t)\,dt$. Let
\begin{equation*}
    \lambda_1(\R^N) = \inf_{v \in H^1(\R^N) \setminus \{ 0 \} } \frac{\displaystyle \| \nabla v \|_{L^2}^2 + \int_{\R^N} V(x) v^2 \,dx}{\|v\|_{L^2}^2}\in[-\|V\|_{L^\infty},\|V\|_{L^\infty}]
\end{equation*}
and
\begin{equation*}
X=H^1(\R^N),\qquad \|u\|^2=\|\nabla u\|^2_{L^2}+\int_{\R^N}V(x)u^2\,dx+(1-\lambda_1(\R^N))\|u\|^2_{L^2},
\end{equation*}
so that (X1) holds, $\lambda_1=1$ and, setting
\begin{equation*}
\lambda:=\beta-1+\lambda_1(\R^N),
\end{equation*}
the action functional $J_\lambda$ associated with $f=g$ is the action functional of Equation \eqref{S:eq}. By (g2) and (f4), $G\geq0$, so that, under (g1)-(g2), the conditions (f1)-(f6) and (f3$'$) hold for $f=g$, with $A\equiv0$ in (f6). Note also that, as $\lambda_1=1$ and $|\lambda_1(\R^N)|\leq\|V\|_{L^\infty}$, we have, for all $u\in X$,
\begin{equation}
\label{S:equiv}
\|u\|^2_{L^2}\leq\|u\|^2,\qquad \|\nabla u\|^2_{L^2}\leq(1+2\|V\|_{L^\infty})\|u\|^2 .
\end{equation}

\begin{lemma}
\label{S:Lem X2}
Assume (V1). Then (X2) holds in $X$ and in the subspace $X_r$ of radial functions of $X$.
\end{lemma}

\begin{proof}
We first recall an elementary fact, which will also be used in Lemma \ref{S:Lem bounded}. Let $\mathcal{O}$ be an open subset of $\R^N$, $N\geq1$. For $u\in H^1(\mathcal{O})$, we have $u^\pm\in H^1(\mathcal{O})$, $\nabla u^+=\chi_{\{u>0\}}\nabla u$ and $\nabla u^-=\chi_{\{u<0\}}\nabla u$ a.e., see \cite[Lemma 7.6]{GiTr}. In particular, $\nabla u=\nabla u^++\nabla u^-=0$ a.e.\ on $\{u=0\}$. We claim that the map $u\mapsto u^+$ is continuous from $H^1(\mathcal{O})$ into itself. Let $u_n\to u$ in $H^1(\mathcal{O})$. As $|u_n^+-u^+|\leq|u_n-u|$, we have $u_n^+\to u^+$ in $L^2(\mathcal{O})$. Moreover,
\begin{equation*}
\nabla u_n^+-\nabla u^+=\chi_{\{u_n>0\}}(\nabla u_n-\nabla u)+\big(\chi_{\{u_n>0\}}-\chi_{\{u>0\}}\big)\nabla u ,
\end{equation*}
and the first term tends to $0$ in $L^2(\mathcal{O})$. It is thus enough to prove that every subsequence of $\{u_n\}_n$ has a further subsequence along which the second term tends to $0$ in $L^2(\mathcal{O})$. Given a subsequence, we extract a further subsequence, still denoted by $\{u_n\}_n$, such that $u_n\to u$ a.e.\ in $\mathcal{O}$. Then $\chi_{\{u_n>0\}}\to\chi_{\{u>0\}}$ a.e.\ on $\{u\neq0\}$, while $\nabla u=0$ a.e.\ on $\{u=0\}$. Hence $(\chi_{\{u_n>0\}}-\chi_{\{u>0\}})\nabla u\to0$ a.e.\ in $\mathcal{O}$ and, as this function is bounded by $|\nabla u|\in L^2(\mathcal{O})$, the claim follows from the dominated convergence theorem.

We apply this with $\mathcal{O}=\R^N$. For $u\in H^1(\R^N)$, we have $u^+\in H^1(\R^N)$, $\nabla u^+\cdot\nabla u^-=0$ and $u^+u^-=0$ a.e., so that $(u^+,u^-)=0$. The map $u\mapsto u^+$ is continuous from $H^1(\R^N)$ into itself, and thus from $X$ into itself as the norms are equivalent. Condition (X2)-(c) is obvious. Finally $u^+$ is radial if $u$ is radial.
\end{proof}

For $\beta\in\R$, we call \emph{nodal action ground state of Equation \eqref{S:eq} for $\beta$} a nodal action ground state for $\lambda=\beta-1+\lambda_1(\R^N)$, that is, a minimizer of $J_\lambda$ on $\Nn_\lambda(\R^N)$. By Theorem \ref{Thm critical}, it is a sign-changing solution of \eqref{S:eq}. We denote by $M^{\mathrm{nod}}(\R^N)$ the set \eqref{Mnod} in this setting, i.e.\ the set of $\mu>0$ for which Equation \eqref{S:eq} admits a nodal action ground state of mass $\mu$ for some $\lambda>-\nu_2$. The range $\beta>-\lambda_1(\R^N)$ corresponds to $\lambda>-1$. By \cite[Lemma 3.1]{DeGaJeOi_1}, (f7) holds under (g1)-(g3), so that (H1$^{\mathrm{nod}}$) and (H2$^{\mathrm{nod}}$) hold on $(-1,+\infty)$ by Theorem \ref{Thm existence}.

Under (V1) and (V3), the essential spectrum of $-\Delta+V$ is $[0,+\infty)$, so that $\lambda_1(\R^N)\leq0$, see \cite[Section 3.1]{DeGaJeOi_1}. We treat separately the case $\lambda_1(\R^N)=0$, in which nodal action ground states exist for every $\beta>0$ and their masses fill an interval starting at $0$ (Theorems \ref{S:Thm zero} and \ref{S:Thm model}), and the case $\lambda_1(\R^N)<0$, in which they exist for every $\beta>-\gamma_2$, where $\gamma_2\in(\lambda_1(\R^N),0]$ is the second min-max level of $-\Delta+V$ (Theorem \ref{S:Thm NP}).

\subsubsection*{The radial setting}
We say that we are in the \emph{radial setting} when $N\geq2$ and $V$ and $g(\cdot,s)$ are radial. In that case, we call \emph{radial nodal action ground state of Equation \eqref{S:eq} for $\beta$} a minimizer of $J_\lambda$ on $\Nn_\lambda(\R^N)\cap X_r$, with $\lambda=\beta-1+\lambda_1(\R^N)$, and we denote by $M^{\mathrm{nod}}_r(\R^N)$ the set of masses of the radial nodal action ground states for some $\lambda>-\nu_2$, where $\nu_2$ is computed in $X_r$. We stress that a radial nodal action ground state minimizes the action among the \emph{radial} elements of the nodal Nehari set only: it need not be a nodal action ground state in $X$.

In the radial setting, the abstract results apply with $X$ replaced by $X_r$, and assumption (g3) is not needed. Indeed, (X2) holds in $X_r$ by Lemma \ref{S:Lem X2}, and (f7) holds in $X_r$ under (g1)-(g2), by the compactness of the embedding of $X_r$ into $L^q(\R^N)$, $q\in(2,2^*)$, see \cite[Remark 3.9]{DeGaJeOi_1}. More precisely, let $u_n\rightharpoonup u$ in $X_r$, so that $u_n\to u$ in $L^p(\R^N)$, let $\eps>0$ and, by (g2), let $\delta>0$ be such that $|g(x,s)s|\leq\eps s^2$ for $|s|\leq\delta$. Let $\zeta:\R\to[0,1]$ be a continuous function with $\zeta=1$ on $[-\frac\delta2,\frac\delta2]$ and $\zeta=0$ outside $(-\delta,\delta)$. Then $|g(x,s)s\,\zeta(s)|\leq\eps s^2$, while, by (f2), $|g(x,s)s\,(1-\zeta(s))|\leq C_\delta|s|^p+|b_1(x)||s|$ for some $C_\delta>0$; as the right-hand side, evaluated at $s=u_n(x)$, converges in $L^1(\R^N)$, the generalized dominated convergence theorem gives $\int_{\R^N}g(x,u_n)u_n(1-\zeta(u_n))\,dx\to\int_{\R^N}g(x,u)u(1-\zeta(u))\,dx$ along a subsequence of any subsequence, and (f7) follows as $\eps>0$ is arbitrary and $\{u_n\}_n$ is bounded in $L^2(\R^N)$.

Moreover, the infimum of $\|u\|^2/\|u\|^2_{L^2}$ over $X_r\setminus\{0\}$ is still equal to $1$. Indeed, let $q(u):=\|\nabla u\|^2_{L^2}+\int_{\R^N}Vu^2\,dx$, let $u\in\mathcal{C}^\infty_c(\R^N)$ and let $u(x)=\sum_{\ell,m}u_{\ell,m}(|x|)Y_{\ell,m}(x/|x|)$ be its expansion in real spherical harmonics, where $\{Y_{\ell,m}\}$ is an orthonormal basis of $L^2(S^{N-1})$ and $Y_{\ell,m}$ has degree $\ell\geq0$. The radial functions $v_{\ell,m}(x):=u_{\ell,m}(|x|)$ belong to $X_r$ and, as $V$ is radial,
\begin{equation*}
\|u\|^2_{L^2}=\sum_{\ell,m}\|v_{\ell,m}\|^2_{L^2},\qquad q(u)=\sum_{\ell,m}\Big(q(v_{\ell,m})+\ell(\ell+N-2)\int_{\R^N}\frac{v_{\ell,m}^2}{|x|^2}\,dx\Big)\geq\sum_{\ell,m}q(v_{\ell,m}).
\end{equation*}
Hence $q(u)\geq\kappa_r\|u\|^2_{L^2}$, where $\kappa_r$ is the infimum of $q(v)/\|v\|^2_{L^2}$ over $X_r\setminus\{0\}$, and this extends to all $u\in X$ by density, so that $\kappa_r=\lambda_1(\R^N)$. Finally, by Theorem \ref{Thm critical}, applied in $X_r$, a radial nodal action ground state is a critical point of the restriction of $J_\lambda$ to $X_r$ and, as $J_\lambda$ is invariant under rotations, the principle of symmetric criticality \cite[Theorem 1.28]{Wi} shows that it is a critical point of $J_\lambda$. Hence radial nodal action ground states are radial sign-changing solutions of \eqref{S:eq}.

\subsubsection*{Conditions on the nonlinearity}
We shall use the following conditions.
\begin{enumerate}
\item[(G1)] There exist $d\in[0,2)$, $q\in(2,2+\frac{2(2-d)}{N})$ and $\kappa_0,\kappa_1>0$ such that, for a.e.\ $x\in\R^N$ and all $s$ with $0<|s|<\kappa_1$,
\begin{equation*}
G(x,s)\geq\kappa_0(1+|x|)^{-d}|s|^q .
\end{equation*}
\item[(G2)] There exist $q\in(2,2+\frac4N)$ and $C>0$ such that, for a.e.\ $x\in\R^N$ and all $s\in\R$, $G(x,s)\leq C(s^2+|s|^q)$.
\item[(G2$'$)] There exist $q\in(2,2+\frac4N)$ and $C>0$ such that, for a.e.\ $x\in\R^N$ and all $s\in\R$, $g(x,s)s\leq C(s^2+|s|^q)$.
\item[(G3)] There exist $q\in(2+\frac4N,2^*)$, $x_0\in\R^N$ and $r_0,\kappa_2,\kappa_3>0$ such that, for a.e.\ $x\in B(x_0,r_0)$ and all $s\in\R$,
\begin{equation*}
G(x,s)\geq\kappa_2|s|^{q}-\kappa_3s^2 .
\end{equation*}
\item[(AR)] There exists $q_0>2$ such that, for a.e.\ $x\in\R^N$ and all $s\in\R$, $G(x,s)\leq\frac1{q_0}\,g(x,s)s$.
\end{enumerate}
Conditions (G1) and (G3) are two-sided versions of the corresponding conditions of \cite[Section 3.1]{DeGaJeOi_1}, which are stated there for $s>0$ and for $s\geq0$ respectively: here both $u^+$ and $u^-$ have to be handled. Condition (G2$'$) implies (G2), since, by \cite[Lemma 2.2-(2)]{DeGaJeOi_1}, $G(x,s)\leq\frac12g(x,s)s$. A typical nonlinearity satisfying these conditions is $g(x,s)=(1+|x|)^{-d}\big(|s|^{q_1-2}s+|s|^{q_2-2}s\big)$ with $d\in(0,2)$ and $2<q_1\leq q_2<2^*$: (g1)-(g3) hold, (G1) holds if $q_1<2+\frac{2(2-d)}N$, (AR) holds with $q_0=q_1$, (G2$'$) holds if $q_2<2+\frac4N$, and (G3) holds if $q_2>2+\frac4N$. In the radial setting, we always take $x_0=0$ in (G3).

We shall also use the following consequence of (g1)-(g2): for a.e.\ $x\in\R^N$, all $s\in\R$ and all $t\geq1$,
\begin{equation}
\label{S:G t2}
G(x,ts)\geq t^2G(x,s).
\end{equation}
Indeed, by \cite[Lemma 2.2-(2)]{DeGaJeOi_1}, the derivative $\big(g(x,s)s-2G(x,s)\big)/s^3$ of $s\mapsto G(x,s)/s^2$ is positive on $(0,+\infty)$ and negative on $(-\infty,0)$, so that $G(x,ts)/(ts)^2\geq G(x,s)/s^2$ for $s\neq0$ and $t\geq1$.

\subsubsection*{Behaviour of $\Jn$ at $-1$ and at infinity}
When $\lambda_1(\R^N)=0$, the threshold $\beta=0$ of the nodal problem is the bottom of the essential spectrum of $-\Delta+V$, and ($A_0^{\mathrm{nod}}$) is obtained by means of sign-changing test functions which spread out at infinity.

\begin{proposition}
\label{S:Prop A0}
Assume (V1), (V2), (g1)-(g2), (G1) and $\lambda_1(\R^N)=0$. Then
\begin{equation*}
\lim_{\lambda\to-1^+}\frac{\Jn(\lambda)}{\lambda+1}=0,
\end{equation*}
and in particular ($A_0^{\mathrm{nod}}$) holds. In the radial setting, the same holds for the nodal action ground state level in $X_r$.
\end{proposition}

\begin{proof}
Let $\lambda>-1$ and $\beta:=\lambda+1$. As $\lambda_1(\R^N)=0$, we have, for all $w\in X$,
\begin{equation}
\label{S:q}
\|w\|^2_\lambda=\|\nabla w\|^2_{L^2}+\int_{\R^N}V(x)w^2\,dx+\beta\|w\|^2_{L^2}.
\end{equation}
Fix a radial function $\psi\in\mathcal{C}^\infty_c(\R^N)$ with $\supp\psi\subset\{y\in\R^N\mid 1<|y|<2\}$, $\|\psi\|_{L^\infty}<\kappa_1$, $\psi^+\neq0$ and $\psi^-\neq0$, and let $w_\beta(x):=\psi(\sqrt\beta\,x)$, so that $w_\beta^\pm=\psi^\pm(\sqrt\beta\,\cdot)$. Let $R_V$ and $C$ be given by (V2) and $\eps_0:=\min\{1,R_V^{-2}\}$. For $\beta\in(0,\eps_0)$, $w_\beta$ vanishes outside $\{|x|>\beta^{-1/2}\}\subset\{|x|\geq R_V\}$, where $V(x)\leq C|x|^{-2}\leq C\beta$. Hence, by \eqref{S:q} and a change of variables,
\begin{equation}
\label{S:upper}
\|w_\beta^\pm\|^2_\lambda\leq\|\nabla w_\beta^\pm\|^2_{L^2}+(C+1)\beta\|w_\beta^\pm\|^2_{L^2}=a_\pm\,\beta^{1-\frac N2},
\qquad a_\pm:=\|\nabla\psi^\pm\|^2_{L^2}+(C+1)\|\psi^\pm\|^2_{L^2}.
\end{equation}
On the other hand, for $t\in(0,1]$, $0<|tw_\beta^\pm|<\kappa_1$ on $\{w_\beta^\pm\neq0\}$ and, by (G1) and as $1+\beta^{-1/2}|y|\leq\beta^{-1/2}(1+|y|)$,
\begin{equation}
\label{S:lower}
\int_{\R^N}G(x,tw_\beta^\pm)\,dx\geq\kappa_0t^q\beta^{-\frac N2}\int_{\R^N}\big(1+\beta^{-\frac12}|y|\big)^{-d}|\psi^\pm(y)|^q\,dy\geq t^q\,b_\pm\,\beta^{\frac{d-N}2},
\end{equation}
with $b_\pm:=\kappa_0\int_{\R^N}(1+|y|)^{-d}|\psi^\pm|^q\,dy>0$. For $t\geq1$, \eqref{S:G t2} and \eqref{S:lower} with $t=1$ give $\int_{\R^N}G(x,tw_\beta^\pm)\,dx\geq t^2b_\pm\beta^{\frac{d-N}2}$, so that, by \eqref{S:upper},
\begin{equation*}
J_\lambda(tw_\beta^\pm)\leq t^2\beta^{\frac{d-N}2}\Big(\frac{a_\pm}2\beta^{\frac{2-d}2}-b_\pm\Big)<0
\qquad\text{for all }t\geq1,
\end{equation*}
provided $\beta<\eps_1:=\min\{\eps_0,(2b_+/a_+)^{\frac2{2-d}},(2b_-/a_-)^{\frac2{2-d}}\}$. As $J_\lambda(0)=0$, we deduce from \eqref{S:upper} and \eqref{S:lower} that, for $\beta\in(0,\eps_1)$,
\begin{equation}
\label{S:max}
\max_{t\geq0}J_\lambda(tw_\beta^\pm)=\max_{t\in[0,1]}J_\lambda(tw_\beta^\pm)\leq\max_{t\geq0}\Big(\frac{t^2}2a_\pm\beta^{1-\frac N2}-t^qb_\pm\beta^{\frac{d-N}2}\Big)=C_\pm\,\beta^{\vartheta},
\end{equation}
where $C_\pm:=\big(\frac12-\frac1q\big)a_\pm^{\frac q{q-2}}(qb_\pm)^{-\frac2{q-2}}$ and
\begin{equation*}
\vartheta:=\frac{q}{q-2}\Big(1-\frac N2\Big)-\frac{2}{q-2}\cdot\frac{d-N}{2}=1-\frac N2+\frac{2-d}{q-2}>1,
\end{equation*}
as $q<2+\frac{2(2-d)}N$. By Proposition \ref{Prop minimax}, $0\leq\Jn(\lambda)\leq(C_++C_-)\beta^\vartheta$ for $\beta=\lambda+1\in(0,\eps_1)$, which proves the result. Finally, $w_\beta$ is radial, so that the same proof applies in $X_r$.
\end{proof}

\begin{proposition}
\label{S:Prop infinity}
Assume (V1) and (g1)-(g2).
\begin{enumerate}
\item If (G2) holds, then $\displaystyle\lim_{\lambda\to+\infty}\frac{\Jn(\lambda)}{\lambda}=+\infty$; in particular ($A_\infty^{\mathrm{nod}}$) holds.
\item If (G3) holds, then $\displaystyle\lim_{\lambda\to+\infty}\frac{\Jn(\lambda)}{\lambda}=0$.
\end{enumerate}
In the radial setting, the same holds for the nodal action ground state level in $X_r$.
\end{proposition}

\begin{proof}
(1) Under (V1), (g1)-(g2) and (G2), $\mathcal{E}(\mu)>-\infty$ for every $\mu>0$, see the proof of \cite[Proposition 3.3]{DeGaJeOi_1}, and the conclusion follows from Proposition \ref{Prop Ainfty}. In the radial setting, the infimum defining $\mathcal{E}(\mu)$ in $X_r$ is not smaller than the one in $X$.

(2) Fix $\psi\in\mathcal{C}^\infty_c(\R^N)$ with $\supp\psi\subset B(0,r_0)$, $\psi^+\neq0$ and $\psi^-\neq0$, where $r_0$ is given by (G3), and let $\Lambda:=\max\{1,\|V\|_{L^\infty}+|1-\lambda_1(\R^N)|\}$. For $\lambda\geq\Lambda$, set $w_\lambda(x):=\lambda^{\frac1{q-2}}\psi(\sqrt\lambda(x-x_0))$, so that $\supp w_\lambda\subset B(x_0,r_0/\sqrt\lambda)\subset B(x_0,r_0)$. By the definition of the norm of $X$, (V1) and $\lambda\geq\Lambda$,
\begin{equation*}
\|w^\pm_\lambda\|^2_\lambda\leq\|\nabla w^\pm_\lambda\|^2_{L^2}+2\lambda\|w^\pm_\lambda\|^2_{L^2}=\lambda^{\frac{q}{q-2}-\frac N2}\big(\|\nabla\psi^\pm\|^2_{L^2}+2\|\psi^\pm\|^2_{L^2}\big),
\end{equation*}
while (G3), applied on $B(x_0,r_0)$ with $s=tw_\lambda^\pm$, gives, for every $t\geq0$,
\begin{equation*}
\int_{\R^N}G(x,tw_\lambda^\pm)\,dx\geq\kappa_2t^q\lambda^{\frac{q}{q-2}-\frac N2}\|\psi^\pm\|^q_{L^q}-\kappa_3t^2\lambda^{\frac{2}{q-2}-\frac N2}\|\psi^\pm\|^2_{L^2}.
\end{equation*}
As $\lambda\geq1$, we obtain, for all $t\geq0$,
\begin{equation*}
J_\lambda(tw_\lambda^\pm)\leq\lambda^{\frac{q}{q-2}-\frac N2}\Big(t^2\Big(\frac12\|\nabla\psi^\pm\|^2_{L^2}+(1+\kappa_3)\|\psi^\pm\|^2_{L^2}\Big)-t^{q}\kappa_2\|\psi^\pm\|^{q}_{L^{q}}\Big).
\end{equation*}
Hence $\max_{t\geq0}J_\lambda(tw_\lambda^\pm)\leq A_\pm\lambda^{\frac{q}{q-2}-\frac N2}$ for some $A_\pm>0$ independent of $\lambda$ and, by Proposition \ref{Prop minimax},
\begin{equation*}
0\leq\frac{\Jn(\lambda)}{\lambda}\leq(A_++A_-)\lambda^{\frac2{q-2}-\frac N2}\longrightarrow0\quad\text{as }\lambda\to+\infty,
\end{equation*}
since $q>2+\frac4N$. In the radial setting, $x_0=0$ and $\psi$ is chosen radial.
\end{proof}

\subsubsection*{The case $\lambda_1(\R^N)=0$}
In this case, $\beta=\lambda+1$ and nodal action ground states of Equation \eqref{S:eq} exist for every $\beta>0$. Moreover, under the assumptions of Theorem \ref{S:Thm zero} below, ($A_0^{\mathrm{nod}}$) holds by Proposition \ref{S:Prop A0}, so that $\nu_2=\lambda_1=1$ by Theorem \ref{Thm gap}: the set $M^{\mathrm{nod}}(\R^N)$ is then the set of masses of the nodal action ground states with $\beta>0$.

\begin{theorem}
\label{S:Thm zero}
Assume (V1), (V2), (g1)-(g3), (G1) and $\lambda_1(\R^N)=0$. Then there exists $\mu^*_{\mathrm{nod}}\in(0,+\infty]$ such that
\begin{equation}
\label{S:inclusion}
(0,\mu^*_{\mathrm{nod}})\subset M^{\mathrm{nod}}(\R^N)\subset(0,\mu^*_{\mathrm{nod}}].
\end{equation}
In particular, for every $\mu\in(0,\mu^*_{\mathrm{nod}})$, Equation \eqref{S:eq} possesses a nodal action ground state of mass $\mu$ for some $\beta>0$. Moreover:
\begin{enumerate}
\item if (G2) holds, then $\mu^*_{\mathrm{nod}}=+\infty$, i.e.\ $M^{\mathrm{nod}}(\R^N)=(0,+\infty)$;
\item if (G3) and (AR) hold, then
\begin{equation}
\label{S:bounds}
0<2\sup_{\lambda>-1}\frac{\Jn(\lambda)}{\lambda+1}\leq\mu^*_{\mathrm{nod}}\leq\frac{2q_0}{q_0-2}\,\sup_{\lambda>-1}\frac{\Jn(\lambda)}{\lambda+1}<+\infty
\end{equation}
and $M^{\mathrm{nod}}(\R^N)=(0,\mu^*_{\mathrm{nod}}]$.
\end{enumerate}
In the radial setting, the same conclusions hold without assuming (g3), for the radial nodal action ground states and the set $M^{\mathrm{nod}}_r(\R^N)$ of their masses.
\end{theorem}

\begin{proof}
Recall that (H1$^{\mathrm{nod}}$) and (H2$^{\mathrm{nod}}$) hold on $(-1,+\infty)$. By Proposition \ref{S:Prop A0}, ($A_0^{\mathrm{nod}}$) holds, so that Theorem \ref{Thm A0} provides $\mu^*_{\mathrm{nod}}\in(0,+\infty]$ satisfying \eqref{S:inclusion} and the first two inequalities in \eqref{S:bounds}; moreover $\beta=\lambda+1>0$ as $\lambda>-1$. Under (G2), ($A_\infty^{\mathrm{nod}}$) holds by Proposition \ref{S:Prop infinity}-(1), and (1) follows from Theorem \ref{Thm A0}.

Assume now (G3) and (AR). By \cite[Lemma 2.13]{DeGaJeOi_1}, (AR) gives \eqref{AR nod} with $\overline C=\frac{2q_0}{q_0-2}$. By Propositions \ref{S:Prop A0} and \ref{S:Prop infinity}-(2), $\Jn(\lambda)/(\lambda+1)$ tends to $0$ at $-1$ and at $+\infty$, so that \eqref{bornem nod} holds as $\mu^*_{\mathrm{nod}}>0$. We conclude with Proposition \ref{Prop complement nod}, whose proof also gives the third inequality in \eqref{S:bounds}.

In the radial setting, (H1$^{\mathrm{nod}}$) and (H2$^{\mathrm{nod}}$) hold on $(-1,+\infty)$ in $X_r$ without (g3), Propositions \ref{S:Prop A0} and \ref{S:Prop infinity} hold in $X_r$, and the same proof applies.
\end{proof}

\subsubsection*{A model case: autonomous equations in the radial setting}
Theorem \ref{S:Thm zero} applies in particular when $V\equiv0$ and $g$ does not depend on $x$, that is, to the equation
\begin{equation}
\label{S:eq model}
-\Delta u+\beta u=g(u),\qquad u\in H^1(\R^N),\quad N\geq2,
\end{equation}
provided one works in the subspace $X_r$ of radial functions: there, no decay of the nonlinearity is needed. Working in $X_r$ already yields new results, which are simple to state. In this setting, $\lambda_1(\R^N)=0$, (G1) reads $G(s)\geq\kappa_0|s|^q$ for $|s|<\kappa_1$, with $q\in(2,2+\frac4N)$, and (G3) reads $G(s)\geq\kappa_2|s|^q-\kappa_3s^2$ for all $s\in\R$, with $q\in(2+\frac4N,2^*)$.

\begin{theorem}
\label{S:Thm model}
Let $N\geq2$, $V\equiv0$, and let $g:\R\to\R$ satisfy (g1)-(g2) and (G1). Then there exists $\mu^*_r\in(0,+\infty]$ such that
\begin{equation*}
(0,\mu^*_r)\subset M^{\mathrm{nod}}_r(\R^N)\subset(0,\mu^*_r].
\end{equation*}
In particular, for every $\mu\in(0,\mu^*_r)$, there exist $\beta>0$ and a radial sign-changing solution $u$ of \eqref{S:eq model} with $\|u\|^2_{L^2}=\mu$, which is a radial nodal action ground state. Moreover:
\begin{enumerate}
\item if (G2) holds, then $M^{\mathrm{nod}}_r(\R^N)=(0,+\infty)$;
\item if (G3) and (AR) hold, then $\mu^*_r<+\infty$ and $M^{\mathrm{nod}}_r(\R^N)=(0,\mu^*_r]$.
\end{enumerate}
In particular, for $g(s)=|s|^{q_1-2}s+|s|^{q_2-2}s$ with $2<q_1<2+\frac4N$ and $q_1\leq q_2<2^*$, we have $M^{\mathrm{nod}}_r(\R^N)=(0,+\infty)$ if $q_2<2+\frac4N$, and $M^{\mathrm{nod}}_r(\R^N)=(0,\mu^*_r]$ with $\mu^*_r<+\infty$ if $q_2>2+\frac4N$.
\end{theorem}

\begin{proof}
As $V\equiv0$, (V1)-(V3) hold and $\lambda_1(\R^N)=0$. Moreover, we are in the radial setting and, as $g$ does not depend on $x$, (G3) holds with $x_0=0$ whenever it holds. Hence the first assertions follow from Theorem \ref{S:Thm zero} in the radial setting. For $g(s)=|s|^{q_1-2}s+|s|^{q_2-2}s$, (g1)-(g2) hold with $p=q_2$, (G1) holds with $d=0$ and $q=q_1$, (AR) holds with $q_0=q_1$, (G2) holds with $q=q_2$ if $q_2<2+\frac4N$, and (G3) holds with $q=q_2$ if $q_2>2+\frac4N$.
\end{proof}

Recall that the solutions given by Theorem \ref{S:Thm model} are nodal action ground states in the radial sense only: they minimize $J_\lambda$ on $\Nn_\lambda(\R^N)\cap X_r$, and need not minimize it on $\Nn_\lambda(\R^N)$.

\subsubsection*{The case $\lambda_1(\R^N)<0$}
We denote by
\begin{equation*}
\gamma_2:=\inf\Big\{\max_{v\in W\setminus\{0\}}\frac{\|\nabla v\|^2_{L^2}+\int_{\R^N}V(x)v^2\,dx}{\|v\|^2_{L^2}}\;\Big|\;W\subset H^1(\R^N),\ \dim W=2\Big\}
\end{equation*}
the second min-max level of $-\Delta+V$ and, in the radial setting, by $\gamma_{2,r}$ the corresponding level in $X_r$, where $W$ ranges over the two-dimensional subspaces of $X_r$.

\begin{lemma}
\label{S:Lem gap}
Assume (V1), (V3) and $\lambda_1(\R^N)<0$. Then (E) holds, $\lambda_1(\R^N)<\gamma_2\leq0$ and
\begin{equation*}
\nu_2=\gamma_2+1-\lambda_1(\R^N)>1=\lambda_1 .
\end{equation*}
In the radial setting, the same holds in $X_r$, with $\gamma_2$ replaced by $\gamma_{2,r}$.
\end{lemma}

\begin{proof}
As $\lambda_1(\R^N)<0=\inf\sigma_{\mathrm{ess}}(-\Delta+V)$, $\lambda_1(\R^N)$ is an eigenvalue of $-\Delta+V$, which is simple and associated with a positive eigenfunction, see \cite[Theorem XIII.48]{ReSi}. This gives (E). By the min-max principle, see \cite[Section XIII.1]{ReSi}, $\gamma_2$ is either the second eigenvalue of $-\Delta+V$ below $0$, counted with multiplicity, or $\inf\sigma_{\mathrm{ess}}(-\Delta+V)=0$. Hence $\gamma_2\leq0$ and, as $\lambda_1(\R^N)$ is simple, $\gamma_2>\lambda_1(\R^N)$. With the notation of \eqref{lambda2}, $\lambda_2=\gamma_2+1-\lambda_1(\R^N)$, and $\nu_2=\lambda_2$ by Lemma \ref{NP:Lem nu2}.

In the radial setting, the first eigenfunction is radial by simplicity, so that (E) holds in $X_r$, $\gamma_{2,r}\geq\gamma_2>\lambda_1(\R^N)$, and Lemma \ref{NP:Lem nu2}, applied in $X_r$, gives the formula for $\nu_2$. Finally, $\gamma_{2,r}\leq0$: for $\chi\in\mathcal{C}^\infty_c((-1,1))\setminus\{0\}$ and $\rho\geq2$, the radial functions $v_1:=\chi\big(\frac{|x|-\rho^2}{\rho}\big)$ and $v_2:=\chi\big(\frac{|x|-3\rho^2}{\rho}\big)$ have disjoint supports, contained in $\{|x|\geq\rho\}$, and satisfy $\|\nabla v_i\|^2_{L^2}\leq C_\chi\rho^{-2}\|v_i\|^2_{L^2}$ with $C_\chi$ independent of $\rho$. Hence, on their span, the quotient in the definition of $\gamma_{2,r}$ is bounded by $C_\chi\rho^{-2}+\sup_{|x|\geq\rho}|V(x)|$, which tends to $0$ as $\rho\to+\infty$ by (V3).
\end{proof}

Thus, in this case, $\nu_2>\lambda_1$, and the results of Section \ref{sec:beyond} show that nodal action ground states of Equation \eqref{S:eq} exist for every $\beta>-\gamma_2$, that is, for every $\lambda>-\nu_2$, and not only for $\beta>-\lambda_1(\R^N)$. Accordingly, $M^{\mathrm{nod}}(\R^N)$ is here the set of $\mu>0$ for which Equation \eqref{S:eq} admits a nodal action ground state of mass $\mu$ for some $\beta>-\gamma_2$.

\begin{theorem}
\label{S:Thm NP}
Assume (V1), (V3), (g1)-(g3) and $\lambda_1(\R^N)<0$. Then:
\begin{enumerate}
\item for every $\beta>-\gamma_2$, Equation \eqref{S:eq} possesses a nodal action ground state; moreover $\Jn$ is continuous and strictly increasing on $(-\nu_2,+\infty)$;
\item for every $\beta\in(-\gamma_2,-\lambda_1(\R^N)]$, every non-trivial solution of \eqref{S:eq} changes sign, and the nodal action ground states are the least action solutions;
\item if $\gamma_2<0$, there exists $\mu^*_{\mathrm{nod}}\in(0,+\infty]$ such that $(0,\mu^*_{\mathrm{nod}})\subset M^{\mathrm{nod}}(\R^N)\subset(0,\mu^*_{\mathrm{nod}}]$;
\item if (G2) holds, there exists $\mu_*^{\mathrm{nod}}\geq0$ such that $(\mu_*^{\mathrm{nod}},+\infty)\subset M^{\mathrm{nod}}(\R^N)\subset[\mu_*^{\mathrm{nod}},+\infty)$. If moreover $\gamma_2<0$, then $M^{\mathrm{nod}}(\R^N)=(0,+\infty)$: for every $\mu>0$, Equation \eqref{S:eq} possesses a nodal action ground state of mass $\mu$ for some $\beta>-\gamma_2$.
\end{enumerate}
In the radial setting, the same conclusions hold without assuming (g3), with $\gamma_2$ replaced by $\gamma_{2,r}$, for the radial nodal action ground states and, in (2), for radial solutions.
\end{theorem}

\begin{proof}
By Lemma \ref{S:Lem gap}, (E) holds and $\nu_2=\gamma_2+1-\lambda_1(\R^N)>\lambda_1$; recall also that (f3$'$) and (f7) hold. As $\lambda>-\nu_2$ if and only if $\beta>-\gamma_2$, and $\lambda\leq-\lambda_1$ if and only if $\beta\leq-\lambda_1(\R^N)$, (1) and (2) follow from Theorem \ref{NP:Thm main} and Theorem \ref{Thm critical}.

By (1), (H1$^{\mathrm{nod}}$) and (H2$^{\mathrm{nod}}$) hold on $(-\nu_2,+\infty)$. If $\gamma_2<0$, then $\gamma_2$ lies below the essential spectrum of $-\Delta+V$ and is an eigenvalue by the min-max principle \cite[Section XIII.1]{ReSi}, so that $\lambda_2$ is attained by some $e_2\in E_1^\perp\setminus\{0\}$. By the proof of Corollary \ref{NP:Cor masses}, Proposition \ref{B:Prop A0} applies and gives ($A_{0,*}$), and (3) follows from Theorem \ref{B:Thm masses}-(1). Assume now (G2). Then ($A_\infty^{\mathrm{nod}}$) holds by Proposition \ref{S:Prop infinity}-(1), and (4) follows from Theorem \ref{B:Thm masses}-(2) and (3).

In the radial setting, (X2) and (f7) hold in $X_r$ without (g3), Lemma \ref{S:Lem gap} and Proposition \ref{S:Prop infinity} hold in $X_r$, and the above arguments apply in $X_r$; when $\gamma_{2,r}<0$, note that the essential spectrum of the restriction of $-\Delta+V$ to radial functions is contained in $[0,+\infty)$, so that $\gamma_{2,r}$ is an eigenvalue of this restriction.
\end{proof}

The range $\beta\in(-\gamma_2,-\lambda_1(\R^N)]$ cannot be dispensed with in Theorem \ref{S:Thm NP}-(4): the small masses are reached only there.

\begin{proposition}
\label{S:Prop gap}
Assume (V1), (V3), (g1)-(g2) and $\lambda_1(\R^N)<0$. Then there exists $\delta_*>0$ such that $J_\lambda(u)\geq\delta_*$ for all $\lambda>-1$ and all $u\in\Nn_\lambda(\R^N)$; in particular ($A_0^{\mathrm{nod}}$) does not hold. If moreover (G2$'$) holds, there exists $m_0>0$ such that every sign-changing solution $u$ of \eqref{S:eq} with $\beta>-\lambda_1(\R^N)$ satisfies $\|u\|^2_{L^2}\geq m_0$. Consequently, in Theorem \ref{S:Thm NP}-(4), the masses $\mu<m_0$ are reached only with $\beta\in(-\gamma_2,-\lambda_1(\R^N)]$.
\end{proposition}

\begin{proof}
By Lemma \ref{S:Lem gap}, $\nu_2>\lambda_1$, and the first assertion follows from Theorem \ref{Thm gap}. Assume now (G2$'$). By (g2), for every $\eps>0$, there exists $\delta>0$ such that $g(x,s)s\leq\eps s^2$ for $|s|\leq\delta$ while, by (G2$'$), $g(x,s)s\leq C(\delta^{2-q}+1)|s|^q$ for $|s|\geq\delta$. Moreover, by the Gagliardo--Nirenberg inequality and \eqref{S:equiv}, $\|v\|_{L^q}^q\leq K_q\|v\|_{L^2}^{q-\theta}\|\nabla v\|_{L^2}^{\theta}\leq K_q(1+2\|V\|_{L^\infty})^{\theta/2}\|v\|_{L^2}^{q-\theta}\|v\|^{\theta}$ with $\theta=\frac N2(q-2)\in(0,2)$. Hence (GN) holds and the conclusion follows from Theorem \ref{Thm small masses}, since $\beta>-\lambda_1(\R^N)$ if and only if $\lambda>-1$.
\end{proof}

\begin{remark}
\label{S:Rem NP}
(1) Theorem \ref{S:Thm NP} requires no symmetry assumption: the compactness is provided by (g3), through (f7).

(2) Under the assumptions of Theorem \ref{S:Thm NP}, let $\gamma_2=0$, i.e.\ let $\lambda_1(\R^N)$ be the only eigenvalue of $-\Delta+V$ below its essential spectrum. Then nodal action ground states exist for every $\beta>0$, but $\lambda_2=\nu_2$ is the bottom of the essential spectrum and Proposition \ref{B:Prop A0} is not available. If moreover (V2) and (G1) hold, one can show that ($A_{0,*}$) still holds, by using the test functions of the proof of Proposition \ref{S:Prop A0} and the fact that $\int_{\{|x|\geq\rho\}}\varphi_1^2\,dx=o(\rho^{-2})$ as $\rho\to+\infty$; then the conclusion of Theorem \ref{S:Thm NP}-(3) holds, and $M^{\mathrm{nod}}(\R^N)=(0,+\infty)$ under (G2). Without (G1), we do not know whether ($A_{0,*}$) holds, see Remark \ref{NP:Rem}-(1).
\end{remark}

\subsubsection*{Bounded domains}
On bounded domains, the results of Section \ref{sec:beyond} apply without further assumptions. Let $\Omega\subset\R^N$ be a bounded domain (open and connected), $V\in L^\infty(\Omega)$, and let $\gamma_1(\Omega)<\gamma_2(\Omega)$ be the first two eigenvalues of $-\Delta+V$ in $\Omega$ with Dirichlet boundary conditions; recall that $\gamma_1(\Omega)$ is simple, as $\Omega$ is connected. We consider the equation
\begin{equation}
\label{S:pb bounded}
-\Delta u+V(x)u+\beta u=g(x,u)\quad\text{in }\Omega,\qquad u\in H^1_0(\Omega),
\end{equation}
where $g$ satisfies (g1)-(g2) on $\Omega$, i.e.\ with $\R^N$ replaced by $\Omega$. We work in $X=H^1_0(\Omega)$ with the scalar product
\begin{equation*}
(u,v)=\int_\Omega\big(\nabla u\cdot\nabla v+(V+c_\Omega)uv\big)\,dx,
\end{equation*}
where $c_\Omega>-\gamma_1(\Omega)$ is a fixed constant, so that the multiplier $\beta$ in \eqref{S:pb bounded} corresponds to the abstract parameter $\lambda=\beta-c_\Omega$.

\begin{lemma}
\label{S:Lem bounded}
With the above notation, (X1), (X2), (f1)-(f6), (f3$'$), (f7) and (E) hold for $f=g$. Moreover $\lambda_1=\gamma_1(\Omega)+c_\Omega$, the level $\lambda_2=\gamma_2(\Omega)+c_\Omega$ defined in \eqref{lambda2} is attained, and $\nu_2=\lambda_2>\lambda_1$.
\end{lemma}

\begin{proof}
By definition of $\gamma_1(\Omega)$, $\|u\|^2\geq(\gamma_1(\Omega)+c_\Omega)\|u\|^2_{L^2}$ for all $u\in X$, with equality for the first eigenfunctions, so that $\lambda_1=\gamma_1(\Omega)+c_\Omega>0$. As $V\in L^\infty(\Omega)$, we deduce $\|\nabla u\|^2_{L^2}\leq\|u\|^2+(\|V\|_{L^\infty}+|c_\Omega|)\|u\|^2_{L^2}\leq\big(1+\frac{\|V\|_{L^\infty}+|c_\Omega|}{\gamma_1(\Omega)+c_\Omega}\big)\|u\|^2$, so that $\|\cdot\|$ is equivalent to the usual norm of $H^1_0(\Omega)$, and (X1) follows from the Sobolev embeddings, which are compact since $p<2^*$. As in the case of $\R^N$, (f1)-(f6) and (f3$'$) follow from (g1)-(g2), and (f7) follows from the compactness of these embeddings, see \cite[Remark 3.10]{DeGaJeOi_1}. By the proof of Lemma \ref{S:Lem X2} with $\mathcal{O}=\Omega$, the map $u\mapsto u^+$ is continuous in $H^1(\Omega)$, with $\nabla u^+=\chi_{\{u>0\}}\nabla u$, so that $(u^+,u^-)=0$; it maps $\mathcal{C}^\infty_c(\Omega)$ into $H^1_0(\Omega)$ and thus, by density, $H^1_0(\Omega)$ continuously into itself, which gives (X2). As $\Omega$ is connected, $\gamma_1(\Omega)$ is attained by a positive eigenfunction, so that (E) holds, see Remark \ref{B:Rem hyp}. Finally, the level $\lambda_2=\gamma_2(\Omega)+c_\Omega$ is attained by an eigenfunction associated with $\gamma_2(\Omega)$, $\lambda_2>\lambda_1$ as $\gamma_1(\Omega)$ is simple, and $\nu_2=\lambda_2$ by Lemma \ref{NP:Lem nu2}.
\end{proof}

\begin{theorem}
\label{S:Thm bounded}
Let $\Omega\subset\R^N$ be a bounded domain, $V\in L^\infty(\Omega)$, and assume that $g$ satisfies (g1)-(g2) on $\Omega$. With the above notation, $\nu_2=\gamma_2(\Omega)+c_\Omega$ and:
\begin{enumerate}
\item for every $\beta>-\gamma_2(\Omega)$, there exists a nodal action ground state for $\lambda=\beta-c_\Omega$, which is a sign-changing solution of \eqref{S:pb bounded}; moreover $\Jn$ is continuous and strictly increasing on $(-\nu_2,+\infty)$ and $\Jn(\lambda)=o(\lambda+\nu_2)$ as $\lambda\to-\nu_2^+$;
\item for every $\beta\in(-\gamma_2(\Omega),-\gamma_1(\Omega)]$, every non-trivial solution of \eqref{S:pb bounded} changes sign, and the nodal action ground states are the least action solutions;
\item there exists $\mu^*_{\mathrm{nod}}\in(0,+\infty]$ such that $(0,\mu^*_{\mathrm{nod}})\subset \Mn\subset(0,\mu^*_{\mathrm{nod}}]$, where $\Mn$ is the set of masses of the nodal action ground states for some $\lambda>-\nu_2$, i.e.\ for some $\beta>-\gamma_2(\Omega)$;
\item if (G2) holds on $\Omega$, then $\mu^*_{\mathrm{nod}}=+\infty$: for every $\mu>0$, there exist $\beta>-\gamma_2(\Omega)$ and a nodal action ground state $u$ for $\lambda=\beta-c_\Omega$ with $\|u\|^2_{L^2}=\mu$; if moreover (G2$'$) holds, the masses $\mu<m_0$, with $m_0>0$ given by Theorem \ref{Thm small masses}, are reached only with $\beta\in(-\gamma_2(\Omega),-\gamma_1(\Omega)]$.
\end{enumerate}
\end{theorem}

\begin{proof}
By Lemma \ref{S:Lem bounded}, the assumptions of Theorem \ref{NP:Thm main} hold and $\lambda_2$ is attained. Hence (1) and (2) follow from Theorem \ref{NP:Thm main}, Theorem \ref{Thm critical} and, for the last assertion of (1), from Proposition \ref{B:Prop A0}, which applies by the proof of Corollary \ref{NP:Cor masses}. In particular, (H1$^{\mathrm{nod}}$) and (H2$^{\mathrm{nod}}$) hold on $(-\nu_2,+\infty)$ and ($A_{0,*}$) holds, and (3) follows from Theorem \ref{B:Thm masses}-(1). Under (G2), $\mathcal{E}(\mu)>-\infty$ for all $\mu>0$, as in the proof of \cite[Proposition 3.3]{DeGaJeOi_1}, the Gagliardo--Nirenberg inequality being applied to the extension by zero of the elements of $H^1_0(\Omega)$; hence ($A_\infty^{\mathrm{nod}}$) holds by Proposition \ref{Prop Ainfty}. Under (G2$'$), (GN) holds as in the proof of Proposition \ref{S:Prop gap}. Hence (4) follows from Corollary \ref{NP:Cor masses}.
\end{proof}

For $V=0$ and $g(x,s)=|s|^{p-2}s$ with $2<p<2^*$, the existence of nodal action ground states for every $\beta>-\gamma_2(\Omega)$ and the description of the set of their masses are due to \cite{DeDoGaSe}, on arbitrary bounded open sets, see \cite[Proposition 2.8 and Theorem 1.1]{DeDoGaSe}. On connected domains, Theorem \ref{S:Thm bounded} extends the existence result and, when $p<2+\frac4N$, the fact that every $\mu>0$ is reached, to potentials and to general non-autonomous, not necessarily odd, nonlinearities. When $p>2+\frac4N$, it is proved in \cite[Theorem 1.1]{DeDoGaSe} that $\mu^*_{\mathrm{nod}}<+\infty$ and that $\mu^*_{\mathrm{nod}}$ is reached. In our setting, we do not know whether this holds under conditions of the type (G3) and (AR): Proposition \ref{Prop complement nod} only concerns the range $\lambda>-\lambda_1$.

\section*{Acknowledgments}
This work has been carried out in the framework of the Project NQG (ANR-23-CE40-0005-01), funded by the French National Research Agency (ANR).
L. Jeanjean and T. Oitaben Santos thank the ANR for its support.

\section*{Declaration on the use of AI}

The mathematical ideas, the overall proof strategies, and the selection of the material presented are due to the authors. The AI assistant Claude (Anthropic; models Claude Opus 5.5 and Claude Fable 5.1) was extensively used to implement these strategies—developing the technical details of the proofs—and to draft the bulk of the manuscript.  The authors take full responsibility for the content of this manuscript.

\renewcommand{\bibname}{References}
\bibliographystyle{plain}
\bibliography{References_CDLT}

\end{document}